\documentclass[11pt,a4paper,reqno]{article}
\usepackage[T1]{fontenc}
\usepackage{mathtools,amsthm}
\usepackage{txfonts}
\usepackage[margin=1.2in,bottom=1.3in]{geometry}
\usepackage{microtype,enumitem,booktabs,tabularx,etoolbox,needspace}
\usepackage[font=small,labelfont=bf,labelsep=period]{caption}
\usepackage{graphicx,tikz}
\usetikzlibrary{arrows.meta,patterns.meta}
\usepackage{titlesec}

\titleformat{\section}[block]{\large\bfseries\centering}{\thesection.}{0.8em}{}
\titleformat{\subsection}[hang]{\normalsize\bfseries}{\thesubsection.}{0.8em}{}
\setlist{itemsep=0.3em,topsep=0.4em,parsep=0.1em}
\setlist[enumerate]{label=\normalfont(\roman*)}
\allowdisplaybreaks

\AtBeginDocument{
  \setlength{\abovedisplayskip}{10pt plus 2pt minus 3pt}
  \setlength{\belowdisplayskip}{10pt plus 2pt minus 3pt}
  \setlength{\abovedisplayshortskip}{3pt plus 2pt}
  \setlength{\belowdisplayshortskip}{7pt plus 2pt minus 3pt}
  \setlength{\jot}{4pt}
  \everydisplay\expandafter{\the\everydisplay
    \thickmuskip=8mu plus 2mu minus 2mu\relax}
}
\usepackage[hidelinks,pdfencoding=auto]{hyperref}
\hypersetup{
  bookmarksnumbered=true,
  bookmarksdepth=3,
  pdftitle={Optimal fillings and the Gamma-limit of light structures},
  pdfsubject={Compliance limits and optimal fillings},
  pdfauthor={Adolfo Arroyo-Rabasa},
  pdfkeywords={light structures, compliance, optimal fillings, rectifiable measures, constant rank, controllability},
  pdfstartpage={},
  pdfstartview={}
}

\newcommand{\A}{\mathcal A}
\newcommand{\F}{\dot{\mathbf F}}
\newcommand{\M}{\Mbf_\gauge}
\newcommand{\Meas}{\mathcal M}
\newcommand{\OO}{\mathcal O}
\newcommand{\Load}{\mathcal L_{\A}(\Omega)}
\newcommand{\Hd}{\Haus^{d-1}}
\newcommand{\Ld}{\Leb^d}
\newcommand{\sym}{\Mat{d}{d}_{\mathrm{sym}}}
\newcommand{\ws}{\overset{*}{\rightharpoonup}}
\newcommand{\lam}{\Lambda_{\A}}
\newcommand{\WA}{\Weff_{\A}}
\DeclareMathOperator{\Div}{div}
\DeclareMathOperator{\spt}{spt}
\DeclareMathOperator{\tr}{tr}

\newcommand{\R}{\mathbb R}
\newcommand{\X}{X}
\newcommand{\Y}{Y}
\newcommand{\Z}{\mathcal U}
\newcommand{\Ob}{\overline\Omega}
\newcommand{\ball}{B_X}
\newcommand{\sphere}{\partial B_X}
\newcommand{\Measp}{\Meas^+}
\newcommand{\Leb}{\mathcal L}
\newcommand{\ind}{\mathbf 1}
\newcommand{\bnu}{\boldsymbol\nu}
\newcommand{\toY}{\stackrel{\mathbf Y}{\to}}
\newcommand{\toweakstar}{\ws}
\newcommand{\gaugeball}{B_\gauge}
\newcommand{\cost}[1]{\lVert#1\rVert}
\newcommand{\gauge}{\rho}
\newcommand{\costball}{B_{\mathrm c}}
\newcommand{\gaugedual}{\gauge^\circ}
\newcommand{\la}{\langle}
\newcommand{\ra}{\rangle}
\newcommand{\B}{\mathcal B}
\newcommand{\SatOp}{\A_{\mathrm c}}
\newcommand{\CC}{\mathbb C}
\newcommand{\Mbf}{\mathbf M}
\newcommand{\D}{\mathcal D}
\newcommand{\Curl}{\operatorname{Curl}}
\newcommand{\dev}{\operatorname{dev}}
\newcommand{\sat}{\mathrm{sat}}
\newcommand{\restr}{\mathbin{\llcorner}}
\newcommand{\normrho}[1]{\lVert #1\rVert_{L^1_\gauge}}
\newcommand{\Fp}{\F_p}
\DeclareMathOperator{\rank}{rank}
\DeclareMathOperator{\Span}{span}
\DeclareMathOperator{\dist}{dist}
\DeclareMathOperator{\conv}{conv}
\DeclareMathOperator{\Area}{Area}
\DeclareMathOperator{\Prob}{Prob}

\newcommand{\Expect}{\mathbb E}
\newcommand{\Mat}[2]{\Mbf^{#1\times #2}}
\newcommand{\SymZero}{\Mat{d}{d}_{\mathrm{sym},0}}
\newcommand{\Sing}{\mathcal S_d}
\newcommand{\ProbOne}{\Prob_1}
\newcommand{\bary}{\mathrm{id}}

\newcommand{\Joint}{\mathbf C^{W}}
\newcommand{\Compliance}{\mathbf c^{W}}
\newcommand{\CarrierCost}{\mathbf J^{(p)}}
\newcommand{\pUpper}[1]{W(a)\le C(1+|a|^p)\qquad\text{for every }a\in #1}
\newcommand{\TrOp}{\operatorname{Tr}}
\newcommand{\Weff}{\overline W}
\newcommand{\Asymb}{\mathbb A}
\newcommand{\Bsymb}{\mathbb B}
\newcommand{\Torus}{\mathbb T}
\newcommand{\Hooke}{\mathbb H}
\newcommand{\Haus}{\mathcal H}
\newcommand{\NormalChains}{\mathbf N_\A}
\newcommand{\FlatChains}{\mathbf F_\A}
\newcommand{\WaveLaws}{\mathcal W_\A}
\newcommand{\Lin}{\operatorname{Lin}}
\newcommand{\NZ}[1]{E_{#1}}
\newcommand{\Tv}[1]{T_{#1}}

\newcommand{\Fpsi}{\F^{\psi}}
\newcommand{\Mpsi}{\Mbf_{\psi}}
\newcommand{\SymTensor}{\mathbb S}
\newcommand{\Integers}{\mathbb Z}

\numberwithin{equation}{section}
\newtheoremstyle{thmstyle}{0.8em}{0.8em}{\itshape}{}{\bfseries}{.}{0.5em}{}
\newtheoremstyle{remstyle}{0.8em}{0.8em}{\normalfont}{}{\itshape}{.}{0.5em}{}
\theoremstyle{thmstyle}
\newtheorem{maintheorem}{Theorem}

\newtheorem{theorem}{Theorem}[section]
\newtheorem{proposition}[theorem]{Proposition}
\newtheorem{lemma}[theorem]{Lemma}
\newtheorem{corollary}[theorem]{Corollary}
\theoremstyle{definition}
\newtheorem{definition}[theorem]{Definition}
\newtheorem{problem}[theorem]{Problem}
\newtheorem{example}[theorem]{Example}
\newtheorem*{question}{Question}
\theoremstyle{remstyle}
\newtheorem{remark}[theorem]{Remark}
\newtheorem*{spanremark}{Remark}

\DeclareRobustCommand{\Thm}{Thm.}
\DeclareRobustCommand{\Thms}{Thms.}
\DeclareRobustCommand{\Lem}{Lem.}
\DeclareRobustCommand{\Prop}{Prop.}
\DeclareRobustCommand{\Props}{Props.}
\DeclareRobustCommand{\Cor}{Cor.}
\DeclareRobustCommand{\Cors}{Cors.}
\DeclareRobustCommand{\Rem}{Rem.}
\DeclareRobustCommand{\Def}{Def.}
\DeclareRobustCommand{\Ex}{Ex.}
\DeclareRobustCommand{\Fig}{Fig.}
\DeclareRobustCommand{\Figs}{Figs.}
\DeclareRobustCommand{\Tab}{Tab.}
\DeclareRobustCommand{\Probl}{Probl.}
\DeclareRobustCommand{\Conj}{Conj.}

\DeclareRobustCommand{\AuthorName}[1]{\textsc{#1}}
\title{\textbf{\Large Optimal fillings and the $\Gamma$-limit of light structures}}
\author{Adolfo Arroyo-Rabasa\\[0.6em]
\normalsize\itshape Dipartimento di Matematica, Universit\`a di Pisa}
\date{}

\makeatletter
\renewcommand*\l@section[2]{
  \begingroup
  \renewcommand*\numberline[1]{\hb@xt@\@tempdima{\hfil##1.\hspace{0.5em}}}
  \@dottedtocline{1}{0pt}{1.8em}{#1}{#2}
  \endgroup}
\makeatother
\AtBeginEnvironment{maintheorem}{\Needspace{6\baselineskip}}
\AtBeginEnvironment{theorem}{\Needspace{8\baselineskip}}
\AtBeginEnvironment{proposition}{\Needspace{7\baselineskip}}
\AtBeginEnvironment{lemma}{\Needspace{7\baselineskip}}
\AtBeginEnvironment{corollary}{\Needspace{8\baselineskip}}

\newcounter{recovery}
\newcounter{recoverypart}[recovery]
\renewcommand{\therecoverypart}{\therecovery.\alph{recoverypart}}

\newcommand{\proofstep}[2]{
  \par\addvspace{1.1em}\Needspace{4\baselineskip}
  \refstepcounter{recovery}\label{rec:step-#1}
  \pdfbookmark[3]{Step #1. #2}{rec-bookmark-#1}
  \noindent\textbf{Step \therecovery. #2.}\enspace\ignorespaces}
\newcommand{\stephead}[2]{
  \par\addvspace{.6em}\Needspace{3\baselineskip}
  \refstepcounter{recoverypart}\label{rec:step-#1}
  \noindent\textit{\therecoverypart}\enspace\emph{#2.}\enspace\ignorespaces}

\AtBeginEnvironment{remark}{\setlength{\emergencystretch}{4em}}
\newcommand{\compactbody}{
  \linespread{.97}\selectfont
  \titlespacing*{\section}{0pt}{13pt plus 2pt minus 2pt}{8pt plus 1pt minus 1pt}
  \titlespacing*{\subsection}{0pt}{10pt plus 2pt minus 2pt}{6pt plus 1pt minus 1pt}
  \setlength{\abovedisplayskip}{4.5pt plus 2pt minus 2pt}
  \setlength{\belowdisplayskip}{4.5pt plus 2pt minus 2pt}
  \setlength{\abovedisplayshortskip}{2pt plus 1pt}
  \setlength{\belowdisplayshortskip}{3.5pt plus 1pt minus 1pt}
  \setlength{\jot}{2.5pt}
  \setlength{\textfloatsep}{12pt plus 2pt minus 2pt}
  \setlength{\intextsep}{10pt plus 2pt minus 2pt}
}

\begin{document}

\maketitle

\begin{abstract}
We determine the joint \(\Gamma\)-limit of stress and material for light elastic structures as the material volume vanishes, under exact volume and load constraints, on Lipschitz domains. We allow any finite convex superlinear stress cost with upper $p$-growth at infinity for $1 < p < \infty$.
Every stress--material pair of finite energy is recovered by connected Lipschitz designs that satisfy both constraints exactly. This answers a question of Babadjian, Iurlano and Rindler (2023). As a corollary we obtain the \(\Gamma\)-limit of the compliance, which answers a question of Bouchitt\'e and Buttazzo (2001). The effective cost is the one conjectured by Bouchitt\'e (2003), namely the convex envelope of the stress cost restricted to singular symmetric matrices.

Since symmetric stress fields lack the optimal transport structure of fluxes in the scalar case, we extend Beckmann's least mass formulation to linear PDE constraints. For constant-rank operators \(\mathcal A\), we introduce normal and flat \(\mathcal A\)-chains to study the well-posedness of the equation \(\mathcal A T=G\) under cost and volume minimization. We observe that the wave cone spans the field space precisely when every admissible $G$ has almost optimal fillings on arbitrarily small-volume or rectifiable carriers. We also identify algebraic controllability as the sharp condition for passing from small carriers to small closed supports in the recovery of concentrating \(\mathcal A\)-free sequences. For first-order constant-rank systems we obtain the joint field--material $\Gamma$-limit by convexification on the associated wave cone.
Applications include scalar conductivity, vectorial transport and crystal plasticity.
\medskip


\end{abstract}

\begingroup
\small
\leftskip=\leftmargini
\rightskip=\leftmargini
\noindent\textbf{Use of AI.} In my first draft, I proved
the elasticity result for $p$-homogeneous costs and the
lower bound for general superlinear costs without AI.
I subsequently used generative AI to simplify and extend
the recovery argument and to develop the analysis of
algebraic controllability for general $\A$-free fields.
For details, see p.~\pageref{sec:ai-disclosure}.\par
\endgroup

\pdfbookmark[1]{Contents}{fullcontents}
\begingroup
\small
\setlength{\parskip}{0pt}
\tableofcontents
\endgroup

\Needspace{12\baselineskip}
\section{Introduction}\label{sec:intro}

\subsection*{The vanishing material model}
The design of optimal light structures concerns the distribution
of a small amount of material often obeying a physical law governed by a PDE. Examples
include thin structures arising in heat and electrical conductivity, elastic
deformations, shear distortions, and plastic slips in atomic lattices. The
purpose of this work is to give a rigorous derivation of the effective behavior
in all such models as the volume of material vanishes. We use the elasticity
model introduced by \AuthorName{Bouchitt\'e}~\cite{Bouchitte01} (see
also~\cite{BouchitteButtazzo01,BabadjianIurlanoRindler23}) to motivate our results.

Throughout the paper, we assume $d\ge2$.
Let $\Omega\subset\R^d$ be a bounded connected Lipschitz
domain and write $\sym$ to denote the space of $d \times d$ symmetric matrices.
We consider a light elastic material withstanding prescribed loads at a
minimum cost determined by the material's elastic properties. In the compliance
model of \AuthorName{Bouchitt\'e},
the region $\omega\subset\Omega$ of positive volume occupied by the elastic
material is
identified with the uniform probability measure
\begin{equation}\label{eq:indentify}
 \mu_\omega=\frac{1}{|\omega|}\ind_\omega\,\Ld.
\end{equation}
We fix $1<p<\infty$ and consider a prescribed load distribution $F\in W^{-1,p}(\R^d;\R^d)$ whose support is a Lebesgue-null subset of $\Ob$. This setting covers boundary measures with $L^p$
densities, i.e., tractions $F=f\,\Hd\restr\partial\Omega$ with $f\in L^p(\partial\Omega;\R^d)$.
A symmetric stress tensor
$\sigma\in L^1(\mu_\omega;\sym)$ is said to be at equilibrium if
it satisfies the row-wise divergence system
\begin{equation}\label{eq:equilibrium}
 -\Div(\sigma\mu_\omega)^0=F
 \qquad\text{in }\D'(\R^d;\R^d),
\end{equation}
where $(\cdot)^0$ denotes extension by zero. In particular, $-\Div(\sigma\mu_\omega)=0$ in
$\Omega\setminus\spt F$, which is all of $\Omega$ when $F$ is supported on $\partial\Omega$.
Testing~\eqref{eq:equilibrium} against rigid motions gives the necessary balance condition
\begin{equation}\label{eq:balanced-load}
\la F,b+Rx\ra=0
 \qquad\text{for all }b\in\R^d,\quad R^T=-R.
\end{equation}
This is equivalent to the existence of a
symmetric stress filling $g\in L^p(\Omega;\sym)$ with $-\Div g^0=F$ in $\R^d$ (\Rem~\ref{gen:surface-load}), a question we will study in depth.
\begin{figure}[!htbp]
\centering
\includegraphics[width=0.8\linewidth]{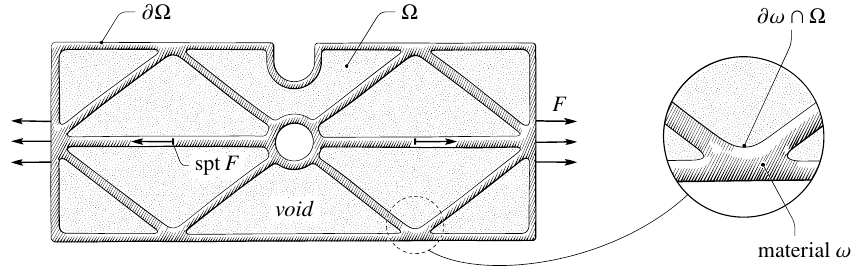}
\caption{The material region $\omega$ (striped pattern) and its container $\Omega$ (dotted pattern).}
\label{fig:intro-material-void}
\end{figure}

We model the region occupied by the material as a single elastic body. Let
$\OO_\varepsilon$ denote the class of connected Lipschitz domains
$\omega\subset\Omega$ of volume $|\omega| = \varepsilon$ such that
$\partial\Omega\subset\partial\omega$. This inclusion ensures that
boundary loads (on $\partial\Omega$) act on the material. On the remaining part of
its boundary, $\partial\omega\cap\Omega$, the material meets the void (modeled by zero),
and the equilibrium condition~\eqref{eq:equilibrium} imposes zero
traction in the weak sense away from $\spt F$ (see \Fig~\ref{fig:intro-material-void}).

Given a convex stress cost $W:\sym\to\R$, the elastic energy associated with a pair
$(\tau,\mu) \in \Meas(\Ob;\sym) \times \Prob(\Ob)$ is given by
\[
 \Joint_\varepsilon(\tau,\mu)=
 \begin{cases}
  \displaystyle\int_\omega W(\sigma)\,d\mu,
    & \begin{aligned}
        &\text{if } \mu=\mu_\omega \text{ for some }\omega\in\OO_\varepsilon,\\
        & \tau=\sigma \mu \text{ and }-\Div\tau^0=F,
      \end{aligned}\\[1.5em]
  +\infty, & \text{otherwise}.
 \end{cases}
\]
The (possibly infinite) compliance of a material distribution $\mu$ is then
computed by
the minimization
\[
 \Compliance_\varepsilon(\mu)=
 \inf\left\{\;
   \Joint_\varepsilon(\tau,\mu) \;\middle|\; \tau\in\Meas(\Ob;\sym)
 \;\right\}.
\]
\AuthorName{Bouchitt\'e} \&
\AuthorName{Buttazzo}~\cite[\S5, pp.~166--167, second question after
\Ex~5.7]{BouchitteButtazzo01} asked for the $\Gamma$-limit of the rescaled
compliances $\Compliance_\varepsilon$ as $\varepsilon\downarrow0$ in linear elasticity.
The question was raised again
in~\cite[\S1.1--\S1.2]{BabadjianIurlanoRindler23}.
For \emph{quadratic} costs, the lower bound was established
there and in~\cite{AndreakisIurlanoRindler26}, whereas the
upper bound was proved only at minimizers of the limiting
compliance. We answer the question in the joint
stress--material formulation and obtain the compliance
limit as a corollary (see \Cor~\ref{cor:intro-compliance}).
Here we consider general convex superlinear costs in the stress--material setting, including
all powers of norms $W(a)=\cost{a}^p$, with $1< p<\infty$.
For related work on Michell trusses in dimensions two and
three under a penalization of the material volume, see
\AuthorName{Olbermann}~\cite{Olbermann17,Olbermann22}.

\begin{figure}[!htbp]
\centering
\includegraphics[width=0.85\linewidth]{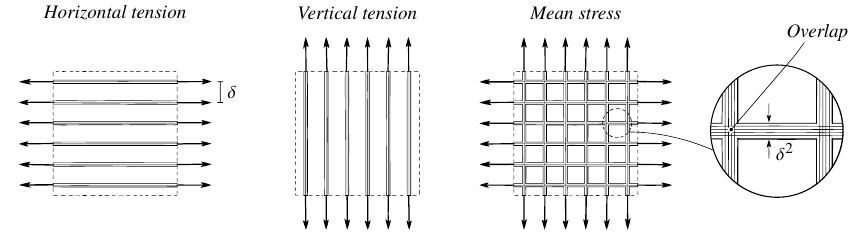}
\caption{In the unit square, two perpendicular families of uniaxial layers, each
of area
$\delta$ and stress amplitude $\delta^{-1}$, give a mean total stress $I_2$.
They overlap in a region of area $\delta^2$. For $W(a)=\la a , a\ra/2$, the normalized
cost of their union $\omega$, with total stress density $u$, is
$|\omega|\int_\omega W(u)\,dx=\,2-\delta\to\Weff(I_2)=2$, while $W(I_2)=1$.}
\label{fig:intro-singular-stresses}
\end{figure}

For $F\ne0$ and coercive $p$-homogeneous costs, bounded energy forces
stress to concentrate as $|\omega_\varepsilon|=\varepsilon\downarrow0$.
For simplicity, we write $\mu_\varepsilon=\mu_{\omega_\varepsilon}$ and
$\tau_\varepsilon=\sigma_\varepsilon\mu_\varepsilon$.
Testing~\eqref{eq:equilibrium} against a fixed smooth field $v$ with
$\la F,v\ra\ne0$ gives a design-independent lower bound $c_F>0$.
Thus, by H\"older's inequality,
\[
 c_F\le
 \int_{\omega_\varepsilon}d\cost{\tau_\varepsilon}
  \le \left(
       \int_\Omega \cost{\sigma_\varepsilon}^p
                    \,d\mu_\varepsilon
     \right)^{1/p}
 \le C<+\infty.
\]
For $p$-homogeneous $W$, this reveals the $\varepsilon^{1-p}$ scaling law of the material-free
$p$-compliance problem: writing
$u_\varepsilon=\varepsilon^{-1}\ind_{\omega_\varepsilon}\sigma_\varepsilon$, so
that
$\tau_\varepsilon=u_\varepsilon\Ld$, we obtain
\begin{equation}\label{eq:scaling}
 \varepsilon^{p-1}\int_\Omega W(u_\varepsilon) \,dx
 =\int_{\omega_\varepsilon} W(\sigma_\varepsilon)\,d\mu_\varepsilon,
 \qquad -\Div u_\varepsilon^0=F\quad\text{in }\R^d.
\end{equation}
The same concentration occurs (cf.~\eqref{eq:scaling_W}) for a convex superlinear cost
$W$, i.e., when $W(a)/|a|\to\infty$ as $|a|\to\infty$.
The energy bound provides uniform integrability for the stress densities
$\sigma_\varepsilon$ with respect to the material measures
$\mu_\varepsilon$. In particular, every weak-$*$ limit
of the stress measures is carried by the limiting material:
\begin{equation}\label{eq:topology}
 (\tau_\varepsilon,\mu_\varepsilon)
 \ws(\tau,\mu)
 \quad\text{in }
 \Meas(\Ob;\sym)\times\Prob(\Ob)
 \qquad\Longrightarrow\qquad \tau=\sigma\mu
\end{equation}
for some $\sigma\in L^1(\mu;\sym)$.
This locality property follows from the energy bound, independently
of equilibrium or optimality. Therefore, the convergence in~\eqref{eq:topology} is the natural topology to study the vanishing model's joint $\Gamma$-limit
\[
 \Joint_0
 =\Gamma\text{-}\lim_{\varepsilon \downarrow0}
    \Joint_\varepsilon.
\]
\AuthorName{Bouchitt\'e}~\cite[\Thm~2.1 (\Conj), (2.7)--(2.8)]{Bouchitte01}
proposed that the limiting compliance assigns to a
constant stress $a\in\sym$
the infimum of the mean cost over finite mixtures of singular symmetric
stresses with mean $a$. Writing the cone of singular symmetric matrices as
$\Sing=\{b\in\sym:\det b=0\}$ and denoting by $\ProbOne$ the probability measures
with finite first moment, his conjectured effective cost is given by
\[
 \Weff(a)=\inf\left\{\;\int_{\Sing} W\,d\nu \;\middle|\;
     \nu\in\ProbOne(\Sing),\quad \la\nu,\bary\ra=a\;\right\}.
\]
Equivalently, $\Weff$ is the largest convex function on $\sym$
that agrees with $W$ on $\Sing$. In particular (see~\eqref{gen:effective-density} below),
\[
 \Weff=(W+\delta_{\Sing})^{**}.
\]
Jensen's inequality gives $\Weff\ge W$, with strict inequality at full-rank
stresses for
the quadratic Frobenius cost (see \Figs~\ref{fig:intro-singular-stresses}
and~\ref{fig:wave-cone-gauge-ball}). The predicted functional on
stress--material pairs is then
\begin{equation}\label{eq:stress-material-gamma-intro}
 \Joint_0(\tau,\mu)=
 \begin{cases}
  \displaystyle\int_{\Ob}\Weff(\sigma)\,d\mu,
       & \text{if }\tau=\sigma\mu\ \text{and }-\Div\tau^0=F,\\[1em]
  +\infty, & \text{otherwise}.
 \end{cases}
\end{equation}

\noindent\textbf{The lower bound.}
For a convex cost $W$, classical lower semicontinuity gives the lower
bound $\int_{\Ob}W(\sigma)\,d\mu$ at a stress measure $\tau=\sigma\mu$ with
$-\Div \tau^0 = F$.
For every finite convex superlinear $W$, we prove
the stronger lower bound proposed by
\AuthorName{Bouchitt\'e}~\cite[\S4, (4.3)]{Bouchitte01}, i.e.,
\begin{equation}\label{eq:superlinear-lower-intro}
(\Gamma\text{-}\liminf_{\varepsilon \downarrow 0} \Joint_\varepsilon)(\tau,\mu)
 \;\ge\; \int_{\Ob}\Weff(\sigma)\,d\mu .
\end{equation}
\AuthorName{Babadjian}, \AuthorName{Iurlano} \& \AuthorName{Rindler} (BIR) established the corresponding compliance lower bound for the quadratic
Frobenius cost $W(a)=\tfrac12|a|^2$ in
$d=2,3$~\cite[\Prop~3.2]{BabadjianIurlanoRindler23}. More recently,
\AuthorName{Andreakis},
\AuthorName{Iurlano} \& \AuthorName{Rindler} extended it to the complementary energy
$W(a)=\tfrac12 \la\Hooke^{-1}a,a\ra$ associated with a positive-definite Hooke
law $\Hooke$ in every
dimension~\cite[\Prop~3.2]{AndreakisIurlanoRindler26}.\footnote{Examples beyond
quadratic forms include the squared operator
norm $W(a)=\max_i|\lambda_i(a)|^2$, which has quadratic growth by equivalence of norms. In Ramberg--Osgood
elasticity the
complementary energy can grow quadratically under hydrostatic loading
and superquadratically in shear~\cite[(13)]{KneesSandig05}. For finite
convex $W$, superlinearity is equivalent to finiteness of the stored
energy $j=W^*$ at every strain~\cite[\Cor~13.3.1]{Rockafellar70}. For example,
consider the exponentially stiffening stored energy
$j(e)=\exp(|e|)-1-|e|$. Its complementary stress energy is
$W(a)=(1+|a|)\log(1+|a|)-|a|$.}
In \S~\ref{ssec:joint-lower}
we combine the superposition theorem from \AuthorName{Gennaioli} \&
\AuthorName{Rindler}'s solution of the vanishing mass conjecture~\cite[\Thm~1.6]{GennaioliRindler26}
with the localization of Young measure concentrations by
\AuthorName{Arroyo-Rabasa} \& \AuthorName{Aussedat}~\cite[\Thm~A and
\Prop~2.17]{ArroyoRabasaAussedat26}. Applying both results to the
stress and the material together allows us to treat nonhomogeneous costs.\medskip

\noindent\textbf{The upper bound.}
For the upper bound we assume in addition that $W$ has upper $p$-growth at infinity, so there exists $C>0$ such that
\begin{equation}\label{eq:phi-growth}
 \pUpper{\sym}.
\end{equation}
In contrast with the homogeneous setting from~\cite[(2.1)--(2.4)]{BouchitteButtazzo01}, we do not require a $p$-coercive bound for $W$, which allows
logarithmic costs and the Ramberg--Osgood
model (see \Rem~\ref{rem:growth-examples} and \Ex~\ref{ex:ramberg-osgood}).
Fix a finite-energy stress--material design $(\sigma\mu,\mu)$
satisfying $-\Div (\sigma\mu)^0=F$. To recover this pair, we must realize
\emph{both} its material distribution and its total stress at the
effective cost predicted by the lower bound.
For any sequence $\varepsilon_n\downarrow0$,
we construct connected Lipschitz bodies
$\omega_n\in\OO_{\varepsilon_n}$ and stress densities $\sigma_n$
satisfying~\eqref{eq:equilibrium} such that
$(\sigma_n\mu_n,\mu_n)\ws(\sigma\mu,\mu)$
as in~\eqref{eq:topology} and
\[
\limsup_{n\to\infty}\int_\Omega W(\sigma_n)\,d\mu_n
       \;\le\;\int_{\Ob}\Weff(\sigma)\,d\mu ,
       \qquad \mu_n=\mu_{\omega_n}.
\]
Notice that diffuse material distributions $\mu=m\,\Ld$ are allowed,
in which case the material becomes finely distributed according to
the density $m$.\medskip

For the quadratic costs discussed above, \AuthorName{Babadjian},
\AuthorName{Iurlano} \&
\AuthorName{Rindler}~\cite[\Thm~1.1(ii)]{BabadjianIurlanoRindler23}
and \AuthorName{Andreakis}, \AuthorName{Iurlano} \&
\AuthorName{Rindler}~\cite[\Thm~1.1(ii)]{AndreakisIurlanoRindler26}
constructed recovery sequences for prescribed minimizing
material distributions $\mu$. A key ingredient in their proofs is
the optimality condition of \AuthorName{Bouchitt\'e} \&
\AuthorName{Buttazzo}~\cite[\Thm~2.3(ii), (2.14)]{BouchitteButtazzo01},
which implies that the effective energy density
$\Weff(\sigma)$ must be constant $\mu$-almost everywhere for such minimizers.
For an arbitrary prescribed pair, this property can fail. For instance,
replace $(\sigma,\mu)$ by $(\sigma/\theta,\theta\mu)$
for a smooth probability density $\theta>0$
with respect to $\mu$.
This preserves the total stress and hence the PDE, while  $\Weff(\sigma/\theta)=\theta^{-p}\Weff(\sigma)$
in the $p$-homogeneous case.
The two results above are stated on $C^2$ domains. For quadratic costs we allow Lipschitz
domains and balanced loads in $W^{-1,2}(\R^d;\R^d)$ with Lebesgue-null support in $\Ob$, acting on $\partial\Omega$ or
inside $\Omega$. For costs with two-sided $p$-growth, finite-energy designs of arbitrarily small volume
also require balance, $F\in W^{-1,p}(\R^d;\R^d)$ and $|\spt F|=0$
(see Remarks~\ref{rem:intro-boundary-loads} and~\ref{rem:intro-interior-loads} below).

In discussing the upper bound,
BIR raised the following question.

\begin{question}[{\cite[\S1.1, following \Thm~1.1]{BabadjianIurlanoRindler23}}]
\emph{``Hence, the question is whether one can find a recovery
sequence that admits the mass constraint and loading exactly.''}
\end{question}

BIR argue that \emph{``it seems likely that for any recovery construction
of shapes $\omega_\varepsilon$ the Korn--Poincar\'e constant
tends to $+\infty$''}. The issue in this context is that, without a uniform Korn--Poincar\'e estimate on the recovering domains,
solving $-\Div(e(v)\ind_\omega)=F-F'$ in $\R^d$ to correct an approximate load $F'$ may not yield a small corrector $u=e(v)$.

Here we answer BIR's question affirmatively, even when both the material
distribution and the total stress are prescribed.
Under our load and growth assumptions, our construction replaces the Korn--Poincar\'e inequality on thin
domains by an $L^p$ filling estimate of flat-norm type in $\Omega$.
The difficulty is to satisfy both constraints at once, since the load must be corrected within the exact volume
regime.
More precisely, let $g$ be any $L^p$ stress carrying the residual $H=F-F'$, so that $-\Div g^0=H$ in $\R^d$.
In the scaling of~\eqref{eq:scaling} we can find $u$ with
\[
 -\Div u^0=H\quad\text{in }\R^d,\qquad |\{u\ne0\}|<\varepsilon,\qquad
 \varepsilon^{1-\frac1p}\,\|\,\gauge(u)\,\|_{L^p}\le\int_\Omega\gauge(g)\,dx+o(1)
\]
as $\varepsilon\downarrow0$, where $\gauge$ is the singular stress gauge norm
(see the global filling corollary, \Cor~\ref{cor:intro-global-filling}).
Moreover, since the prescribed pair may not be optimal,
we deal with nonconstant effective densities $\Weff(\sigma)$ cell by cell. This
allows us to separate the problem of
attaining the effective cost of a constant stress in the
interior of a cell from that of matching the prescribed
load on its boundary.
We sketch the cell problem below, as it illustrates the probabilistic component behind the recovery construction.\medskip

\noindent\emph{Sketch of the upper bound in a single cell.}
The construction rests on a simple probabilistic argument.
By the mixture formula for $\Weff$ and the superlinearity of $W$, a fixed stress $a\in\sym$ admits a finite optimal convex
decomposition into singular stresses:
\[
 a=\sum_{i=1}^N\lambda_i a_i,\qquad
 \Weff(a)=\sum_{i=1}^N\lambda_i W(a_i),\qquad
 a_i\in\Sing,\quad \lambda_i>0,\quad \sum_i\lambda_i=1.
\]
Crucially, by Carathéodory's theorem, $N \lesssim d^2$. Choosing a unit vector $\xi_i\in\ker a_i$ and observing that
$-\Div(a_i\psi(x\cdot\xi_i))=0$ for every bounded periodic
profile $\psi$, we may laminate the values $\{0,a_i\}$ with $a_i$ on thin periodic
material layers normal to $\xi_i$.
Each family is then divergence-free in the interior of the unit cell $Q$.

For a fixed volume fraction $\theta$, let $\psi_i$ be
the $1$-periodic extension of $\ind_{(0,\theta_i)}$,
where $\theta_i=\theta\lambda_i$.
We translate the laminates by independently and uniformly distributed
$s_i \in \R/\Integers$. For $t>0$, we have
\[
 I_i(x)=\psi_i\Big(\frac{x\cdot\xi_i}{t}+s_i\Big),
 \quad u(x)=\theta^{-1}\sum_i a_i I_i(x)
 \quad\Longrightarrow\quad \Expect[u(x)]=a.
\]
Independence of the translations gives
\[
 \Expect[I_i(x)I_j(x)]
 =\Expect[I_i(x)]\,\Expect[I_j(x)]
 =\theta_i\theta_j\qquad(i\ne j).
\]
Integrating over $x \in Q$ and summing over $i<j$, we find a choice of
translations $s_i$ for which the crossings occupy a volume fraction of at most $\sum_{i<j}\theta_i\theta_j
\le \tfrac12\theta^2$.
Moreover, the stress per unit material $\theta u$
takes values among the subset sums of $a_1,\ldots,a_N$.
For this fixed mixture there are at most $2^N$ such sums,
so that $|W(\theta u)|\le C$ uniformly in $\theta$. Now, for a general cost $W$,
the material-free analogue of~\eqref{eq:scaling} reads
\begin{equation}\label{eq:scaling_W}
 \frac1\varepsilon\int_{\omega_\varepsilon}W(\varepsilon u_\varepsilon)\,dx
 =\int_{\omega_\varepsilon}W(\sigma_\varepsilon)\,d\mu_\varepsilon.
\end{equation}
Thus, the set where two or more material laminates cross each other
(\Figs~\ref{fig:intro-singular-stresses}, \ref{fig:recovery-grid}
and~\ref{fig:phase-overlap}) contributes at most
\[
 \frac1\theta\int_{\text{crossings}}|W(\theta u)|\,dx
 \le C\frac{|\text{crossings}|}{\theta}\le\frac C2\theta.
\]
Outside the overlaps, each occupied point carries a single
stress $a_i$. Since the volume fraction of each family tends to
$\theta_i$ as $t\downarrow0$, uniformly in the translations,
we recover the cost $\sum_i\lambda_i W(a_i)=\Weff(a)$
in the limit $\theta\downarrow0$
by the layer lemma (\Lem~\ref{lem:layers}) and the cost estimate in \Rem~\ref{rem:layer-cost}.\medskip

\noindent\emph{Why a superposition argument is not enough.}
Suppose the limit structure $(\tau,\mu)$ is already supported on a smooth
surface, even a smooth curve. Could one preserve the load from the outset by thickening the limiting
structure? \AuthorName{Bouchitt\'e}~\cite[proof of \Cor~3.5]{Bouchitte01}
proposed to obtain the upper bound for rectifiable limits by
first thickening smooth hypersurfaces.
The delicate point is to preserve the prescribed load $F$ at vanishing
additional cost. This difficulty already arises for a single
straight bar, quite apart from the question of whether symmetric
stresses admit a \AuthorName{Smirnov}-type decomposition
(cf.~\cite[\Thm~C]{Smirnov94}).

\begin{figure}[!htbp]
\centering
\includegraphics[width=0.9\linewidth]{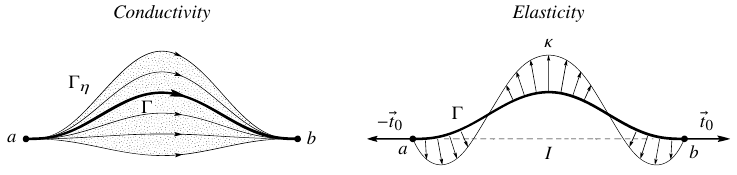}
\caption{(Left) The arc $\Gamma$ and nearby arcs $\Gamma_\eta$ with
the same oriented endpoints carry
$-\Div q_{\Gamma_\eta}=\delta_b-\delta_a$. (Right) The straight bar $I$
(dashed) under the end forces $\pm\vec t_0$. Bending it introduces an additional
curvature force (arrows) $\kappa$.}
\label{fig:flux-curvature}
\end{figure}

Let $\Gamma$ be a smooth arc from $a$ to $b$, with unit tangent
$\vec t$ and arclength parameter $s$.
In the conductivity model, one can spread the flux
$q_\Gamma=\vec t\,\Haus^1\restr\Gamma$ by averaging over nearby
arcs $\Gamma_\eta$ with the same oriented endpoints, without
changing its divergence.
In the elasticity model, the same arc under unit tension carries the
stress $\tau_\Gamma=(\vec t\otimes\vec t)\,\Haus^1\restr\Gamma$.
Bending the straight bar $I=[a,b]$ into $\Gamma$ introduces a curvature
force even if both end tangents are kept fixed
(cf.~\cite[p.~1598]{BouchitteGangboSeppecher08} and~\cite[\S5]{ArroyoRabasaNobiliViolo26}).
In geometric terms $-\Div q_\Gamma$ is the boundary of the
current carried by $\Gamma$, whereas $-\Div\tau_\Gamma$ is
the first variation of the associated varifold~(\Fig~\ref{fig:flux-curvature}).~\medskip

\noindent\textbf{The stress--material $\Gamma$-limit.}
As we have already discussed, superlinearity of the cost $W$ is sufficient to
ensure weak-$*$ precompactness in $\Meas(\Ob;\sym)\times\Prob(\Ob)$
as $\varepsilon\downarrow0$ for a family
$\{(\tau_\varepsilon,\mu_\varepsilon)\}_{\varepsilon}$ satisfying
the energy bound
\[
	\limsup_{\varepsilon \downarrow 0} \, \Joint_\varepsilon(\tau_\varepsilon,\mu_\varepsilon) < + \infty \qquad (0 < \varepsilon < |\Omega|).
\]
If $(\tau,\mu)$ is a weak-$*$ accumulation point, then
$\tau=\sigma\mu$ for some $\sigma \in L^1(\mu;\sym)$.
This makes the weak-$*$ topology a natural choice for the $\Gamma$-limit.
The upper $p$-growth bound at infinity on $W$, together
with the regularity $F\in W^{-1,p}(\R^d;\R^d)$ of the balanced load, ensures
that the $\Gamma$-limit is nontrivial.
The stress density $\sigma$ of the limiting stress measure
$\tau$ may fail to belong to $L^p(\mu;\sym)$,
unless a matching lower $p$-growth bound
$c(|a|^p - 1) \le W(a)$ holds.

The compliance of $\mu$ is the least energy among the stresses that $\mu$ can carry in equilibrium with the
load, so its $\Gamma$-limit concerns only optimal stresses (but not optimal material designs). We prove more, namely that every equilibrated stress of
finite energy can be recovered together with its material. The main result is the following:

\begingroup
\setlength{\abovedisplayskip}{7pt plus 2pt minus 2pt}
\setlength{\belowdisplayskip}{7pt plus 2pt minus 2pt}
\setlength{\belowdisplayshortskip}{5pt plus 1pt minus 2pt}
\begin{maintheorem}[Stress--material $\Gamma$-limit]\label{thm:stress-material}
Let $\Omega\subset\R^d$ be a bounded connected Lipschitz
domain, let $1<p<\infty$, and let
$F\in W^{-1,p}(\R^d;\R^d)$ be balanced against rigid motions as in~\eqref{eq:balanced-load}, with
$\spt F\subset\Ob$ and $|\spt F|=0$. Suppose that $W:\sym\to\R$ is convex, superlinear with
\[
\text{$W(a)\le C(1+|a|^p)$ for some $C>0$
and all $a\in\sym$.}
\]
Then, for the weak-$*$ topology in $\Meas(\Ob;\sym) \times \Prob(\Ob)$, it holds
\[
 \Gamma\text{-}\lim_{\varepsilon\downarrow0}\Joint_\varepsilon
     =\Joint_0.
\]
More precisely, for any sequence $\varepsilon_n\downarrow0$ with $0<\varepsilon_n<|\Omega|$, the
following bounds hold:
\begin{enumerate}[label=\textnormal{(\roman*)},leftmargin=1.8em,
                  topsep=.35em,itemsep=0pt,parsep=0pt]
\item \textup{Lower bound.}
Every sequence $(\tau_n,\mu_n)\ws(\tau,\mu)$ satisfies
\[
 \liminf_{n\to\infty}\Joint_{\varepsilon_n}(\tau_n,\mu_n)
     \ge \Joint_0(\tau,\mu).
\]
\item \textup{Upper bound.}
Every finite-energy pair $(\tau,\mu)$ is the weak-$*$ limit of
equilibrated designs $(\tau_n,\mu_n)$ of volume $\varepsilon_n$ satisfying
\[
 \limsup_{n\to\infty}\Joint_{\varepsilon_n}(\tau_n,\mu_n)
     \le \Joint_0(\tau,\mu).
\]
\end{enumerate}
\end{maintheorem}

\begin{remark}[Boundary loads]\label{rem:intro-boundary-loads}
For a balanced measure $F$ on $\partial\Omega$, the assumption $F\in W^{-1,p}(\R^d;\R^d)$ is equivalent to
$F\in W^{-1/p,p}(\partial\Omega;\R^d)$, the dual of $W^{1/p,p'}(\partial\Omega;\R^d)$ (\Rem~\ref{gen:surface-load}).
In particular, it holds for balanced $L^p$ tractions $F = f \, \Hd \restr \partial\Omega$ with $f \in L^p(\partial \Omega,\R^d)$. For $1 < p <d/(d-1)$, it holds for every finite balanced measure by Morrey's embedding. Under two-sided $p$-growth, it suffices that $F$ admit a single
finite-energy design:
\[
	\Joint_{\varepsilon_0}(\tau,\mu) < + \infty \quad \text{for some $\varepsilon_0 > 0$}.
\]
The Sobolev regularity cannot be dropped in general, already for $d = 2$ and the Euclidean cost $W(a)=|a|^2$. For the open unit ball $\Omega=B_1$, the atomic
measure $e_1(\delta_{e_1}-\delta_{-e_1})$ admits no $L^2$ filling and hence $\Joint_{\varepsilon} \equiv +\infty$ for
all $\varepsilon>0$. On the other hand,
$\Joint_0(\sigma\mu,\mu) < + \infty$ for the thin truss
$\mu=\tfrac12\Haus^1\restr[-e_1,e_1]$ and the stress $\sigma = 2(e_1 \otimes e_1)$.\end{remark}

\begin{remark}[Clamped elastic bodies]
\AuthorName{Bouchitt\'e} also allows the displacement to vanish on a compact set $\Sigma$~\cite[(2.1), (3.10)]{Bouchitte01}.
For a boundary clamp $\Sigma\subset\partial\Omega$, let $R=-\Div\tau^0-F$ be the reaction on $\Sigma$
of a finite-energy pair $(\tau,\mu)$ in mixed equilibrium.
If $-\Div g^0=F+R$ for some $g\in L^p(\Omega;\sym)$, then $F+R$ is balanced
and belongs to $W^{-1,p}(\R^d;\R^d)$. Its support lies in the null set $\spt F\cup\Sigma$.
Applying \Thm~\ref{thm:stress-material} to $F+R$ recovers $(\tau,\mu)$ with the same reaction at every step.
\end{remark}

\begin{remark}[Support of the load]\label{rem:intro-interior-loads}
Here, we allow the load to act inside $\Omega$ and it need not be a measure. The condition $|\spt F|=0$ is necessary.
Indeed, if $\omega\in\OO_\varepsilon$ carries $F$, then $\spt F\subset\overline\omega$ and hence
$|\spt F|\le\varepsilon$. Thus a load distributed over positive volume sets inside $\Omega$ cannot be carried
by designs of vanishing volume.
\end{remark}

\begin{corollary}[$\Gamma$-limit of the compliance]\label{cor:intro-compliance}
Under the assumptions of \Thm~\ref{thm:stress-material}, it holds
\[
\Gamma\text{-}\lim_{\varepsilon\downarrow0}\Compliance_\varepsilon=\Compliance_0
\]
with respect to the weak-$*$ topology on $\Prob(\Ob)$, where
\begin{equation}\label{eq:compliance-gamma-intro}
 \Compliance_0(\mu)=
 \inf\left\{\int_{\Ob}\Weff(\sigma)\,d\mu
    \;\middle|\; \sigma\in L^1(\mu;\sym),\
                  -\Div(\sigma\mu)^0=F\right\}.
\end{equation}
\end{corollary}
This follows from \Thm~\ref{thm:stress-material} by minimizing over the stress, since bounded-energy stress
measures are weak-$*$ relatively compact. It answers the question of \AuthorName{Bouchitt\'e} \& \AuthorName{Buttazzo} for
these loads and costs.
For quadratic $W$, this is \AuthorName{Bouchitt\'e}'s conjectured limit
(\S~\ref{ssec:elastic-compliance}). For
convex and superlinear $W=j^*$ satisfying~\eqref{eq:phi-growth}, it answers the question posed
in~\cite[\S1.2, second open question]{BabadjianIurlanoRindler23} on full
$\Gamma$-convergence for general integrands in arbitrary dimension.\medskip

\endgroup

\noindent\emph{Analysis for other PDE-constrained models.}
For convex superlinear costs with upper $p$-growth, \Thm~\ref{thm:general-gamma-intro}
gives the joint limit under $\A T^0=G$ in $\R^d$. The material limit follows from
\Cor~\ref{bir:liminf-p} and Step~\ref{rec:step-4.e} of \S~\ref{ssec:joint-proof}.
Here $\A$ is homogeneous of first order with constant coefficients and constant rank (see~\eqref{eq:standing}).
We assume that $G$ is a (balanced) distribution with $|\spt G|=0$ admitting a global $L^p$ filling
as in~\eqref{gen:load-p}. We require either a) controllability on a convex domain
or b) a finite-dimensional adjoint kernel on a connected Lipschitz domain.
The wave cone $\lam$ of $\A$ determines the effective density $\WA$ (see~\eqref{eq:mixture-general}).
For the divergence on symmetric stresses, $\lam=\Sing$.
In the scalar conductivity problem studied by \AuthorName{Bouchitt\'e} \&
\AuthorName{Buttazzo}~\cite[\S4]{BouchitteButtazzo01}, $\Lambda_{-\Div}=\R^d$ and
hence $\Weff_{-\Div}=W$, as observed for quadratic costs by
\AuthorName{Bouchitt\'e}~\cite[\Rem~2.5]{Bouchitte01}. For boundary
sources admitting a global $L^p$ flux, \Thm~\ref{thm:general-gamma-intro} gives joint recovery for every
admissible pair of flux and material measures of finite energy.
\Tab~\ref{tab:material-field-models} lists further applications.

\par\medskip
\noindent\begin{minipage}{\linewidth}
\centering\footnotesize
\renewcommand{\arraystretch}{.98}
\setlength{\tabcolsep}{3pt}
\setlength{\aboverulesep}{1pt}
\setlength{\belowrulesep}{1.14pt}
\begin{tabular*}{\linewidth}{@{\extracolsep{\fill}}lcll@{}}
\toprule
Model & Dimension & Field space $\X$ & Equation in $\R^d$ \\
\midrule
Conductivity ($m=1$) and vectorial transport
  & $d\ge2$ & $\Mat{m}{d}$ & $-\Div T^0=(f^1,\ldots,f^m)$ \\
Elastic equilibrium
  & $d\ge2$ & $\sym$ & $-\Div T^0=F$ \\
Shear distortions (trace-free stress)
  & $d\ge3$ & $\SymZero$ & $-\Div T^0=F$ \\
\midrule
Plastic slips (dislocation measure $\alpha$)
  & $d=3$ & $\Mat{3}{3}$ & $\Curl T^0=\alpha$ \\
Higher-gradient elasticity ($k\ge2$)
  & $d\ge2$ & $\R^m\otimes\operatorname{Sym}^k(\R^d)$ & $\Curl_k T^0=0$ \\
Homogeneous Maxwell equations
  & $d=4$ & $\bigwedge^2\R^4$ & $\mathrm d_2 T^0=0$ \\
Real $q$-currents with prescribed boundary
  & $1\le q<d$ & $\bigwedge_q\R^d$ & $\partial_q T^0=G$ \\
\bottomrule
\end{tabular*}
\captionsetup{hypcap=false,skip=3pt,font=footnotesize}
\captionof{table}{Here $T=\sigma\mu$, $\sigma\in L^1(\mu;\X)$.
The first three rows use \Thm~\ref{thm:general-gamma-intro}\textup{(ii)}
on connected Lipschitz domains, the last four \textup{(i)} on convex domains.
We allow interior measures $\alpha$ with $|\spt\alpha|=0$ and a global $L^p$ filling.
See \Tab~\ref{tab:standard-operators} for potentials.}
\label{tab:material-field-models}
\end{minipage}\par

\compactbody
\section{Main results}\label{sec:main}

\subsection{The filling problem}\label{ssec:filling-intro}

The upper bound in \Thm~\ref{thm:stress-material} hinges on a \emph{filling problem} of
independent interest, closely related to the structure of PDE-constrained measures.
Our starting point is \AuthorName{Beckmann}'s formulation of optimal transport.
Given a balanced source $f\in\Meas(\Ob)$ on a convex domain $\Omega$
and a norm $c$ on $\R^d$, one seeks a flux of least cost
\[
 \|f\|_{\mathrm{KR},\Omega}
 = \min\left\{ \; \int_{\Ob} c(\tau) \;\middle|\;
 \tau\in\Meas(\Ob;\R^d),\;
 -\Div\tau^0=f \; \right\}.
\]
The minimum is the Kantorovich--Rubinstein norm of $f$ associated
with the distance $c(x-y)$.
We seek a counterpart for general linear constraints, including the
prescribed divergence of a symmetric stress in elasticity and the
prescribed curl of a plastic distortion in crystal plasticity. \emph{No claim about existence of transport plans or superposition principles is made.}

Let $\X$ and $\Y$ be finite-dimensional inner product
spaces. Here and in all that follows we fix a norm $\cost{\cdot}$ on $X$, and we keep the notation $|\cdot|$ for the Euclidean norm. We write $\Meas(\Ob;\X)$ to denote the space of $\X$-valued measures $T$ on $\Ob$ with finite mass
\[
	\Mbf(T) = \int_{\Ob}\; \cost{\frac{dT}{d|T|}}\,d|T|.
\]
Notice that the space of vector-valued measures does not depend on the chosen norm.

\begin{problem}[Filling problem for thin structures]\label{prob} Let $1 \le p < \infty$.
Given $G\in\D'(\Omega;\Y)$ with $G=\A g$ for some $g\in L^p(\Omega;\X)$,
consider the distributional equation
\begin{equation}\label{eq:A}
\A T=G\quad\text{in }\Omega.
\end{equation}
For which operators $\A$ can we find, given $\eta,\varepsilon>0$, an $L^p$ filling $T_w=w\,\Ld$ such that
\[
 |\NZ w|<\eta,\qquad |\NZ w|^{p-1}\int_\Omega\gauge(w)^p\,dx\le\Fp(G)^p+\varepsilon<\infty\,?
\]
Here $\NZ w=\{w\ne0\}$. The gauge $\gauge$ and the filling cost $\Fp$ are defined below.
\end{problem}

To study \Probl~\ref{prob} we introduce flat $\A$-chains, in analogy
with Federer--Fleming currents. We consider the homogeneous constant-coefficient operator
\begin{equation}\label{eq:operator}
 \A =\sum_{|\alpha|=k} A_\alpha\partial^\alpha,
 \qquad A_\alpha\in\Lin(\X;\Y),\qquad k\ge1.
\end{equation}
Its principal symbol is (up to the complex factor $\mathrm i^k$)
\[
\Asymb(\xi)=\sum_{|\alpha|=k}\xi^\alpha A_\alpha, \qquad \xi \in \R^d, \quad \xi^\alpha = \xi_1^{\alpha_1} \cdots \xi_d^{\alpha_d}.
\]
When $p=1$, \Probl~\ref{prob} is the analogue of finding a rectifiable current $T$ of least mass with prescribed boundary $\partial T=G$.
Whenever $\A T=G$, we call $G$ the \emph{$\A$-boundary} of $T$ and $T$ a \emph{filling} of $G$.
The normal $\A$-chains $\NormalChains(\Omega)$ are the measures $T\in\Meas(\Omega;\X)$ with $\A T\in\Meas(\Omega;\Y)$.
Their mass closure consists of the flat $\A$-chains of finite mass. We denote the space of their $\A$-boundaries by $\Load$. Thus
\[
 \FlatChains(\Omega)=\overline{\NormalChains(\Omega)}^{\,\Mbf},\qquad \Load=\A(\FlatChains(\Omega)).
\]
These form a subspace of the distributions of order at most $k$, which in general strictly contains the measure-valued boundaries $\A(\NormalChains(\Omega))$. By density of $C_c^\infty(\Omega;\X)$ in $L^1(\Omega;\X)$, $\Load$ contains the $\A$-boundaries of all $\A$-chains with integrable densities. Conversely, under the constant rank assumption
(cf.~\cite{FonsecaMuller99} for first-order operators)
\begin{equation*}\tag{CR}\label{eq:standing}
 \rank\Asymb(\xi) = r_0 \quad \forall \xi \in S^{d-1},
\end{equation*}
every flat $\A$-chain of finite mass has the same boundary as an
integrable field. In other words, we prove in
\Prop~\ref{prop:load-completion} that
\begin{equation}\label{eq:intro-representation}
 \Load=\A(L^1(\Omega;\X)).
\end{equation}

A plane wave $a\,\phi(x\cdot\xi)$ is $\A$-free for every locally integrable profile $\phi: \R \to \R$ precisely when $\Asymb(\xi)a=0$.
We are thus led to consider the wave cone
\[
 \Lambda\coloneqq\lam
          =\bigcup_{\xi\ne0}\ker\Asymb(\xi)
\]
and the spanning property
\begin{equation*}\tag{SP}\label{eq:spanning}
 \Span\lam=\X.
\end{equation*}
Condition~\eqref{eq:spanning} lets us write any $a \in X$  as a mean of wave-cone amplitudes, and hence also as the expectation of a sum of $\A$-free plane waves.
\begin{remark}[Divergence and curl]\label{rem:example}
Divergence on rectangular or symmetric matrices and row-wise curl
satisfy~\eqref{eq:standing} and~\eqref{eq:spanning}. For symmetric
stresses the wave cone is precisely the set $\Sing$ of singular
matrices used to define $\Weff$. For curl it consists
of the matrices of rank at most one.
\end{remark}

\begin{figure}[!bp]
  \centering
  \includegraphics[width=0.7\linewidth]{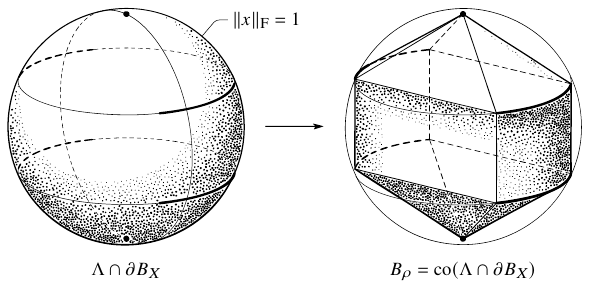}
  \caption{An illustrative wave cone $\Lambda$ meets the Frobenius unit sphere $\sphere$ (left, in bold arcs and the poles). The convex hull of this intersection is the gauge
    unit ball $\gaugeball$ (shaded on the right).}
  \label{fig:wave-cone-gauge-ball}
\end{figure}
 For a convex cost $W : X \to \R$, we define its wave-cone convexification
\begin{equation}\label{eq:mixture-general}
\WA(a) = \inf \left\{ \; \int_\Lambda W \, d\nu \; \middle| \; \nu \in \ProbOne(\Lambda), \; \la \nu, \bary\ra  = a \; \right\}.
\end{equation}
This is the largest convex function that agrees with $W$ on $\Lambda$ and thus (cf. \Rem~\ref{rem:example}) it extends \AuthorName{Bouchitt\'e}'s vanishing elastic cost to the setting~\eqref{eq:A}. Applying this construction to the norm $\cost{\cdot}$ of $X$ gives the \emph{wave-cone gauge} and its closed unit ball (see Fig.~\ref{fig:wave-cone-gauge-ball})
\[
 \gauge\coloneqq\overline{\cost{\cdot}}_\A,\qquad
 \gaugeball=\conv\{a\in\Lambda:\cost a\le1\}.
\]
 In layman's terms, $\gauge(a)$ is the least value of
$\sum_i\cost{a_i}$ over decompositions $a=\sum_i a_i$ into wave-cone
amplitudes $a_i \in \Lambda$.
Thus, the spanning property \eqref{eq:spanning} is equivalent to $\gauge$ being a norm.
With these considerations in mind, we write
\[
 \M(T)\coloneqq\int_\Omega
       \gauge\left(\frac{dT}{d|T|}\right)\,d|T|
\]
for the (possibly infinite) gauge mass of a measure $T\in\Meas(\Omega;\X)$.
For $G\in\D'(\Omega;\Y)$, the least gauge mass of a filling defines the
\emph{homogeneous flat $\A$-norm}
\[
 \F(G)\coloneqq\inf\left\{\;\M(T)\;\middle|\;
      T\in\Meas(\Omega;\X),\ \A T=G\text{ in }\Omega\;\right\}.
\]
For $1\le p<\infty$, we also define a $p$-filling cost
(see \S\ref{ssec:lp-filling})
\begin{equation}\label{eq:Fp}
 \Fp(G)=\inf\left\{\; \int_\Omega\gauge(w)\,dx \; \middle| \;
          w \in L^p(\Omega;\X),\quad\A \Tv{w}=G \; \right\},
\end{equation}
where we used the shorthand notation $T_w = w \, \Leb^d$.
Both quantities are defined with the usual convention assigning the value $+\infty$ when their solution sets on the right-hand side are empty.
Under \eqref{eq:standing} and \eqref{eq:spanning}, the corollary on fillings of finite gauge mass (\Cor~\ref{cor:wave-span}) shows that the infimum defining $\F(G)$ is attained and that
\[
 \F_1(G)= \F(G) \qquad(G\in\Load).
\]
The inclusion $L^p\subseteq L^1$ gives $\F_1(G)\le\Fp(G)$.
For every $L^p$ filling $w$ of $G$, H\"older's inequality reveals the scaling law
\begin{equation}\label{eq:holder}
 \Fp(G)^p \le\left(\int_\Omega\gauge(w)\,dx\right)^p
 \le |\NZ{w}|^{p-1}\int_\Omega\gauge(w)^p\,dx.
\end{equation}
For $p>1$ and $\gauge(w)\in L^p(\Omega)$, equality in the second inequality holds precisely when $\gauge(w)$ is constant almost
everywhere on $\NZ{w}$. For $p=1$, the second inequality is an identity.

We characterize the operators for which every admissible
boundary has an almost optimal filling on an arbitrarily small carrier.
We also determine the sharp asymptotic cost of the rescaled $p$-fillings.
\begin{maintheorem}[Optimal fillings on small carriers]\label{thm:intro-filling}
Let $\Omega\subset\R^d$ be nonempty, bounded and open and let $\A$ be a constant-rank operator.
Then the following are equivalent.
\begin{enumerate}[label=\textnormal{(\roman*)},ref=\textnormal{(\roman*)},
 leftmargin=1.8em,topsep=.3em,itemsep=.25em,parsep=0pt]
\item\label{it:filling-spanning} $\mathrm{span} \, \Lambda_\A = X$.
\item\label{it:filling-endpoint} For every $G \in \Load$ and $\eta,\varepsilon>0$,
there exists $v\in L^1(\Omega;\X)$ with
\begin{equation}\label{eq:thin-filling}
 \A \Tv{v}=G\quad\text{in }\Omega,\qquad |\NZ{v}|<\eta,\qquad \int_\Omega\gauge(v)\,dx\le\F_1(G)+\varepsilon.
\end{equation}
\item\label{it:filling-rectifiable} For every $G\in\Load$ and $\varepsilon>0$, there exists a
$(d-1)$-rectifiable filling $T\in\Meas(\Omega;\X)$, carried by countably many affine hyperplanes, such that
\[
 \A T=G,\qquad \M(T)\le\F_1(G)+\varepsilon.
\]
\end{enumerate}
More generally, under these equivalent conditions we have, for every
$1\le p<\infty$ and $G\in\D'(\Omega;\Y)$,
\begin{equation}\label{eq:ld-filling}
 \lim_{\eta\downarrow0}\CarrierCost_\eta(G)=\Fp(G)^p,
\end{equation}
where
\begin{equation}\label{eq:carrier-cost}
 \CarrierCost_\eta(G)\coloneqq
 \inf\left\{\; \eta^{p-1}\int_\Omega\gauge(w)^p\,dx \;\; \middle| \;\;
 \begin{aligned}
 &w\in L^p(\Omega;\X), \\
 &\A \Tv{w}=G,\\
 &|\NZ{w}|<\eta
 \end{aligned}
  \;\; \right\}.
\end{equation}
\end{maintheorem}

For boundary loads we need the equation on all of $\R^d$:

\begin{corollary}[Global fillings]\label{cor:intro-global-filling}
Let $\Omega\subset\R^d$ be bounded and open, let $1\le p<\infty$, and suppose that $\A$ satisfies
\eqref{eq:standing} and \eqref{eq:spanning}. For every $g \in L^p(\Omega;\X)$ and $\varepsilon>0$, there is
$\eta_0>0$ such that, for each $0<\eta<\eta_0$, there exists
$w\in L^p(\Omega;\X)$ satisfying
\begin{equation}\label{eq:global}
 \begin{gathered}
 \A (w^0 - g^0) = 0 \text{ in }\R^d,\qquad
 |\NZ{w}|<\eta,\qquad
 \eta^{p-1}\int_\Omega\gauge(w)^p\,dx
 \le
 \left(\int_\Omega\gauge(g)\,dx\right)^p+\varepsilon.
\end{gathered}
\end{equation}
Here $(\cdot)^0$ denotes the extension by zero outside $\Omega$.
\end{corollary}

\subsection{\texorpdfstring{$\A$}{A}-free concentrations, truncations and supports}\label{ssec:results}

Under \eqref{eq:standing} and \eqref{eq:spanning}, \Thm~\ref{thm:intro-filling} has a simple
interpretation in terms of $\A$-free constraints: truncating an $\A$-free field $u$ on $\Omega$ to a subregion $\omega$ usually creates
a defect in its differential constraint. Patching the defect by an almost optimal thin filling $w$ of $\A(\ind_{\Omega \setminus \omega} \, u)$ gives
\[
 v = \ind_\omega \, u + w,\qquad \A v= 0.
\]
When $\|u\|_{L^1(\Omega \setminus \omega)}$ is small, \Thm~\ref{thm:intro-filling}
gives a filling $w$ of small mass and with a small carrier. The
resulting field $v$ is $\A$-free and close to $u$ in $L^1$.

\begin{definition}[Concentrating and vanishing sequences]\label{cr:def-regular}
Let $(u_n)$ be bounded in $L^1(\Omega;\X)$. We call it \emph{concentrating} if (cf.~\cite{GennaioliRindler26})
\[
\text{$u_n\to0$ in measure.}
\]
Adapting~\cite[\Def~1.1]{ArroyoRabasaNobiliViolo26} without the normalization $\|u_n\|_1=1$, we call it \emph{vanishing} if there are open sets $\omega_n\subset\Omega$ with
\[
 \int_{\Omega \setminus \omega_{n}} |u_n|\,dx = 0 \qquad \text{and} \qquad |\omega_n|\longrightarrow0.
\]
A vanishing sequence is \emph{regular} if the sets can be chosen so that
\begin{equation}\label{cr:regular}
 \spt_\Omega u_n\subset\omega_n,\qquad
 \partial\Omega\subset\partial\omega_n,\qquad
 \partial_\Omega\omega_n\ \text{is a compact smooth hypersurface}.
\end{equation}
Here $\spt_\Omega$ denotes relative closed support and $\partial_\Omega\omega=\partial\omega\cap\Omega$.
\end{definition}
Every vanishing sequence is concentrating. The next theorem gives the converse up to an asymptotic $L^1$ perturbation:

\begin{maintheorem}[Vanishing concentrations]\label{thm:main}\label{cr:thm-carrier}
Let $\Omega\subset\R^d$ be bounded and open, and let $\A$ satisfy
\eqref{eq:standing} and \eqref{eq:spanning}. For every concentrating sequence $(u_n)$ of $\A$-free fields there exists an $\A$-free vanishing sequence $(v_n)$ such that
\[
 \|v_n-u_n\|_{L^1(\Omega)}\longrightarrow0.
\]
\end{maintheorem}

The carriers in \Thm~\ref{thm:main} may be dense in $\Omega$.
When can we also make the closed supports small while preserving
the equation on all of $\R^d$?\footnote{The input of an LLM
was crucial in identifying algebraic controllability as the necessary
and sufficient condition for this small support property.}

\begin{maintheorem}[Vanishing supports]\label{thm:regular-main}
Assume only that $\A$ satisfies~\eqref{eq:standing}.
The following are equivalent.
\begin{enumerate}
\item $\A$ is algebraically controllable (see Appendix~\ref{app:criterion}).
\item On every bounded connected Lipschitz domain $\Omega$,
every concentrating sequence $(u_n)$ of $\A$-free fields admits a regular vanishing sequence $(v_n)$ of $\A$-free fields such that
\begin{equation}\label{eq:regular}
 \|v_n-u_n\|_{L^1(\Omega)}\longrightarrow0,\qquad
 \A(v_n^0-u_n^0)=0\quad\text{in }\R^d\quad\text{for every }n.
\end{equation}

\end{enumerate}
In \textup{(ii)} the sets $\omega_n$ in~\eqref{cr:regular} may be chosen connected, with relative boundaries consisting of finitely many disjoint spheres. If \eqref{eq:spanning} is assumed, the equivalence holds even without the global identity in~\eqref{eq:regular}.
\end{maintheorem}

Following~\cite[(1.3)--(1.4)]{ArroyoRabasaNobiliViolo26}, we say that a concentrating sequence
$(u_n)$ generates the \emph{concentration pair} $(\lambda,\nu_x^\infty)$ if
\begin{equation}\label{eq:concentration-pair}
 \left(x\mapsto\left(x,\frac{u_n(x)}{|u_n(x)|}\right)\right)_\#
 \bigl(|u_n|\Ld\restr\NZ{u_n}\bigr)\ws\lambda(dx)\,\nu_x^\infty(dz)
 \quad\text{in }\Measp(\Ob\times\sphere).
\end{equation}
Such a limit exists along a subsequence. Its first marginal $\lambda$ records where the $L^1$ mass
concentrates, and $\nu_x^\infty\in\Prob(\sphere)$ records its distribution among directions on the
Euclidean unit sphere at $\lambda$-a.e.\ $x$.

\begin{corollary}[Recovery of concentration pairs]\label{cor:concentration-pairs}
Assume~\eqref{eq:standing} and~\eqref{eq:spanning}. On every bounded open
$\Omega$, each concentration pair generated by concentrating $\A$-free fields is also generated by a vanishing
sequence of $\A$-free fields. Moreover, $\A$ is algebraically controllable if and only if these generators
can be chosen regular for every such domain and every such pair.
\end{corollary}
In particular, this applies when $\lambda\ll\Ld$, the case of diffuse concentrations singled out
in~\cite[\S1.2, third open question]{BabadjianIurlanoRindler23}.

\begin{remark}[Controllability for the compliance model]
The operator $-\Div$ on symmetric stress fields is controllable. Its formal adjoint is the symmetric gradient, whose kernel consists of infinitesimal rigid motions. In particular, the vanishing support theorem applies to elastic stresses. More
generally, an operator whose formal adjoint $\A^*$ has a finite-dimensional nullspace
\[
N(\A^*) = \{u\in\D'(\R^d;\Y):\A^*u=0\},
\]
is controllable. In dimension two, every first-order operator
satisfying \eqref{eq:standing} and \eqref{eq:spanning} is controllable. See
the complex surjectivity criterion (\Prop~\ref{cr:prop-surjectivity}) and the corollaries on symmetric divergence
and planar operators (\Cors~\ref{cr:cor-stresses} and~\ref{cr:cor-2d}).
In dimension three, $\dev\Curl$ provides a counterexample
(\S~\ref{cr:ssec-standard-operators}).
\end{remark}

\subsection{The general field--material \texorpdfstring{$\Gamma$}{Gamma}-limit}\label{ssec:compliance-intro}

The lower bound holds for superlinear convex costs.
\begin{lemma}[Compactness and lower bound]\label{prop:lower}
Let $\A$ be of first order and satisfy~\eqref{eq:standing}.
Fix $G\in\D'(\R^d;\Y)$. Let $\omega_n\subset\Omega$ be measurable sets with positive Lebesgue measure and
$\sigma_n\in L^1(\mu_{\omega_n};\X)$ satisfy
\[
 \A(\sigma_n\,\mu_{\omega_n})^0=G\quad\text{in }\R^d,\qquad
|\omega_n| \longrightarrow0.
\]
Suppose $W:\X\to\R$ is convex and superlinear. Write $\mu_n = \mu_{\omega_n}$ and further suppose that
\[
\sup_n\int W(\sigma_n)\,d\mu_n<+\infty.
\]
Then the following hold:
\begin{itemize}
\item The sequence $(\mu_n,\sigma_n \, \mu_n)$
is weak-$*$ precompact on $\Ob$.
\item If moreover $(\mu_n,\sigma_n \, \mu_n) \toweakstar (\mu,T)$, then $T=\sigma\mu$ with
$\sigma\in L^1(\mu;\X)$, $\A T^0=G$, and
\begin{equation}\label{eq:liminf}
 \int_{\Ob}\WA(\sigma)\,d\mu
 \le\liminf_{n\to\infty}\int_\Omega W(\sigma_n)\,d\mu_n .
\end{equation}
\end{itemize}
\end{lemma}

As a consequence of \Thms~\ref{thm:intro-filling}
and~\ref{thm:regular-main}, together with the concentration results of
\cite{ArroyoRabasaAussedat26,GennaioliRindler26}, we obtain the general PDE-constrained $\Gamma$-limit.
Fix $G\in\D'(\R^d;\Y)$ and define
\begingroup
\setlength{\belowdisplayskip}{3pt plus 1pt minus 1pt}
\setlength{\belowdisplayshortskip}{3pt plus 1pt minus 1pt}
\begin{equation}\label{eq:joint-energies}
 \Joint_{\eta,\A}(\mu,T)=
 \begin{cases}
  \displaystyle\int_\Omega W(\sigma)\,d\mu,
    &\begin{aligned}
      &\text{if }\mu=\mu_\omega\text{ for some }\omega\in\OO_{\eta},\\
      &T=\sigma\mu\text{ and }\A T^0=G,
     \end{aligned}\\[1.3em]
  +\infty, & \text{otherwise}.
 \end{cases}
\end{equation}
\endgroup
\begin{maintheorem}[Material--field $\Gamma$-limit]
\label{thm:general-gamma-intro}\label{rem:intro-general-gamma}
Let $\Omega\subset\R^d$ be a bounded connected Lipschitz
domain and let $1<p<\infty$. Suppose that $\A$ is a first-order operator of constant rank and that
$G\in\D'(\R^d;\Y)$ satisfies $|\spt G| = 0$ and admits
a global $L^p$ filling,
\[
 \A g^0=G\quad\text{in }\R^d\qquad\text{for some }g\in L^p(\Omega;\X).
\]
Assume in addition that either
\begin{enumerate}[topsep=.25em,itemsep=0pt,parsep=0pt,beginpenalty=10000,midpenalty=10000]
 \item $\Omega$ is convex and $\A$ is algebraically controllable, or
 \item $N(\A^*)$ is finite-dimensional (equivalently, $\A^*$ is complex-elliptic).
\end{enumerate}
Let $W:\X\to\R$ be convex and superlinear. If, for some $C>0$,
\[
 \pUpper{\X},
\]
then in the product weak-$*$ topology on
$\Prob(\Ob)\times\Meas(\Ob;\X)$ we have
\[
 \Gamma\text{-}\lim_{\eta\downarrow0}\Joint_{\eta,\A}
        =\Joint_{0,\A},
\]
where
\begin{equation}\label{eq:joint-gamma-intro}
 \Joint_{0,\A}(\mu,T)=\begin{cases}
  \displaystyle\int_{\Ob} \WA(\sigma) \,d\mu,
    & \text{if $T = \sigma \mu$ and $\A T^0 = G$,}\\[1.3em]
  +\infty, & \text{otherwise.}
 \end{cases}
 \end{equation}

\end{maintheorem}
\begin{remark}We may take $\partial_\Omega\omega_\eta$ to be a finite
disjoint union of spheres. The outer boundary inherits the regularity
of $\partial\Omega$. The condition $|\spt G|=0$ is necessary
since every admissible design satisfies $\spt G\subseteq\overline{\omega_\eta}$
and $|\overline{\omega_\eta}|=|\omega_\eta|=\eta$.
On convex domains, \eqref{eq:standing}
and~\eqref{eq:spanning} suffice if we allow arbitrary open subsets
of volume $\eta$ (\Rem~\ref{gen:carrier-remark}).
For connected Lipschitz designs, the sharpness corollary (\Cor~\ref{cor:sharp-joint}) shows that
under~\eqref{eq:spanning} controllability is necessary if the formula is to hold for every boundary
load admitting a global $L^p$ filling, even on a ball.
\end{remark}

\paragraph{Organization of the proofs.}
After fixing notation in \S~\ref{sec:prelim}, we develop the basics of the theory of flat $\A$-chains in~\S~\ref{sec:general}. There, we prove
\eqref{eq:intro-representation} and the dual formula for $\F$.
Section~\ref{sec:ac-fillings} proves
\hyperref[proof:B]{\Thm~\ref*{thm:intro-filling}} and
\hyperref[proof:D]{\Thm~\ref*{thm:main}}.
The cell lemma (\Lem~\ref{lem:recovery-cell}) in \S~\ref{ssec:cell} provides the
local construction for the upper bound. Sections~\ref{cr:sec-control} and~\ref{cr:sec-regular}, developed with the help of AI,
explain how to pass from a small carrier to a regular support. Section~\ref{sec:lower} proves the lower bound.
In \S~\ref{sec:compliance} we regularize the material and the field, then construct a
recovery sequence. This completes the proof of \Thm~\ref{thm:general-gamma-intro} and gives the elasticity result (\Thm~\ref{thm:stress-material}).
Appendix~\ref{app:control} characterizes the cutoff property in terms of algebraic controllability, proves the vanishing support theorem
(\Thm~\ref{thm:regular-main}) and establishes sharpness for connected Lipschitz designs.
Appendix~\ref{cr:sec-examples} treats examples.

\Needspace{13\baselineskip}
\section{Notation}\label{sec:prelim}
For Borel $S\subset\R^d$, let $\Meas(S;\X)$, $\Measp(S)$ and
$\Prob(S)$ denote finite $\X$-valued Radon measures, finite positive
measures and probabilities, respectively. For $T=T^a\Ld+T^s$
we use the area functional
\[
 \Area(T,S)=\int_S\sqrt{1+|T^a|^2}\,dx+|T^s|(S).
\]
Area-strict convergence is weak-$*$ convergence together with convergence
of the area. We write $|E|=\Ld(E)$, $\Tv{w}=w\Ld$ and
$\NZ{w}=\{w\ne0\}$ up to null sets.

Unless otherwise specified, $\Omega$ is bounded and open.
We take $\spt_\Omega T$ relative to $\Omega$ and write
$\partial_\Omega\omega=\partial\omega\cap\Omega$.
An equation in $\Omega$ is tested only against functions compactly
supported there. Differentiating the zero extension $T^0$ on $\R^d$
also accounts for boundary terms, as in~\eqref{eq:equilibrium}.

\paragraph{Norms and mass.}
The Euclidean norm $|\cdot|$ with open unit ball $\ball$ fixes
total variation and the sphere of directions for Young measures.
For continuous, positively $1$-homogeneous $q:\X\to[0,\infty)$
and $\Sigma\in\Meas(\Omega;\X)$, set
\[
 q(\Sigma)(E) \coloneqq \int_E q\left(\frac{d\Sigma}{d|\Sigma|}\right)d|\Sigma|
 \qquad(E\subset\Omega\text{ Borel}).
\]
The \(q\)-mass is \(\Mbf_q(\Sigma)=q(\Sigma)(\Omega)\). We write $\Mbf$ for the mass induced by $\cost{\cdot}$. For a field, we abbreviate \(\normrho{v}=\int_\Omega\gauge(v)\,dx=\M(v\Ld)\).

For a norm $q$ and its polar $q^\circ$, we have
$z\cdot a\le q^\circ(z)q(a)$ and
\begin{equation}\label{pre:polar-norm}
q^\circ(z)=\sup_{q(a)\le1}z\cdot a,\qquad
q(a)=\sup_{q^\circ(z)\le1}z\cdot a.
\end{equation}
We write $z:a$ for the matrix pairing and $\gaugedual$ for the polar of $\gauge$.

\begin{center}
\begin{minipage}{\linewidth}
\centering\small
\renewcommand{\arraystretch}{1.25}
\begin{tabularx}{\linewidth}{@{}l>{\raggedright\arraybackslash}X@{}}
\toprule
Notation & Convention\\
\midrule
$|a|$, $|\Sigma|$ & Euclidean norm and total variation.\\
$\cost a$, $\costball$ & Chosen cost norm and its closed unit ball.\\
$\gauge$, $\gaugeball$ & Wave-cone gauge of $\cost{\cdot}$ and its closed unit ball.\\
$\gaugedual$ & Polar of $\gauge$, a norm under~\eqref{eq:spanning} and a seminorm in general.\\
$\gauge(T)(E)$, $\M(T)$ & Gauge mass on $E$, and total gauge mass on $\Omega$.\\
$\NormalChains(\Omega)$, $\FlatChains(\Omega)$ & Normal and flat $\A$-chains of finite mass.\\
$\Load$ & Boundaries of flat $\A$-chains, equal to $\A(L^1(\Omega;\X))$ under \eqref{eq:standing}.\\
$\Fpsi(G)$, $\F(G)$ & Least $\psi$-mass of a measure filling for a norm $\psi$, with $\F=\F^{\gauge}$ under \eqref{eq:spanning}.\\
$\Fp(G)$ & Infimal gauge mass of an $L^p$ filling of $G$ in $\Omega$.\\
$\CarrierCost_\eta(G)$ & Rescaled $p$-energy of fillings of $G$ on carriers of volume less than $\eta$.\\
\bottomrule
\end{tabularx}
\captionsetup{hypcap=false}
\captionof{table}{Norms, masses, and filling costs.}\label{tab:norms}
\end{minipage}
\end{center}

We denote norm equivalence constants for $\gauge$ and $|\cdot|$ on $\Span\lam$ by
$C_\gauge$. Other constants may vary. Our Fourier convention is
$\widehat u(\xi)=\int e^{-ix\cdot\xi}u(x)\,dx$, so
$\widehat{\partial_j u}=i\xi_j\widehat u$.

\Needspace{10\baselineskip}
\section{The wave-cone gauge, flat \texorpdfstring{$\A$}{A}-chains and the filling norm}\label{sec:general}
The two algebraic hypotheses play different roles.
Spanning makes the gauge a norm, while constant rank alone
gives the representation~\eqref{eq:intro-representation}.

\subsection{The wave-cone gauge}\label{ssec:gauge}
In this subsection we assume \eqref{eq:spanning}.
\begin{definition}[Gauge norm]\label{def:gauge}
With $\costball=\{a\in\X:\cost a\le1\}$, the gauge of \S~\ref{ssec:filling-intro} is the Minkowski functional
$\gauge(a)=\inf\{t>0:a\in t\gaugeball\}$ of $\gaugeball=\operatorname{conv}(\lam\cap\costball)$.
\end{definition}
\begin{lemma}[Decomposition at optimal gauge cost]\label{lem:gauge}
The set $\gaugeball$ is compact, convex, and symmetric, with $0$ in
its interior in $\X$. Moreover,
\begin{enumerate}[ref=\roman*]
    \item\label{it:gauge-norm} $\gauge$ is a norm on $\X$, with $\gauge\ge\cost{\cdot}$ and $\gauge = \cost{\cdot}$ on $\lam$;
\item\label{it:gauge-env} $\gauge$ is the convex envelope of
$\cost{\cdot}+\delta_{\lam}$, where $\delta_{\lam}$ is zero on $\lam$
and $+\infty$ elsewhere. For every $a\in\X$,
\begin{equation}\label{eq:optimal-waves}
 \gauge(a) = \min \; \left\{\; \sum_{i=1}^{\dim\X}t_i
 \;\; \middle| \;\;
 \begin{aligned}
  &a=\sum_{i=1}^{\dim\X}t_i a_i,\\
  &t_i\ge0,\quad a_i\in\lam,\quad \cost{a_i}=1
 \end{aligned}
\;\right\}.
    \end{equation}

\item\label{it:gauge-fix} Replacing $\cost{\cdot}$ by $\gauge$ in
\Def~\ref{def:gauge} leaves the gauge unchanged.
\end{enumerate}
\end{lemma}
\begin{proof}
The compact symmetric set $\lam\cap\costball$ spans $\X$. Its convex
hull is therefore compact with $0$ in its interior. Since
$\gaugeball\subset\costball$, its gauge is a norm majorizing
$\cost{\cdot}$, with equality on $\lam$ by scaling. This also
proves~\textup{(\ref{it:gauge-fix})}.

For $a\ne0$, take a supporting hyperplane to $\gaugeball$ at
$b=a/\gauge(a)$. In any convex representation of $b$ by points of
$\lam\cap\costball$, every point of positive weight lies in that
hyperplane and has cost one (otherwise we could dilate it past the
hyperplane). Carath\'eodory's theorem in the hyperplane gives a
representation with at most $\dim\X$ points. Multiplying the weights
by $\gauge(a)$ gives~\eqref{eq:optimal-waves}, since the triangle
inequality gives the reverse bound. For $a=0$ take zero weights.

Finally, the convex envelope $h$ in~\textup{(\ref{it:gauge-env})} dominates $\gauge$
and inherits positive homogeneity. Applying it to an optimal decomposition
gives $h(a)\le\sum_i t_i h(a_i)\le\sum_i t_i=\gauge(a)$.
\end{proof}

\begin{remark}[Classical gauges]\label{rem:gaugeexamples}
For row-wise curl with the Frobenius cost, the singular value
decomposition and~\eqref{eq:optimal-waves} give the nuclear norm
and its polar. In terms of the singular values $\sigma_j(a)$,
\[
\gauge(a)=\|a\|_{\mathrm{nuc}}=\sum_j\sigma_j(a),\qquad
\gaugedual(a)=\|a\|_{\mathrm{op}}=\max_j\sigma_j(a).
\]
The same holds for symmetric divergence in the plane. In $d\ge3$
the Frobenius gauge is strictly smaller than the nuclear norm at
every symmetric matrix of rank at least two. Indeed, grouping two
nonzero spectral terms gives a singular matrix of strictly smaller
cost than the sum of their costs. If the cost itself is nuclear,
the spectral decomposition gives the nuclear gauge in every dimension.
\end{remark}

\subsection{The filling norm and its dual formulation}\label{ssec:filling-norm}
\label{ssec:fixed-load-density}
Let $\psi$ be any norm on $\X$. In particular, we may take $\psi \in \{|\cdot|,\cost{\cdot}\}$ or  $\psi = \gauge$ under \eqref{eq:spanning}.
\begin{definition}[Filling norm]\label{def:flat}\label{cr:flat}
For $G\in\D'(\Omega;\Y)$, the \emph{homogeneous flat $\A$-norm}
(or \emph{filling norm}) induced by $\psi$ is
\begin{equation}\label{eq:filling-norm}
 \Fpsi(G)\coloneqq\inf\left\{\;\Mpsi(T)\;\middle|\;
      T\in\Meas(\Omega;\X),\ \A T=G\text{ in }\Omega\;\right\},
\end{equation}
with $\inf\varnothing=+\infty$. Under \eqref{eq:spanning}, we write $\F = \F^\rho$.
\end{definition}
Equivalence of norms on $\X$ gives equivalent filling norms on
$\A(\Meas(\Omega;\X))$, hence the same closures.

\begin{definition}[Normal and flat chains]\label{def:normal-flat}
With $\NormalChains(\Omega)$ as in \S~\ref{ssec:filling-intro}, the flat chains of finite mass and their admissible boundaries are given by
\begin{equation}\label{eq:flat-load-image}
 \FlatChains(\Omega)
 =\overline{\NormalChains(\Omega)}^{\,\Mbf},
 \qquad
 \Load=\A(\FlatChains(\Omega)).
\end{equation}
\end{definition}
This terminology follows the mass-closure characterization
of classical flat chains of finite mass
in \cite[\S4.1.17]{Federer69} (see also \cite[\Prop~2.3]{AlbertiMarchese23}).
By definition,
\begin{equation}\label{eq:apriori}
 \Fpsi(\A T)\le\Mpsi(T)
 \qquad\text{for every }T\in\Meas(\Omega;\X).
\end{equation}
In particular, convergence in mass implies convergence of the
boundaries in the filling norm.

\begin{lemma}[Duality for the filling norm]\label{lem:duality}
Let $G\in\D'(\Omega;\Y)$ belong to
$\A(\Meas(\Omega;\X))$. Then
\begin{equation}\label{eq:flatdual}
 \Fpsi(G) = \sup \; \left\{\; \la G,u\ra
 \;\; \middle| \;\;
 u\in C^\infty_c(\Omega;\Y),\quad
 \psi^\circ(\A^*u)\le1\text{ on }\Omega
 \;\right\},
\end{equation}
where $\A^*$ is the formal adjoint and $\psi^\circ$ is the dual
norm of $\psi$. The infimum defining $\Fpsi(G)$ is attained and
$\Fpsi(G)=0$ forces $G=0$. In particular, $\Fpsi$ is a norm on its
finite domain $\A(\Meas(\Omega;\X))$.

Suppose now that \eqref{eq:spanning} holds and take $\psi=\gauge$,
writing $\F=\F^\gauge$. Then
\begin{equation}\label{eq:rhostar}
 \gaugedual(z) = \sup \; \left\{\; |z\cdot a|
 \; : \; a\in\lam,\quad \cost{a}\le1
 \;\right\},
\end{equation}
so that the constraint in \eqref{eq:flatdual} is tested on the wave
cone alone.
\end{lemma}
\begin{proof}
Equip $C_0(\Omega;\X)$ with the norm $\|\psi^\circ(\cdot)\|_\infty$.
On the image of $C_c^\infty(\Omega;\Y)$ under $\A^*$, as a subspace
of $C_0(\Omega;\X)$, define
\[
 L(\A^*u)=\la G,u\ra=\la\Sigma,\A^*u\ra
 \qquad\text{for any filling }\Sigma\text{ of }G.
\]
Observe that $L$ is well defined and its operator norm, the supremum
in~\eqref{eq:flatdual}, is at most $\Fpsi(G)$, since
\[
 |\la\Sigma,\A^*u\ra|
 \le \Mpsi(\Sigma)\,\|\psi^\circ(\A^*u)\|_\infty .
\]
Extend $L$ to $C_0(\Omega;\X)$ by Hahn--Banach, preserving its norm.
The Riesz representation theorem gives a measure $T$ with
$\Mpsi(T)=\|L\|$ and $\la T,\A^*u\ra=\la G,u\ra$ for all test fields $u$.
Hence $T$ attains the infimum, proving~\eqref{eq:flatdual}.
If $\Fpsi(G)=0$, then $T=0$ and so $G=0$.

Finally, taking the support function of
$\gaugeball=\conv(\lam\cap\costball)$ gives~\eqref{eq:rhostar}.
\end{proof}

\subsection{Admissible boundaries and integrable fillings}\label{ssec:admissible-boundaries}
We return to an arbitrary norm $\psi$ on $\X$. The following
characterization of admissibility requires no rank or spanning assumption.

\begin{proposition}[Boundaries of flat $\A$-chains]\label{prop:flat-loads} Let $\psi$ be a norm on $X$.
The space $(\Load,\Fpsi)$ is a Banach space of distributions of order at
most $k=\deg(\A)$, compactly embedded in $\D'(\Omega;\Y)$. Moreover,
\begin{equation}\label{eq:load-completion}
 \Load
 =\overline{\A(\NormalChains(\Omega))}^{\,\Fpsi}
 =\overline{\{G\in\Meas(\Omega;\Y):\Fpsi(G)<\infty\}}^{\,\Fpsi}.
\end{equation}
For every $T\in\Meas(\Omega;\X)$,
\[
 T\in\FlatChains(\Omega)
 \quad\Longleftrightarrow\quad \A T\in\Load.
\]
In particular, for $G\in\Load$ the minimum in~\eqref{eq:filling-norm}
is attained by a flat $\A$-chain.
\end{proposition}
\begin{proof}
Every $\A$-free measure is normal. Hence any two fillings of the same
boundary differ by a normal chain, so that one is flat if and only if
the other is. This proves the equivalence and identifies $(\Load,\Fpsi)$
isometrically with the quotient of $(\FlatChains(\Omega),\Mpsi)$ by
its closed subspace of $\A$-free measures. In particular, $\Load$ is
complete. Existence of a minimizing filling follows by weak-$*$
compactness of bounded sets of measures and lower semicontinuity of
$\Mpsi$.

By~\eqref{eq:apriori}, the boundaries of normal chains are dense in
$\Load$. These are precisely the measure-valued boundaries of finite
filling norm, which proves~\eqref{eq:load-completion}. Finally,
\[
 |\la G,u\ra|
 \le\Fpsi(G)\,\|\psi^\circ(\A^*u)\|_\infty
 \le C_{\A,\psi}\Fpsi(G)\,\|u\|_{C^k}
 \qquad(u\in C_c^\infty(\Omega;\Y)).
\]
This gives the order bound. Compactness follows from Banach--Alaoglu
and Arzel\`a--Ascoli.
\end{proof}

Under~\eqref{eq:standing}, restricting to integrable fillings leaves
the infimum unchanged for every norm $\psi$.

\begin{proposition}[Representation by integrable fillings]
\label{prop:load-completion}
Assume \eqref{eq:standing} and let $\psi$ be a norm on $\X$. Then
\begin{equation}\label{eq:load-representation}
 \Load
 =\A(L^1(\Omega;\X))
 =\overline{\A(C_c^\infty(\Omega;\X))}^{\,\Fpsi}.
\end{equation}
Moreover,
\begin{equation}\label{eq:completed-filling-cost}
 \Fpsi(G)=\inf\left\{\;\int_\Omega\psi(g)\,dx
 \;\middle|\;
 g\in L^1(\Omega;\X),\quad\A g=G\text{ in }\Omega
 \;\right\}
\end{equation}
for every $G\in\Load$, and
\begin{equation}\label{eq:flat-chain-decomposition}
 \FlatChains(\Omega)
 =L^1(\Omega;\X)\Ld
   +\{S\in\Meas(\Omega;\X):\A S=0\}.
\end{equation}
\end{proposition}
\begin{proof}
\emph{Equality of costs and closedness of the range.} Put $E=\A(L^1(\Omega;\X))$. We first prove \eqref{eq:completed-filling-cost} for $G=\A g\in E$. Let $\Sigma\in\Meas(\Omega;\X)$ satisfy
$\A\Sigma=G$. The measure $\tau=\Sigma-g\Ld$ is $\A$-free.
By \cite[\Thm~1.3 and \Rem~1.3]{ArroyoRabasa20}, there are
$\A$-free fields $z_i\in L^1(\Omega;\X)$ converging area-strictly
to $\tau$.
Given $\delta>0$, choose $\tilde g\in C_c(\Omega;\X)$ with
$\|\psi(g-\tilde g)\|_{L^1}<\delta$.
The continuous integrand $(x,z)\mapsto\psi(\tilde g(x)+z)$ has
linear growth and strong recession function $\psi(z)$, so
area-strict convergence gives
\[
 \int_\Omega\psi(\tilde g+z_i)\,dx
 \longrightarrow
 \int_\Omega\psi(\tilde g+\tau^a)\,dx+\psi(\tau^s)(\Omega)
\]
by \cite[\Thm~2.1]{ArroyoRabasaDePhilippisRindler20}.
Replacing $\tilde g$ by $g$ changes each side by at most
$\delta$, uniformly in $i$. Letting $\delta\downarrow0$ yields
\begin{equation}\label{cr:shift-area}
 \int_\Omega\psi(g+z_i)\,dx
 \longrightarrow
 \int_\Omega\psi(g+\tau^a)\,dx+\psi(\tau^s)(\Omega)
 =\Mpsi(\Sigma).
\end{equation}
Since $\A(g+z_i)=G$, taking the infimum over $\Sigma$ proves
\eqref{eq:completed-filling-cost}.
Thus $(E,\Fpsi)$ is isometric to the Banach quotient of
$L^1_{\psi}(\Omega;\X)$ by its closed subspace of $\A$-free fields,
where $\|g\|_{L^1_{\psi}}=\int_\Omega\psi(g)\,dx$.
In particular, $E$ is complete. Approximation by smooth maps gives
$L^1(\Omega;\X)\Ld\subset\FlatChains(\Omega)$, so
$E$ is a closed subspace of $\Load$.

We now prove~\eqref{eq:load-representation}. By~\eqref{eq:load-completion} it suffices to show
that $\A T\in E$ for every $T\in\NormalChains(\Omega)$. Since
$\Fpsi(\A T-\A(\chi T))\le\Mpsi((1-\chi)T)$ for a cutoff
$0\le\chi\le1$ in $C_c^\infty(\Omega)$, letting $\chi \nearrow 1$ pointwise
reduces the problem to filling $\A R$, where $R=\chi T$, by an integrable $\A$-chain. Periodize $R$ on a cube containing $\Ob$
in its interior. For $1<q<d/(d-1)$, we get
\[
 \A R=\chi\A T+[\A,\chi]T\in W^{-k,q}_{\rm per},
\]
since the $[\A,\chi]$ commutator has order at most $k-1$ and
$W^{k,q'}_{\rm per}\hookrightarrow C^{k-1}$ by Morrey's embedding.

Let $f_t$ be a periodic mollification of $R$ with its mean subtracted.
The projection $\mathcal P$ of
\cite[\Lem~2.13]{ArroyoRabasaDePhilippisRindler20} gives
\[
 v_t=f_t-\mathcal P f_t,\qquad
 \A v_t=\A f_t,\qquad
 \|v_t\|_q\le C\|\A f_t\|_{W^{-k,q}_{\rm per}}
              \le C\|\A R\|_{W^{-k,q}_{\rm per}},
\]
where the last inequality follows from Jensen's inequality. By weak compactness, there exists a weak $L^q$ accumulation point $v_0$ of $\{v_t\}$ (as $t \downarrow 0$), which satisfies $\A v_0=\A R$, since $\A f_t\to\A R$ in distributions. This proves
$E=\Load$. Density of $C_c^\infty$ in $L^1$ gives the last equality
in~\eqref{eq:load-representation}, and subtracting an integrable
filling of $\A T$ from any flat chain $T$ gives
\eqref{eq:flat-chain-decomposition}.
\end{proof}

\begin{corollary}[Fillings of finite gauge mass]\label{cor:wave-span}
Assume \eqref{eq:standing} and put $V_\A=\Span\lam \subset X$. Then
\begin{equation}\label{eq:span-representation}
 \{G\in\D'(\Omega;\Y):\F_1(G)<\infty\}
 =\A(L^1(\Omega;V_\A))\subseteq\Load.
\end{equation}
For every $G$ in this set,
\[
 \F_1(G)=\min\left\{\;\M(T)\;\middle|\;
    T\in\Meas(\Omega;\X),\ \A T=G\;\right\}.
\]
In particular, under \eqref{eq:spanning} we have $\F_1=\F$ on $\Load$.
\end{corollary}
\begin{proof}
The gauge is a norm on $V=V_\A$ and is infinite outside $V$.
If $V=\{0\}$, the only boundary of finite gauge cost is zero.
Otherwise let $\A_V$ be the restriction of $\A$ to $V$. Since
\[
 \ker\Asymb_V(\xi)=V\cap\ker\Asymb(\xi)=\ker\Asymb(\xi)
 \qquad(\xi\ne0),
\]
$\A_V$ has constant rank. This gives~\eqref{eq:span-representation} by~\eqref{eq:load-representation}. Every filling of finite gauge mass is therefore
$V$-valued. In particular, the minimum formula follows by applying
\Props~\ref{prop:flat-loads} and~\ref{prop:load-completion}
to $\A_V$ with the norm $\gauge|_V$.
\end{proof}

\begin{remark}[Balance and norm approximation]\label{rem:filling-domain}
Finiteness of $\F$ alone does not imply admissibility:
the inclusion $\Load\subset\A(\Meas(\Omega;\X))$ can be strict,
even under (CR) and (SP) and for balanced data.
Indeed, take $\A=-\Div$ on vector fields
and suppose $0\in\Omega$. The distribution $G=\partial_1\delta_0$
annihilates constants and satisfies $\F(G)\le\gauge(e_1)$, since
$\A(-e_1\delta_0)=G$. If $-\Div w=G$ for some $w\in L^1$,
choose $\varphi\in C_c^\infty(B_1(0))$ with
$\partial_1\varphi(0)=1$ and set
$\varphi_\varepsilon(x)=\varepsilon\varphi(x/\varepsilon)$.
For sufficiently small $\varepsilon$, this is a test function in $\Omega$,
and
\[
 1=|\la G,\varphi_\varepsilon\ra|
  =\left|\int_\Omega w\cdot\nabla\varphi_\varepsilon\,dx\right|
 \le\|\nabla\varphi\|_\infty
       \int_{B_\varepsilon(0)}|w|\,dx\longrightarrow0,
\]
a contradiction. Hence $G\notin\Load$ by
\Prop~\ref{prop:load-completion}: it cannot be approximated
in $\F$ by measure-valued boundaries of finite filling norm.
Equivalently, $-e_1\delta_0\notin\mathbf F_{-\Div}(\Omega)$.
\end{remark}

\section{Optimal fillings and concentrations}\label{sec:ac-fillings}
Assume~\eqref{eq:standing} and~\eqref{eq:spanning} unless otherwise stated.
On each cube we decompose the mean by~\eqref{eq:optimal-waves}.
Atomic profiles give rectifiable fillings, while thin layers give
integrable ones. For the sharp $L^p$ estimate we also need nearly
constant amplitude and control of the crossings.

\subsection{Plane waves and approximation on cubes}\label{ssec:plane-waves}
By~\cite[\Thm~1]{Raita19} (see also~\cite[\Thm~2]{ArroyoRabasaSimental23}),
there is a homogeneous constant-coefficient potential $\B$ of order
$m\ge1$, from a finite-dimensional space $\Z$ into $\X$, such that
\begin{equation}\label{cr:symbol-potential}
 \A\B=0,\qquad
 \operatorname{im}\Bsymb(\xi)=\ker\Asymb(\xi)
 \quad(\xi\ne0).
\end{equation}
For $\A=0$ we may take $\B=\Delta\,\mathrm{Id}_{\X}$ to ensure positive order.
The potential localizes plane waves while preserving the $\A$-free constraint.

\begin{figure}[htbp]
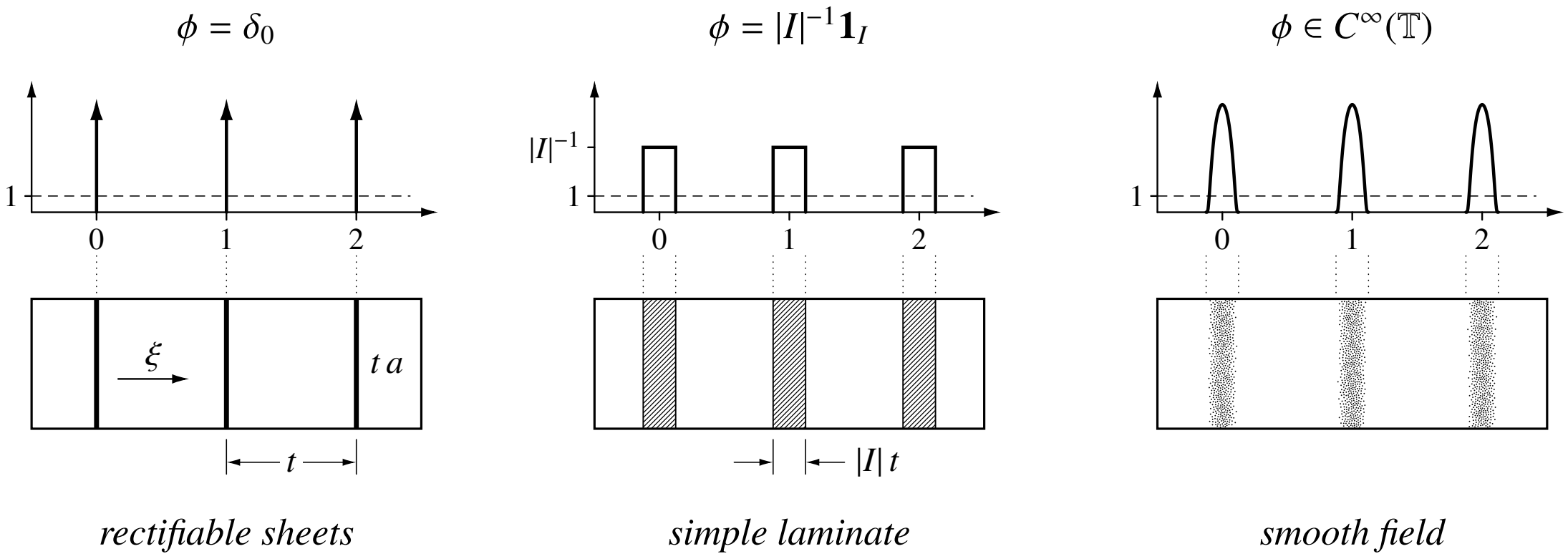

\centering

\captionsetup{skip=6pt}
\caption{Periodic profiles and the fields $a\Pi^\xi_{t,s}$ where the cutoff
equals one. A unit atom gives a sheet of weight $t\,a$. The dashed
line marks the mass per period. The laminate (hatched) and smooth
profile (stippled) each occupy a quarter of a period. Dot density
is proportional to $\phi$.}\label{fig:filling-profiles}
\end{figure}

Let $\phi$ be a probability measure on $\Torus=\R/\Integers$,
extended periodically to $\R$. We use either a bounded density,
also denoted by $\phi$, or the point mass $\delta_0$ on $\Torus$.
Fix $\xi\in S^{d-1}$, $t>0$ and $s\in[0,1]$, and write
$q_{t,s}(x)=q(x\cdot\xi/t+s)$ for any periodic function $q$.
The corresponding measure on $\R^d$ is
\begin{equation}\label{pw:atomic}
 \Pi^\xi_{t,s}=
 \begin{cases}
  \phi_{t,s}\Ld, &\text{for a bounded density},\\[2pt]
  \displaystyle t\sum_{j\in\Integers}\Hd\restr
    \{x:x\cdot\xi=t(j-s)\}, &\text{for }\phi=\delta_0 .
 \end{cases}
\end{equation}
Figure~\ref{fig:filling-profiles} compares these fields for three choices of $\phi$.

Choose the zero-mean periodic primitive $\psi$ with
$D^m\psi=\Leb^1-\phi$. Since $\psi^{(m-1)}\in BV(\Torus)$,
all derivatives of order less than $m$ are bounded. Given $b\in\Z$,
$a=\Bsymb(\xi)b$ and $h\in C_c^\infty(\Omega)$, set
$u_{t,s}=t^m b h\,\psi_{t,s}$. The distributional product rule gives
\begin{equation}\label{pw:wave}
 \B u_{t,s}=ah(\Ld-\Pi^\xi_{t,s})+r_{t,s}\Ld .
\end{equation}
Every term in $r_{t,s}$ differentiates $h$ at least once and $\psi$
at most $m-1$ times. Thus for $1\le p\le\infty$ and $0<t\le1$,
\begin{equation}\label{pw:small-potential}
 \sup_s\|r_{t,s}\|_p\le C_p|b|t ,
\end{equation}
uniformly for $|\xi|=1$, with $\B$, $h$ and $\phi$ fixed.
For a bounded density, $u_{t,s}\in W^{m,p}(\R^d;\Z)$ for these
exponents and is smooth when $\phi$ is smooth.

Both profiles have the same averaging property. Indeed, for
$\omega=\psi^{(m-1)}$, we have
$t\,\partial_\xi\omega_{t,s}=\Ld-\Pi^\xi_{t,s}$.
Testing against $\varphi\in C_c^\infty(\R^d)$ gives
\begin{equation}\label{pw:averaging}
 \sup_s\left|\int\varphi\,d\Pi^\xi_{t,s}-\int\varphi\,dx\right|
 \le t\|\omega\|_\infty\|\partial_\xi\varphi\|_1 .
\end{equation}
For bounded densities this gives, by $L^1$ approximation, the usual
periodic averaging $\int\varphi\phi_{t,s}\,dx\to\int\varphi\,dx$
for every $\varphi\in L^1(\R^d)$, uniformly in $s$.

The following approximation will be used in all of our filling
constructions.

\begin{lemma}[Approximation by cell averages]
\label{lem:phase-approximation}
Let $1\le p<\infty$, $g\in L^p(\Omega;\X)$, and $\delta>0$.
There are finitely many pairwise disjoint open cubes
$Q_i\Subset\Omega$, $i=1,\dots,N$, and, for each $i$,
amplitudes and nonzero nonnegative coefficients
\[
 a_{i\ell}\in\lam\cap\partial\costball,\qquad
 c_{i\ell}\in C_c^\infty(Q_i),\qquad
 1\le\ell\le N_i\le\dim\X,
\]
such that
\begin{equation}\label{eq:phase-approximation}
 \tilde g=\sum_{i,\ell}a_{i\ell}c_{i\ell},\qquad
 \|\gauge(g-\tilde g)\|_p<\delta,
\end{equation}
and
\begin{equation}\label{eq:phase-moments}
 \sum_i|Q_i|
       \Bigl(\sum_{\ell=1}^{N_i}\|c_{i\ell}\|_\infty\Bigr)^q
 \le\int_\Omega\gauge(g)^q\,dx
 \qquad(q\in\{1,p\}).
\end{equation}
\end{lemma}

\begin{proof}

Average $g$ on the cubes of a regular grid compactly contained
in $\Omega$, setting the approximation to zero elsewhere.
By Jensen's inequality these maps are contractions for
$\|\gauge(\cdot)\|_p$. They converge to the identity on $C_c(\Omega;\X)$,
hence on $L^p$ by density. Choose the mesh so that the error is
less than $\delta/2$ and keep only cubes $Q_i$ with nonzero average
$v_i$ (the family may be empty).

Write $v_i=\sum_\ell t_{i\ell}a_{i\ell}$ as in~\eqref{eq:optimal-waves},
omitting zero weights. Set $c_{i\ell}=t_{i\ell}\chi_i$, choosing nonzero
$\chi_i\in C_c^\infty(Q_i;[0,1])$ sufficiently close to $1$ in $L^p(Q_i)$
that replacing $v_i$ by $\chi_i v_i$ costs less than $\delta/2$ in
total. This gives~\eqref{eq:phase-approximation}. Since
$\sum_\ell\|c_{i\ell}\|_\infty\le\sum_\ell t_{i\ell}=\gauge(v_i)$,
Jensen's inequality gives~\eqref{eq:phase-moments} for both exponents.
\end{proof}

\Needspace{9\baselineskip}
\subsection{Rectifiable fillings and fillings on small volumes}\label{ssec:proofs}
In joint work with \AuthorName{Bouchitt\'e}~\cite[\Cor~2.16]{ArroyoRabasaBouchitte25},
we first used the Kantorovich--Rubinstein norm of the boundary to control
the mass of a rectifiable filling of a metric $1$-current in a separable
piecewise quasiconvex space. In \Thm~\ref{thm:intro-filling}\ref{it:filling-rectifiable},
the filling norm $\F_1(G)$ plays the same role for $\A$-boundaries.

The two profiles in~\eqref{pw:atomic} have the same mean.
Either choice preserves the boundary of the reference field in $\R^d$.

\begin{lemma}[Endpoint fillings with prescribed boundary data]\label{thm:filling}
Under (CR) and (SP), let \(S =g\Ld\) with \(g\in L^1(\Omega;\X)\). For every \(\varepsilon,\eta>0\), there exist an integrable filling and a $(d-1)$-rectifiable filling, each satisfying
\begin{equation}\label{cr:fixed-G}
 \A T^0=\A S^0\quad\text{in }\R^d,\qquad
 \M(T)\le \int_\Omega\gauge(g)\,dx+\varepsilon .
\end{equation}
The integrable filling has carrier of volume less than \(\eta\). The rectifiable one has the form
\begin{equation}\label{eq:rectifiable-filling}
 T=\theta\,\Hd\restr E,\qquad
 \Asymb(n_i)\theta=0\quad\Hd\text{-a.e. on }E\cap H_i ,
\end{equation}
where \(E\) lies in a countable union of affine hyperplanes \(H_i\) with normals \(n_i\). If \(g\) has compact support in \(\Omega\), both fillings can be chosen compactly supported in \(\Omega\).
\end{lemma}

\begin{proof}
\emph{Step 1. A filling with an integrable remainder.}
Given $S=\Tv{g}$ and $\delta,\beta>0$, we construct a compactly
supported measure $T$ and a remainder $R=r\Ld$ such that
\begin{equation}\label{cr:onestep}
 \begin{gathered}
 \A(T^0+R^0) = \A S^0\text{ in }\R^d,\qquad |\spt T|<\beta,\\
 \M(T)\le\M(S)+\delta,\qquad \M(R)<\delta .
 \end{gathered}
\end{equation}
Apply the cell average approximation lemma (\Lem~\ref{lem:phase-approximation}) with $p=1$. Relabeling the
finitely many summands gives
\begin{equation}\label{cr:waveapprox}
 \tilde g=\sum_{\ell=1}^N a_\ell c_\ell,\qquad
 \M(S-\tilde g\Ld)<\delta/2,\qquad
 \sum_\ell\int_\Omega c_\ell\,dx\le\M(S).
\end{equation}
The last bound follows from \eqref{eq:phase-moments} with $q=1$.
Choose $\xi_\ell\in S^{d-1}$ and $b_\ell\in\Z$ with
$\Bsymb(\xi_\ell)b_\ell=a_\ell$. Take a closed interval (arc) $I$ about
$0$ in $\Torus$ so small that $N|I||\Omega|<\beta$.
Take for $\phi$ either the density $|I|^{-1}\ind_I$ or the point
mass $\delta_0$.

We concentrate the terms of $\tilde g\Ld$ one at a time. Consider a
single term $a_\ell c_\ell\Ld$. With $h=c_\ell$ and $s=0$,
\eqref{pw:wave} gives a potential $u_t^\ell$ and a remainder $r_t^\ell$
such that
\[
 a_\ell c_\ell\Ld-\B u_t^\ell
 =a_\ell c_\ell\Pi^{\xi_\ell}_{t,0}-r_t^\ell\Ld .
\]
The first term on the right carries the chosen profile. In each term
of $r_t^\ell$, at least one derivative falls on the cutoff $c_\ell$,
so only derivatives of the periodic primitive of order at most $m-1$ appear.
These are bounded even for the atomic profile $\phi=\delta_0$ due to the embedding $BV_\mathrm{loc}(\R) \hookrightarrow L^\infty_\mathrm{loc}(\R)$. Thus, setting
\[
 T_t=\sum_\ell a_\ell c_\ell\Pi^{\xi_\ell}_{t,0},\qquad
 R_t=\Bigl(g-\tilde g-\sum_\ell r_t^\ell\Bigr)\Ld ,
\]
gives a remainder $R_t$ with an $L^1$ density.
Since each potential is compactly supported in $\Omega$, summing the
identities above gives $T_t^0+R_t^0=S^0-\sum_\ell\B u_t^\ell$ on
$\R^d$. Applying $\A$ and using $\A\B=0$, we obtain the prescribed
boundary $\A(T_t^0+R_t^0)=\A S^0$. By
\eqref{pw:small-potential}, $\M(R_t)<\delta$ for small $t$. Since $c_\ell\ge0$ and $\gauge(a_\ell) = \cost{a_\ell}=1$,
the triangle inequality and \eqref{pw:averaging} give
\[
 \M(T_t)\le\sum_\ell\int c_\ell\,d\Pi^{\xi_\ell}_{t,0}
 =\sum_\ell\int c_\ell\,dx+O(t)\le\M(S)+O(t).
\]
By construction the support of $T_t$ lies in the stripes where at least one of the
periodic indicators $\ind_I(x\cdot\xi_\ell/t)$ equals one. Thus
periodic averaging gives
$\limsup_{t\downarrow0}|\spt T_t|\le N|I||\Omega|<\beta$,
proving \eqref{cr:onestep}. For the density profile $\phi = |I|^{-1}\ind_I$  it holds $T_t\ll\Ld$.
For the atomic $\phi = \delta_0$, \eqref{pw:atomic} gives finitely many hyperplane
pieces, each with density in the kernel of the symbol at its normal.

\emph{Step 2. Summation in mass.}
Choose scales $\delta_j,\beta_j>0$ with $2\sum_j\delta_j<\varepsilon$
and $\sum_j\beta_j<\eta$. Starting from $S_0=S$, apply Step~1 to
$S_j$ to obtain $T_j$ and $R_j$ satisfying~\eqref{cr:onestep} with $\delta_j,\beta_j$. Set $S_{j+1}=R_j$ and use the same type of profile at each step. Then $T_j^0 + S_{j+1}^0 - S_j^0$ is $\A$-free. Since $\M(S_{j+1})<\delta_j$, we obtain
\[
 \sum_{j=0}^\infty\M(T_j)
 \le\sum_{j=0}^\infty\bigl(\M(S_j)+\delta_j\bigr)
 \le\M(S)+2\sum_{j=0}^\infty\delta_j .
\]
Thus, the series converges in gauge mass to $T=\sum_jT_j$. Summing
$\A T_j^0=\A(S_j^0-S_{j+1}^0)$ for $0\le j<J$ and letting
$J\to\infty$ gives
$\A T^0=\A S^0$. Since $L^1$ is closed under the mass norm, the density profiles give an $L^1$ filling $T$
carried by $\bigcup_j\spt T_j$, of volume less than $\eta$.
For the atomic profiles, let $E$ be the union of the hyperplane pieces.
The same mass bound gives absolute convergence of the translated plane densities
in $L^1(E,\Hd;\X)$. Distinct hyperplanes meet in
$\Hd$-null sets, and densities on coincident hyperplanes
add in the same kernel. Thus \eqref{eq:rectifiable-filling} holds,
completing the proof of \eqref{cr:fixed-G}. For compactly supported $g$, apply
the construction in $U$ with $\spt g\Subset U\Subset\Omega$.
\end{proof}

\Needspace{7\baselineskip}
\begin{proof}[Proof of the equivalence in Theorem~\ref{thm:intro-filling}]\phantomsection\label{proof:B}
Suppose first that \eqref{eq:spanning} holds. Given $G\in\Load$,
the corollary on fillings of finite gauge mass (\Cor~\ref{cor:wave-span}) gives $\F_1(G)<\infty$. For $\varepsilon>0$
choose $g\in L^1(\Omega;\X)$ with
\[
 \A g=G,\qquad \int_\Omega\gauge(g)\,dx\le\F_1(G)+\varepsilon/2.
\]
Applying the endpoint filling lemma (\Lem~\ref{thm:filling}) with error $\varepsilon/2$ yields
\ref{it:filling-endpoint} and \ref{it:filling-rectifiable} with the asserted mass bounds.

Conversely, suppose that $V_\A=\Span\lam\ne\X$. We show that both \ref{it:filling-endpoint} and \ref{it:filling-rectifiable} fail. Fix a vector $b\in V_\A^\perp$ with $|b| = 1$,
a ball $D\Subset\Omega$ and a nonzero $\chi\in C_c^\infty(D)$.
Set $G=\A(\chi b)\in\Load$. If $T$ is any filling of $G$, then $T-\chi b\Ld$ is $\A$-free in $D$.
Since $b\perp\Span\lam$ and $|b|=1$, the analyticity corollary (\Cor~\ref{cr:cor-defect}) shows
that $b\cdot T-\chi$ is real analytic on $D$.

In particular, if $T=\Tv{v}$ and $|\NZ{v}|<|D\setminus\spt\chi|$, then $b\cdot v-\chi$
vanishes on the set $D\setminus(\spt\chi\cup\NZ{v})$, which has positive measure. By analyticity, $b\cdot v=\chi$ a.e.\ throughout $D$.
Thus every such filling of $G$ satisfies $|E_v| \ge \min\{|E_\chi|,|D \setminus \spt \chi|\} > 0$, which shows that~\ref{it:filling-endpoint} cannot hold. If on the other hand $T$ is $(d-1)$-rectifiable, then
$b\cdot T$ is both singular and smooth on $D$, hence zero there.
This would mean that $\chi$ is analytic and compactly supported in $D$, contrary to $\chi\ne0$,
ruling out~\ref{it:filling-rectifiable}.
\end{proof}

\begin{corollary}[Rectifiable fillings]\label{cor:rectifiable-fillings}
Under the hypotheses of the endpoint filling lemma (\Lem~\ref{thm:filling}), the admissible
data are precisely the $\A$-boundaries of $(d-1)$-rectifiable
flat $\A$-chains. Moreover, every $(d-1)$-rectifiable flat $\A$-chain with finite mass is of the form
\[
	T = a \, \Hd \restr \Gamma
\]
where $\Gamma\subset\Omega$ is countably $(d-1)$-rectifiable and $a\in L^1(\Gamma,\Hd;\X)$
satisfies $\Asymb(n)a=0$ $\Hd$-a.e. for any Borel orientation normal $n : \Gamma \to S^{d-1}$.
\end{corollary}
\begin{proof}
Theorem~\ref{thm:intro-filling}\ref{it:filling-rectifiable} gives every $G\in\Load$ a rectifiable
filling. Proposition~\ref{prop:flat-loads} gives the equivalence
$T\in\FlatChains(\Omega)\Longleftrightarrow\A T\in\Load$. For the last assertion, write $T=a\,\Hd\restr\Gamma$.
By~\eqref{eq:flat-chain-decomposition}, $T$ is the restriction to $\Gamma$ of an $\A$-free measure.
Up to an $\Hd$-null set, decompose $\Gamma\cap\{a\ne0\}$ into countably many disjoint rectifiable pieces of finite
$\Hd$-measure. On each piece choose a Borel unit normal $n$ and apply
\cite[\Lem~2.3]{ArroyoRabasaDePhilippisHirschRindler19} to get $\Asymb(n)a=0$ $\Hd$-a.e.
\end{proof}

\subsection{Sharp \texorpdfstring{$L^p$}{Lp} filling estimates}\label{ssec:lp-filling}

We use the layer lemma below twice. Here we choose the widths so that the single layers have the
same gauge amplitude. In the cell problem of \S~\ref{ssec:cell} we choose them to realize a prescribed mixture of stresses.

\begin{lemma}[A layer construction for the cell problem]\label{lem:layers}
Let $Q\subset\R^d$ be an open cube and let
\[
 a=\sum_{\ell=1}^N \lambda_\ell b_\ell,\qquad
 b_\ell\in\lam,\quad \lambda_\ell>0,\quad
 \sum_{\ell=1}^N\lambda_\ell=1.
\]
For every $0<\vartheta<1/4$ there is $u\in L^\infty(Q;\X)$ satisfying
\begin{equation}\label{lp:layer-mean}
 \A(u^0-a\ind_Q)=0\text{ in }\R^d,\qquad
 \fint_Q u\,dx=a,\qquad
 \|\vartheta u\|_\infty\le C_N\max_\ell|b_\ell|.
\end{equation}
Moreover, there are a concentric open cube $Q'\Subset Q$, a period
$t>0$, and sets $L_1,\ldots,L_N\subset Q$ with the following properties.
\begin{enumerate}[label=\textup{(\roman*)},wide=1em]
\item Each $L_\ell$ is the union in $Q$ of parallel closed strips of
width $t\vartheta\lambda_\ell$ and period $t$, normal to a unit vector
$\xi_\ell$ satisfying $\Asymb(\xi_\ell)b_\ell=0$. On the inner cube,
\[
 \vartheta u=\sum_{\ell=1}^N b_\ell\ind_{L_\ell}
 \qquad\text{a.e.\ in }Q'.
\]
The relatively closed set $P=(Q\setminus Q')\cup\bigcup_{\ell=1}^N L_\ell$
carries $u$ and satisfies $|P|\le(\vartheta+\vartheta^2)|Q|$.

\item Let $O$ be the set of points of $Q$ covered by at least two
families, and put $D=(Q\setminus Q')\cup O$. Then
\[
 |O|\le\tfrac12\vartheta^2|Q|,\qquad |D|\le\vartheta^2|Q|.
\]
The portions $L_\ell\setminus D$ are pairwise disjoint, and for each $\ell$,
\[
 \vartheta u=b_\ell\quad\text{a.e.\ on }L_\ell\setminus D,\qquad
 |L_\ell\setminus D|
 =\bigl(\vartheta\lambda_\ell+O_N(\vartheta^2)\bigr)|Q|.
\]
\end{enumerate}
\end{lemma}

\begin{figure}[!htbp]
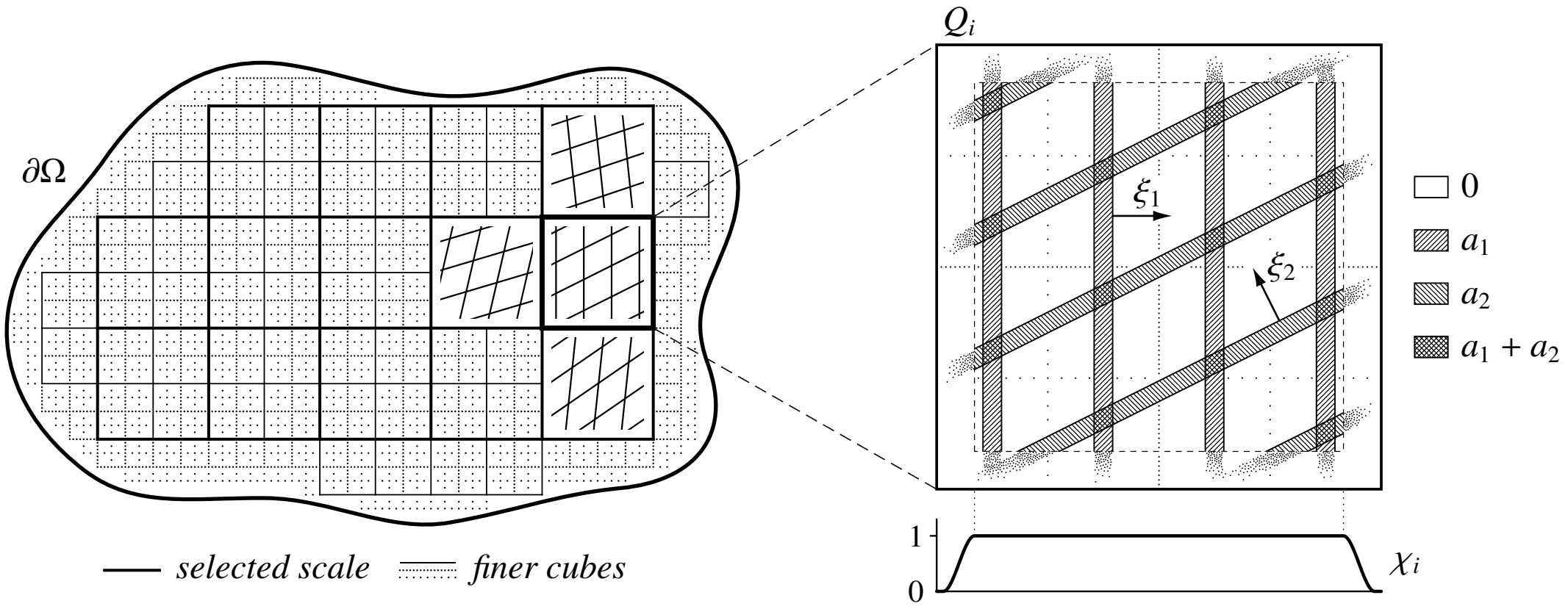

\centering
\newcommand{\RecoveryGrid}{
}
\RecoveryGrid
\captionsetup{skip=5pt}
\caption{The solid lines mark the cubes at the selected scale.
Finer cubes are used to fill the residual load. In the enlarged cube
$Q_i$ the legend gives $\vartheta u$ where $\chi_i=1$, with
$b_1=a_1$ and $b_2=a_2$.}\label{fig:recovery-grid}
\end{figure}

\begin{proof}
Choose a sufficiently large concentric open cube $Q'\Subset Q$ so that
$C=Q\setminus\overline{Q'}$ has volume at most $\vartheta^2|Q|/2$.
Take $\chi\in C_c^\infty(Q;[0,1])$ equal to one on a neighborhood
of $\overline{Q'}$. Next, choose directions $\xi_\ell\in S^{d-1}$
with $\Asymb(\xi_\ell)b_\ell=0$ and put $d_\ell=\vartheta\lambda_\ell$.
Writing $\widetilde{(\cdot)}$ to denote the $1$-periodic extension, set
\[
 I_t^\ell(x)=\widetilde{\ind}_{[0,d_\ell]}
 \left(\tfrac{x\cdot\xi_\ell}{t}+y_\ell\right),
 \qquad y_\ell\in[0,1).
\]
Write $b_\ell=\Bsymb(\xi_\ell)c_\ell$ by~\eqref{cr:symbol-potential}
and apply the construction in~\eqref{pw:wave} with the cutoff
$h=\lambda_\ell\chi$ and the profile
$\phi=d_\ell^{-1}\widetilde{\ind}_{[0,d_\ell]}$ to get potential
fields $w_t^\ell$ satisfying
\[
 \mathcal B w_t^\ell
 =\lambda_\ell\chi b_\ell(1-d_\ell^{-1}I_t^\ell)+r_t^\ell.
\]
Let
\[
w_t=\sum_{\ell=1}^N w_t^\ell \quad \text{ and } \quad r_t=-\sum_{\ell=1}^N r_t^\ell,
\]
so that, in $Q$,
\begin{equation}\label{lp:layer-form}
 u_t=a-\mathcal B w_t
 =(1-\chi)a+\frac{\chi}{\vartheta}\sum_\ell b_\ell I_t^\ell+r_t,
 \qquad \spt_Q r_t\subset C,\qquad
 \sup_y\|r_t\|_\infty=O(t).
\end{equation}
Here the cutoff and the profiles are fixed in~\eqref{pw:small-potential}.

\emph{Proof of~\eqref{lp:layer-mean}.}
Since $\A\B=0$ and the potentials have compact support in $Q$, both
identities in~\eqref{lp:layer-mean} hold for $u=u_t$. Indeed,
$u_t^0-a\ind_Q=-\B w_t$ in $\R^d$ and $\int_Q\B w_t\,dx=0$.
By construction, $\spt_Q u_t$ is contained in the relatively closed set
\[
 P_t=(Q\setminus Q')\cup\bigcup_{\ell=1}^N L_\ell,
 \qquad L_\ell=\{x\in Q:I_t^\ell(x)=1\}.
\]
Moreover, by periodic averaging,
\[
 \sum_\ell\left|\fint_Q I_t^\ell\,dx-d_\ell\right|\longrightarrow0
 \qquad\text{as }t\downarrow0,\quad\text{uniformly in }y.
\]
For $t$ small enough this sum is at most $\vartheta^2/2$. Thus $P_t$
carries $u_t$ and has volume at most $(\vartheta+\vartheta^2)|Q|$,
since $\sum_\ell d_\ell=\vartheta$ (see \Fig~\ref{fig:recovery-grid}).

Let $M=\max_\ell|b_\ell|$. Since $a=\sum_\ell\lambda_\ell b_\ell$
is a convex combination, $|a|\le M$. For $M>0$, choose $t$ small
enough that $\sup_y\|r_t\|_\infty\le M$. If $M=0$, take all the
potentials to be zero. The pointwise estimate $|\vartheta u_t|
 \le \vartheta(1-\chi)|a|+NM+\vartheta M
 \le (N+2\vartheta)M\le (N+1)M$
gives the bound with $C_N=N+1$.

\emph{Construction of the independent translations.}
Keep $t$ fixed, but sufficiently small so that the previous assertions
hold. Now let us choose $y=(y_1,\ldots,y_N)$ uniformly at random in
$\Torus^N$. For a fixed $x\in Q$, the $\ell$-th family covers $x$
precisely when $y_\ell$ lies in a translate of $[0,d_\ell]$ on $\Torus$.
Since $y_\ell$ is uniformly distributed, this occurs with probability
$d_\ell$. Since $I_t^\ell(x)$ is the indicator of this event,
$\Expect[I_t^\ell(x)]=d_\ell$, and therefore, as the phases are chosen
independently,
\[
 \Expect[I_t^\ell(x)I_t^j(x)]=d_\ell d_j\qquad(\ell\ne j),
\]
even when the two families of layers are parallel.

Write $n_y(x)=\sum_\ell I_t^\ell(x)$ for the number of families
covering $x$ when the phases are translated by $y$
(\Fig~\ref{fig:phase-overlap}). Since $n_y(x)(n_y(x)-1)$ counts the
ordered pairs of distinct families covering $x$ for this choice of
phases, we get
\[
 \Expect[n_y(x)(n_y(x)-1)]
 =2\sum_{\ell<j}d_\ell d_j
 \le\Bigl(\sum_\ell d_\ell\Bigr)^2
 =\vartheta^2.
\]

\emph{Choice of a good translation.}
By Fubini's theorem and the preceding pointwise estimate,
\[
 \int_{\Torus^N}\left(\int_Q n_y(x)(n_y(x)-1)\,dx\right)dy
 =\int_Q\Expect[n_y(x)(n_y(x)-1)]\,dx
 \le\vartheta^2|Q|.
\]
\par\smallskip\noindent\begin{minipage}{\linewidth}
\centering
\begin{tikzpicture}[
  x=1cm,y=1cm,line cap=round,line join=round,
  sublabel/.style={font=\small\itshape,inner sep=0pt,anchor=base},
  lab/.style={font=\footnotesize,inner sep=1.2pt},
  famlab/.style={font=\scriptsize,inner sep=0pt,anchor=base},
  frame/.style={draw=black,line width=.6pt,line join=miter},
  outline/.style={draw=black,line width=.36pt,line cap=butt}]
  \def\side{3.1}\def\np{3}\def\vf{1/6}
  \def\gapA{2.7}
  \def\pitch{.031}
  \pgfmathsetmacro{\period}{\side/\np}
  \pgfmathsetmacro{\stripew}{\period*\vf}
  \pgfmathsetmacro{\va}{\period/6}
  \pgfmathsetmacro{\vb}{\period/6+\period/2}
  \pgfmathsetmacro{\ha}{5*\period/12}
  \pgfmathtruncatemacro{\last}{\np-1}
  \path (-.27,0) ({2*\side+\gapA+.27},0);
  \def\halfrule{.12pt}
  \def\inkhatch#1#2#3#4#5#6#7{
    \begin{scope}
      \clip #1;
      \pgfmathsetmacro{\hs}{sin(#2)}\pgfmathsetmacro{\hc}{cos(#2)}
      \pgfmathsetmacro{\na}{-\hs*(#4)+\hc*(#5)}\pgfmathsetmacro{\nb}{-\hs*(#6)+\hc*(#5)}
      \pgfmathsetmacro{\nc}{-\hs*(#4)+\hc*(#7)}\pgfmathsetmacro{\nd}{-\hs*(#6)+\hc*(#7)}
      \pgfmathtruncatemacro{\kmin}{floor(min(\na,\nb,\nc,\nd)/#3)}
      \pgfmathtruncatemacro{\kmax}{ceil(max(\na,\nb,\nc,\nd)/#3)}
      \pgfmathsetmacro{\hl}{abs(#4)+abs(#5)+abs(#6)+abs(#7)+1}
      \pgftransformrotate{#2}
      \foreach \k in {\kmin,...,\kmax}{
        \pgfpathmoveto{\pgfqpoint{-\hl cm}{\dimexpr#3cm*\k-\halfrule\relax}}
        \pgfpathlineto{\pgfqpoint{\hl cm}{\dimexpr#3cm*\k-\halfrule\relax}}
        \pgfpathlineto{\pgfqpoint{\hl cm}{\dimexpr#3cm*\k+\halfrule\relax}}
        \pgfpathlineto{\pgfqpoint{-\hl cm}{\dimexpr#3cm*\k+\halfrule\relax}}
        \pgfpathclose}
      \pgfsetfillcolor{black}\pgfusepath{fill}
    \end{scope}}
  \def\verticalpath#1{
    \foreach \k in {0,...,\last}{({\k*\period+#1},0) rectangle ({\k*\period+#1+\stripew},\side)}}
  \def\horizontalpath{
    \foreach \jj in {0,...,\last}{(0,{\jj*\period+\ha}) rectangle (\side,{\jj*\period+\ha+\stripew})}}
  \def\verticaledges#1{
    \foreach \k in {0,...,\last}{
      \draw[outline] ({\k*\period+#1},0)--({\k*\period+#1},\side)
                     ({\k*\period+#1+\stripew},0)--({\k*\period+#1+\stripew},\side);}}
  \def\horizontalfamily{
    \inkhatch{\horizontalpath}{75}{\pitch}{0}{0}{\side}{\side}
    \foreach \jj in {0,...,\last}{
      \draw[outline] (0,{\jj*\period+\ha})--(\side,{\jj*\period+\ha})
                     (0,{\jj*\period+\ha+\stripew})--(\side,{\jj*\period+\ha+\stripew});
      \node[famlab,anchor=mid east] at (-.13,{\jj*\period+\ha+\stripew/2}) {3};}}

  \begin{scope}
    \node[sublabel] at ({\side/2},{\side+.68}) {aligned phases};
    \horizontalfamily
    \inkhatch{\verticalpath{\va}}{45}{\pitch}{0}{0}{\side}{\side}
    \inkhatch{\verticalpath{\va}}{135}{\pitch}{0}{0}{\side}{\side}
    \verticaledges{\va}
    \foreach \k in {0,...,\last}{
      \node[famlab] at ({\k*\period+\va+\stripew/2},{\side+.15}) {1,\,2};}
    \draw[frame] (0,0) rectangle (\side,\side);
    \node[lab,anchor=base] at ({\side/2},-.60) {$|\{n\ge2\}|=\theta\,|Q_i|$};
  \end{scope}

  \begin{scope}[shift={(\side,0)}]
    \draw[line width=.5pt,-{Latex[length=5pt,width=2.7pt]}]
      (.42,{.70*\side})--({\gapA-.62},{.70*\side})
      node[midway,above=1pt,lab] {$\Delta y_2=\tfrac12$};
    \foreach \m/\yy in {1/.42,2/.30,3/.18}{
      \pgfmathsetmacro{\kx}{(\gapA-.20)/2-.56}
      \pgfmathsetmacro{\ky}{\yy*\side-.095}
      \inkhatch{(\kx,\ky) rectangle ++(.30,.19)}{45}{\pitch}{\kx}{\ky}{\kx+.3}{\ky+.19}
      \ifnum\m>1
        \inkhatch{(\kx,\ky) rectangle ++(.30,.19)}{135}{\pitch}{\kx}{\ky}{\kx+.3}{\ky+.19}
      \fi
      \ifnum\m>2
        \inkhatch{(\kx,\ky) rectangle ++(.30,.19)}{75}{\pitch}{\kx}{\ky}{\kx+.3}{\ky+.19}
      \fi
      \draw[outline,line join=miter] (\kx,\ky) rectangle ++(.30,.19);
      \node[lab,anchor=mid west] at ({\kx+.38},{\yy*\side}) {$n=\m$};}
  \end{scope}

  \begin{scope}[shift={({\side+\gapA},0)}]
    \node[sublabel] at ({\side/2},{\side+.68}) {staggered phases};
    \horizontalfamily
    \inkhatch{\verticalpath{\va}}{45}{\pitch}{0}{0}{\side}{\side}
    \inkhatch{\verticalpath{\vb}}{135}{\pitch}{0}{0}{\side}{\side}
    \verticaledges{\va}\verticaledges{\vb}
    \foreach \k in {0,...,\last}{
      \node[famlab] at ({\k*\period+\va+\stripew/2},{\side+.15}) {1};
      \node[famlab] at ({\k*\period+\vb+\stripew/2},{\side+.15}) {2};}
    \draw[frame] (0,0) rectangle (\side,\side);
    \node[lab,anchor=base] at ({\side/2},-.60) {$|\{n\ge2\}|=2\theta^2\,|Q_i|$};
  \end{scope}
\end{tikzpicture}
\captionsetup{hypcap=false,skip=5pt}

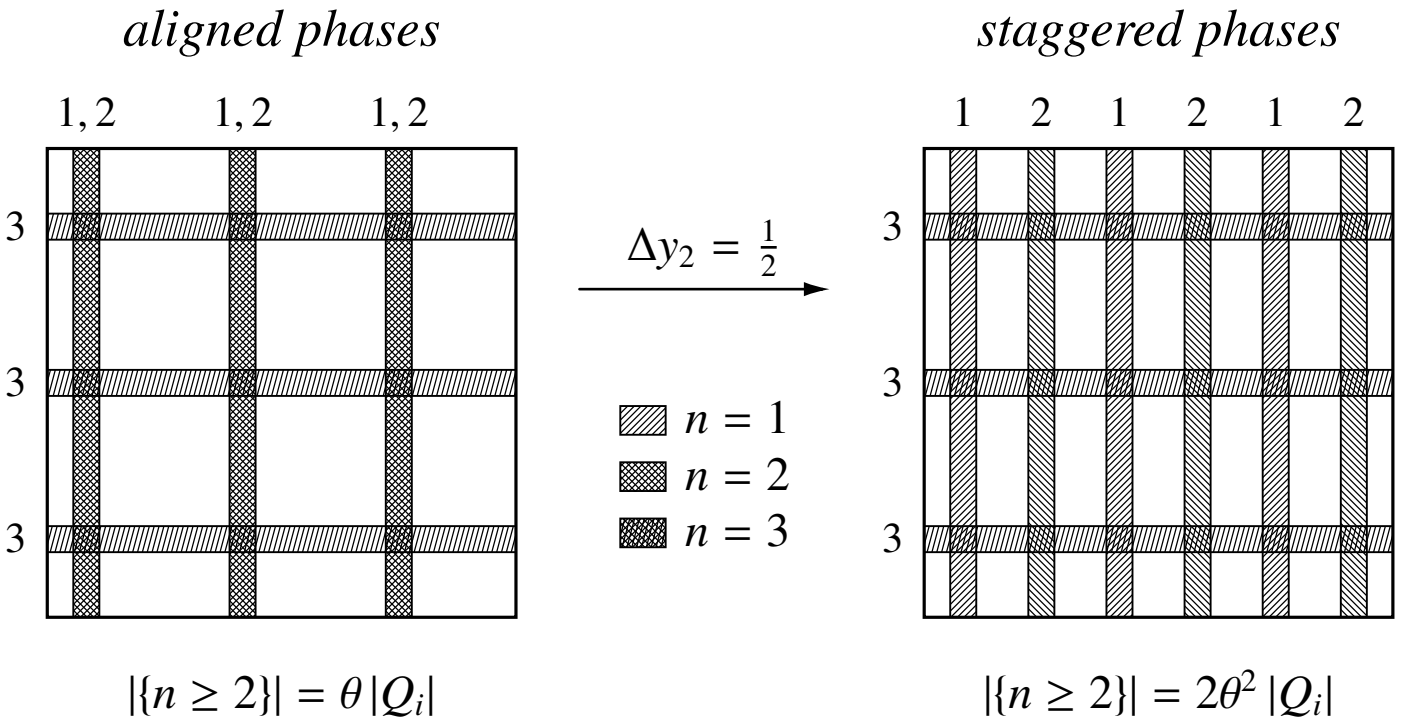
\captionof{figure}{Two vertical stripe families (1 and~2) and one horizontal family (3) in $Q_i$, each of volume fraction $\theta$ in this schematic drawing ($\theta=1/6$, so $\vartheta=3\theta=1/2$ exceeds the range in \Lem~\ref{lem:layers}). Translating family~2 by half a period leaves only transverse crossings. The hatching counts the active families $n$.}\label{fig:phase-overlap}
\end{minipage}\par\medskip
The integral over $\Torus^N$ is an average over all choices of phases. We may
therefore find, and fix once and for all, a translation
$\bar y\in\Torus^N$ for which
$\int_Q n_{\bar y}(x)(n_{\bar y}(x)-1)\,dx\le\vartheta^2|Q|$.
Take $u=u_t$ and $P=P_t$ for this choice of phases. The overlap set,
where at least two different families meet, is
$O=\{x\in Q:n_{\bar y}(x)\ge2\}$. Since
$n_{\bar y}(x)(n_{\bar y}(x)-1)\ge2$ at every point of $O$, we obtain
\[
 |O|\le\frac12\int_Q n_{\bar y}(x)(n_{\bar y}(x)-1)\,dx
      \le\frac{\vartheta^2}{2}|Q|.
\]

Removing the collar and the crossings leaves just the single layers
in~\eqref{lp:layer-form}, on which $\vartheta u=b_\ell$ for the
corresponding family. Since $|D|\le\vartheta^2|Q|$, removing $D$
from each $L_\ell$ changes its volume by at most $\vartheta^2|Q|$.
Together with the choice of $t$ and $d_\ell=\vartheta\lambda_\ell$,
this gives the stated volumes.
\end{proof}
\begin{remark}\label{rem:layer-cost}For a fixed mixture, the boundary strip and the overlaps contribute
$O(\vartheta)$ to the cost per unit material. Indeed, put
$M=\max_\ell|b_\ell|$. For any locally bounded Borel cost $W:\X\to\R$, estimate~\eqref{lp:layer-mean} and the bound
$|D|\le\vartheta^2|Q|$ give
\[
 \frac{1}{\vartheta|Q|}\int_D |W(\vartheta u)|\,dx
 \le \vartheta\sup_{|z|\le C_N M}|W(z)|.
\]
In particular, taking $W(z)=|z|$ gives
$\int_D|u|\,dx\le C_N M\,\vartheta|Q|$.

On each single layer $L_\ell\setminus D$ we have $\vartheta u=b_\ell$.
Using the volumes in the layer lemma (\Lem~\ref{lem:layers}\textup{(ii)}), we therefore obtain
\[
 \frac{1}{\vartheta|Q|}\int_P W(\vartheta u)\,dx
 =\sum_{\ell=1}^N\lambda_\ell W(b_\ell)+O(\vartheta)
 \qquad(\vartheta\downarrow0).
\]

\end{remark}

Fix $1\le p<\infty$ and put $\alpha=1-1/p$. On disjoint cubes
$Q_i\Subset\Omega$ let $g_i$ be the averages of $g\in L^p(\Omega;\X)$,
$M_i=\gauge(g_i)$ and $\bar g=\sum_i g_i\ind_{Q_i}$. As in
the cell average approximation lemma (\Lem~\ref{lem:phase-approximation}), a finite grid makes
$\|\gauge(g-\bar g)\|_p$ arbitrarily small. For $M_i>0$,
\eqref{eq:optimal-waves} writes $g_i/M_i$ as a convex combination
of at most $\dim\X$ unit wave-cone states. Apply the layer lemma (\Lem~\ref{lem:layers})
to this combination with fraction $\vartheta_i$ and put $v=M_i u_i$
on $Q_i$, taking $v=0$ elsewhere and on zero cells. Then
\begin{equation}\label{lp:cells}
 \A(v^0-\bar g^0)=0,\qquad \int_\Omega v\,dx=\int_\Omega\bar g\,dx,\qquad
 \gauge(v)\le C M_i/\vartheta_i\quad\text{on }Q_i .
\end{equation}
On each single layer outside the exceptional set, $\gauge(v)=M_i/\vartheta_i$.

\begin{lemma}[A preliminary estimate for the residual filling]\label{lp:rough}
Assume (CR) and (SP), and let $\Omega$ be bounded and open.
For $h\in L^p(\Omega;\X)$ and $0<\beta<|\Omega|$ there is
$w\in L^p(\Omega;\X)$ with
\begin{equation}\label{lp:rough-bound}
 \A(w^0-h^0)=0\text{ in }\R^d,\qquad
 |\NZ{w}|<\beta,\qquad
 \|\gauge(w)\|_p\le C\Bigl(\frac{|\Omega|}{\beta}\Bigr)^\alpha
                         \|\gauge(h)\|_p.
\end{equation}
Here, the constant $C$ depends on $\A$, $\gauge$, and $p$, but not on $h$ or $\beta$.
\end{lemma}

\begin{proof}

Apply~\eqref{lp:cells} to $h$ with $\vartheta_i=\beta/(4|\Omega|)$.
Then $|\NZ{v}|<\beta/2$ and, by the volume estimate and Jensen's inequality,
\[
 \|\gauge(v)\|_p^p
 \le C\sum_i |Q_i|\vartheta_i^{1-p}\gauge(h_i)^p
 \le C (|\Omega|/\beta)^{p-1}\|\gauge(h)\|_p^p ,
\]
where $h_i$ are the cell averages. The remaining datum is exactly
$\A(h-\bar h)^0$, and we may choose
$\|\gauge(h-\bar h)\|_p\le\frac14\|\gauge(h)\|_p$.
Iterate on the remainder, halving the volume budget at each step.
The successive fields have summable $L^p$ norms, bounded by the
right-hand side of~\eqref{lp:rough-bound} times $(2^\alpha/4)^j$
at step $j\ge0$. Their sum has carrier of volume less than $\beta$.
Since the remainders tend to zero in $L^p$, the equations telescope
to $\A w^0=\A h^0$. Summing the geometric series gives the bound.
\end{proof}

\begin{proposition}[Local layers in the sharp filling]\label{prop:filling-layers}
For a fixed \(g\in L^p(\Omega;\X)\), the fillings \(w_\eta\) of the global filling corollary (\Cor~\ref{cor:intro-global-filling}) may be chosen with exceptional sets \(D_\eta\subset\Omega\) satisfying
\[
 |D_\eta|=o(\eta),\qquad \eta^{p-1}\int_{D_\eta}\gauge(w_\eta)^p\,dx\longrightarrow0 .
\]
Off $D_\eta$, the nonzero field consists of slabs in finitely many construction cubes. Their
directions and relative weights in each cube come from~\eqref{eq:optimal-waves}. There is a common
gauge amplitude $R_\eta$, that is, $\gauge(w_\eta(x))=R_\eta$ for a.e.\ $x\in\NZ{w_\eta}\setminus D_\eta$.
The occupied fractions of the slabs tend uniformly to zero. For $g\ne0$, one can arrange
$\eta R_\eta\to\int_\Omega\gauge(g)\,dx$.
\end{proposition}

\begin{proof}[Proof of \eqref{eq:ld-filling}, Corollary~\ref{cor:intro-global-filling} and Proposition~\ref{prop:filling-layers}]\phantomsection\label{proof:C}

The lower bound in~\eqref{eq:ld-filling} follows from~\eqref{eq:holder}.
For the upper bound it suffices to prove~\eqref{eq:global} and then
take the infimum over $g$ in~\eqref{eq:Fp}. Assume $M=\normrho g>0$,
the zero case being immediate.

Fix $0<\kappa<1/2$ and choose the grid in~\eqref{lp:cells} with
$\|\gauge(g-\bar g)\|_p<\kappa$. Set
\begin{equation}\label{lp:amplitude}
 R=R_{\eta,\kappa}\coloneqq\frac{M}{(1-\kappa)\eta},\qquad \vartheta_i=\frac{M_i}{R}
 \quad(M_i>0).
\end{equation}
For this fixed grid, $\max_i\vartheta_i\to0$ as $\eta\downarrow0$.
On a single layer in $Q_i$ the gauge amplitude is $M_i/\vartheta_i=R$. By Jensen's inequality
$\sum_i |Q_i|M_i\le M$, so the layer lemma (\Lem~\ref{lem:layers}) gives
\[
 |\NZ{v}|\le M/R+O(R^{-2}),\qquad
 \int_\Omega\gauge(v)^p\,dx\le R^p\big(M/R+O(R^{-2})\big).
\]
Indeed, the collars and crossings have total volume
$O(R^{-2})$ and $\gauge(v)\le CR$ there. The constants in the
error terms may depend on the grid.

Apply the residual filling lemma (\Lem~\ref{lp:rough}) to $g-\bar g$ with budget $\kappa\eta/2$
and denote the filling by $z$. Then $w=v+z$ satisfies
$\A w^0=\A g^0$, $|\NZ{w}|<\eta$ for all sufficiently small $\eta$, and
\[
 \eta^\alpha\|\gauge(z)\|_p\le C_\Omega\kappa^{1/p},\qquad
 \limsup_{\eta\downarrow0}\eta^\alpha\|\gauge(w)\|_p
 \le \frac{M}{(1-\kappa)^\alpha}+C_\Omega\kappa^{1/p}.
\]
Letting $\kappa\downarrow0$ proves~\eqref{eq:global}. For the layer
description take $D_\eta$ to be the union of the collars, crossings and
$\NZ{z}$. Then $|D_\eta|\le O(R^{-2})+\kappa\eta/2$. Let $\kappa$
tend to zero sufficiently slowly that $|D_\eta|=o(\eta)$ and
$\max_i\vartheta_i\to0$. With this choice set $R_\eta=R_{\eta,\kappa(\eta)}$ in~\eqref{lp:amplitude}. Since $\eta R_\eta=M/(1-\kappa(\eta))\to M$, the bound
$\gauge(v)\le CR_\eta$ and the estimate on $z$ give the claimed vanishing
cost on $D_\eta$.
\end{proof}

\begin{remark}[Preservation of averages]\label{rem:mean-preservation}
The fillings in \Cor~\ref{cor:intro-global-filling} preserve the mean by summing~\eqref{lp:cells} over the successive remainders.
The rectifiable filling in \Lem~\ref{thm:filling} also preserves the mean, since the potential terms have zero integral and the remainders tend to zero in mass. The global equation alone need not determine the mean.
\end{remark}

\subsection{The cell problem for a prescribed mean}\label{ssec:cell}
For the global filling corollary (\Cor~\ref{cor:intro-global-filling}) we chose the layer widths so that all single layers had the
same gauge amplitude. In the recovery problem of \S~\ref{sec:compliance} the widths are determined by an optimal
mixture for a prescribed mean stress $s$. We also prescribe the volume fraction $\theta$ exactly. The field
must have the same mean and the same $\A$-boundary as $s\ind_Q$. This allows us to assemble the cubes
without introducing additional loads on their faces.

\begin{lemma}[Cell with prescribed mean and boundary load]\label{lem:recovery-cell}
Assume~\eqref{eq:standing} and~\eqref{eq:spanning}. Let $W:\X\to\R$ be finite
and convex, $Q$ an open cube and $s\in\X$. For every sufficiently small $\theta>0$ there are a connected
Lipschitz domain $P_\theta\subset Q$ and a field $u_\theta\in L^\infty(Q;\X)$ carried by $P_\theta$ such that
\[
 |P_\theta|=\theta|Q|,\qquad \partial Q\subset\partial P_\theta,
\]
\begin{equation}\label{gen:cell-load}
 \A(u_\theta^0-s\ind_Q)=0\quad\text{in }\R^d,\qquad \fint_Q u_\theta\,dx=s.
\end{equation}
For $H\in\{W,\WA\}$ we have
\begin{equation}\label{gen:cell-energy}
 \lim_{\theta\downarrow0}\fint_{P_\theta} H(\theta u_\theta)\,dx=\WA(s).
\end{equation}
If $W$ is superlinear, then for every $K<\infty$ the construction can be chosen so that, for $|s|\le K$,
\begin{equation}\label{cell:uniform}
 \|\theta u_\theta\|_\infty\le C_K,\qquad
 \left|\fint_{P_\theta}H(\theta u_\theta)\,dx-\WA(s)\right|\le C_K\theta
\end{equation}
for both costs, with $C_K$ independent of the cube.
\end{lemma}
\begin{proof}
Fix $\varepsilon>0$. We first choose a finite mixture
\begin{equation}\label{cell:mixture}
 s=\sum_{k=1}^N\lambda_k b_k,\qquad b_k\in\lam,\qquad
 \sum_{k=1}^N\lambda_k W(b_k)\le\WA(s)+\varepsilon,
\end{equation}
where $\lambda_k>0$ and $\sum_k\lambda_k=1$. Indeed, the infimum over finite mixtures is convex,
finite by~\eqref{eq:spanning}, and agrees with $W$ on $\lam$ by Jensen's inequality.
Applying Jensen's inequality to this convex function and any probability measure
in~\eqref{eq:mixture-general} identifies the infimum with $\WA(s)$. We keep the mixture fixed for now.

\emph{The layers and their carrier.} Apply the layer lemma (\Lem~\ref{lem:layers}) with
$\vartheta=(1-2\theta)\theta$, where $0<\theta<1/4$.
The resulting field $u_\theta$ satisfies~\eqref{gen:cell-load} by~\eqref{lp:layer-mean}.
Since $\vartheta\le\theta$, the relatively closed carrier $P$ in part~\textup{(i)} satisfies
\[
 \frac{|P|}{|Q|}\le\vartheta+\vartheta^2\le\theta-2\theta^2+\theta^2<\theta.
\]
Thus the open set $Q\setminus P$ has volume greater than $(1-\theta)|Q|$. By Vitali's covering theorem
it contains finitely many disjoint closed balls whose total volume still exceeds this quantity. Shrink all
radii by the same factor until the total volume is $(1-\theta)|Q|$. The complement $P_\theta$ of these balls
in $Q$ contains $P$ and a collar of $\partial Q$. It is connected since $d\ge2$, and its boundary is Lipschitz.

\emph{The cost of a single layer.} Let $D_\theta$ be the union of the outer collar $Q\setminus Q'$ and the overlaps
of the strip families $L_k$. By the layer lemma (\Lem~\ref{lem:layers}\textup{(ii)}),
\begin{equation}\label{cell:single}
 |D_\theta|\le\vartheta^2|Q|,\quad
 |L_k\setminus D_\theta|=\big(\vartheta\lambda_k+O_N(\vartheta^2)\big)|Q|,\quad
 \theta u_\theta=\frac{b_k}{1-2\theta}\quad\text{a.e. on }L_k\setminus D_\theta.
\end{equation}
The factor $1/(1-2\theta)$ occurs because the layer lemma prescribes $\vartheta u_\theta$, whereas the stress per unit
material is $\theta u_\theta$. Figure~\ref{fig:convex-cell-mixture} illustrates this distinction.

\begin{figure}[htbp]
\centering
\begin{tikzpicture}[x=1cm,y=1cm,line cap=round,line join=round,
  label text/.style={font=\footnotesize,inner sep=1pt},
  panel title/.style={font=\small\itshape,anchor=base,inner sep=0pt},
  guide/.style={draw=black!60,line width=.3pt,dash pattern=on 1.2pt off 1.6pt},
  axis/.style={line width=.5pt,-{Latex[length=4pt,width=2.5pt]}},
  frame/.style={line width=.52pt,line join=miter},
  first ink/.style={pattern={Lines[angle=35,distance=1.85pt,line width=.39pt]},pattern color=black!84},
  second ink/.style={pattern={Lines[angle=-48,distance=1.65pt,line width=.42pt]},pattern color=black!88}]
  \node[panel title] at (1.65,3.55) {mixture in stress space};
  \draw[axis] (-.18,0)--(3.85,0) node[label text,below right=-1pt] {$a_{11}$};
  \draw[axis] (0,-.14)--(0,2.85) node[label text,above] {$a_{22}$};
  \node[label text,below left] at (0,0) {$0$};
  \coordinate (state-one) at (3.30,0);
  \coordinate (state-two) at (0,2.25);
  \coordinate (mean) at (2.20,.75);
  \draw[guide] (2.20,0)--(mean)--(0,.75);
  \draw[line width=.85pt] (state-two)--(state-one);
  \draw[line width=.45pt] (1.055,1.434)--(1.145,1.566);
  \fill (state-one) circle[radius=1.5pt] (state-two) circle[radius=1.5pt];
  \draw[fill=white,line width=.8pt] (mean) circle[radius=2.15pt];
  \node[label text,below=2pt] at (state-one) {$b_1$};
  \node[label text,left=2pt] at (state-two) {$b_2$};
  \node[label text,above right=1pt] at (mean) {$s$};
  \node[label text] at (1.65,-.64) {$s=\tfrac23 b_1+\tfrac13 b_2$};

  \draw[line width=.63pt,-{Latex[length=5pt,width=3pt]}] (4.01,1.38)--(4.78,1.38);
  \begin{scope}[shift={(5.05,0)}]
    \node[panel title] at (1.92,3.55) {stripes in the cell interior};
    \def\horizontalbands{\foreach \j in {0,1,2}{
      (0,{\j*.96+.28}) rectangle (3.84,{\j*.96+.52})}}
    \def\verticalbands{\foreach \j in {0,1,2,3}{
      ({\j*.96+.42},0) rectangle ({\j*.96+.54},2.88)}}
    \fill[first ink] \horizontalbands;
    \fill[second ink] \verticalbands;
    \foreach \j in {0,1,2}{
      \draw[line width=.29pt] (0,{\j*.96+.28})--(3.84,{\j*.96+.28})
                              (0,{\j*.96+.52})--(3.84,{\j*.96+.52});}
    \foreach \j in {0,1,2,3}{
      \draw[line width=.29pt] ({\j*.96+.42},0)--({\j*.96+.42},2.88)
                              ({\j*.96+.54},0)--({\j*.96+.54},2.88);}
    \draw[frame] (0,0) rectangle (3.84,2.88);
    \draw[line width=.34pt] (.48,3.00)--(.48,3.14) (1.44,3.00)--(1.44,3.14)
                         (.48,3.07)--(1.44,3.07);
    \node[label text,fill=white,inner xsep=2.4pt] at (.96,3.07) {$t$};
    \node[label text] at (1.92,-.64) {$d_k=\vartheta\lambda_k$};

    \node[label text,anchor=base west] at (4.22,2.72) {$\vartheta u_\theta$};
    \node[label text,anchor=base west,font=\footnotesize\itshape] at (5.99,2.72) {area fraction};
    \draw[black!55,line width=.35pt] (4.20,2.57)--(8.04,2.57);
    \def\keyshape{(4.22,-.095) rectangle (4.56,.095)}
    \def\firstkey{\fill[first ink] \keyshape;}
    \def\secondkey{\fill[second ink] \keyshape;}
    \foreach \level/\state/\share/\inks in {
      2.24/{0}/{(1-d_1)(1-d_2)}/{},
      1.66/{b_1}/{d_1(1-d_2)}/{\firstkey},
      1.08/{b_2}/{d_2(1-d_1)}/{\secondkey},
      .50/{b_1+b_2}/{d_1d_2}/{\firstkey\secondkey}}{
      \begin{scope}[shift={(0,\level)}]
        \inks
        \draw[line width=.36pt] \keyshape;
        \node[label text,anchor=mid west] at (4.67,0) {$\state$};
        \node[label text,anchor=mid west] at (5.99,0) {$\share$};
      \end{scope}}
  \end{scope}
\end{tikzpicture}
\captionsetup{skip=5pt}
\caption{Two families of layers for planar symmetric divergence. The uniaxial stresses $b_1$ and $b_2$ have
mean $s$ with weights $2/3$ and $1/3$. In the inner cube, the strips of family $k$ have period $t$ and width $td_k$, with
$d_k=\vartheta\lambda_k$. The widths are exaggerated for clarity. The table gives $\vartheta u_\theta$ on complete periods. The crossings
occupy a fraction $d_1d_2=O(\theta^2)$.}
\label{fig:convex-cell-mixture}
\end{figure}
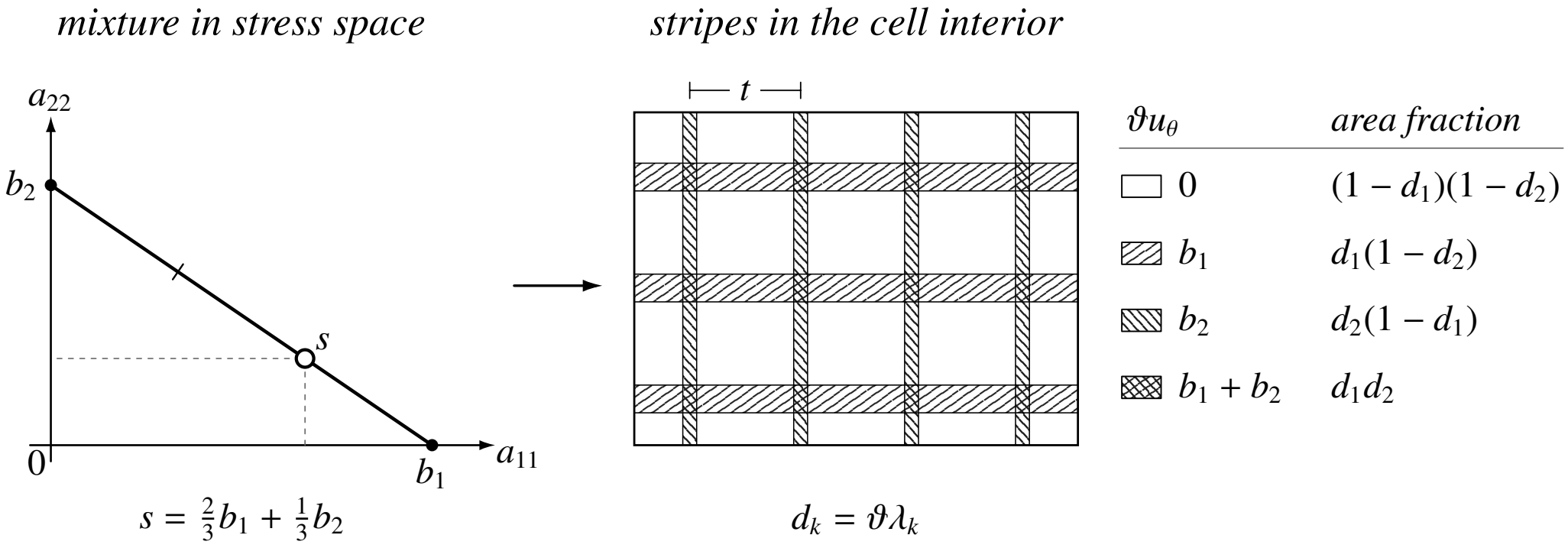

Summing~\eqref{cell:single} over $k$ shows that the disjoint single layers occupy a volume $(\vartheta+O_N(\theta^2))|Q|$.
Since $\theta-\vartheta=2\theta^2$, only $O_N(\theta^2)|Q|$ of $P_\theta$ remains. On this remainder, $\theta u_\theta$ is bounded
by~\eqref{lp:layer-mean} because $\theta/\vartheta\le2$. As in the cost estimate of \Rem~\ref{rem:layer-cost}, the remainder therefore
contributes $O(\theta)$ to the average over $P_\theta$. Thus
\begin{equation}\label{cell:cost}
 \begin{aligned}
 \fint_{P_\theta}H(\theta u_\theta)\,dx
 &=(1-2\theta)\sum_k\lambda_k H\left(\frac{b_k}{1-2\theta}\right)+O(\theta)\\
 &=\sum_k\lambda_k W(b_k)+O(\theta).
 \end{aligned}
\end{equation}
For the last equality we used local Lipschitz continuity and the identity $\WA=W$ on $\lam$
in~\eqref{eq:mixture-general}. The constants in~\eqref{cell:cost} depend on the mixture only through $N$ and $\max_k|b_k|$.
For a general finite convex $W$, let $\varepsilon$ tend to zero sufficiently slowly with $\theta$ in~\eqref{cell:mixture}.
This proves~\eqref{gen:cell-energy}.

\emph{Uniformity for bounded means.} When $W$ is superlinear, a minimizing sequence in~\eqref{eq:mixture-general} is tight
and has uniformly integrable first moments. A weak limit therefore has mean $s$, is carried by the
closed cone $\lam$, and minimizes the cost by lower semicontinuity. Let $Z\in\partial\WA(s)$. On $\lam$
we have $W(b)=\WA(b)\ge\WA(s)+Z\cdot(b-s)$. Equality holds almost everywhere for the minimizing
measure, since both sides have integral $\WA(s)$. Its support thus lies in
\[
 \{b\in\lam:W(b)=\WA(s)+Z\cdot(b-s)\}.
\]
For $|s|\le K$, both $\WA(s)$ and $Z$ are bounded uniformly. Superlinearity of $W$ therefore puts all
these contact sets in a fixed ball. By Carath\'eodory's theorem, $s$ is a convex combination of at most
$\dim\X+1$ points in this compact contact set. We have therefore shown that an optimal mixture can be chosen with
\begin{equation}\label{cell:bounded}
 \sum_k\lambda_k W(b_k)=\WA(s),\quad N\le\dim\X+1,\quad \max_k|b_k|\le C_K.
\end{equation}
Now~\eqref{lp:layer-mean} and~\eqref{cell:cost} give both estimates in~\eqref{cell:uniform}.
\end{proof}

\subsection{Concentrations and vanishing carriers}\label{ssec:GYM}
We use the standard notation for generalized Young measures~\cite{DiPernaMajda87,AlibertBouchitte97,KristensenRindler10,ArroyoRabasa20}.
For measures on $\Ob$ we understand $\Ld$ as $\Leb^d\restr\Omega$, even when $|\partial\Omega|>0$.
We write $u_n\toY\bnu=(\nu_x,\lambda,\nu_x^\infty)$ if
\[
 g(u_n)\Ld\ws\la\nu_x,g\ra\Ld+\la\nu_x^\infty,g^\infty\ra\lambda\quad\text{in }\Meas(\Ob)
\]
for every admissible integrand $g$, that is, every continuous $g:\X\to\R$ of linear growth with strong
recession function $g^\infty(z)=\lim_{t\to\infty,\,z'\to z}g(tz')/t$ on $\sphere$.
Testing with the identity gives the barycenter
$\bar\bnu=\la\nu_x,\bary\ra\Ld+\la\nu_x^\infty,\bary\ra\lambda$.
We call $\bnu$ $\A$-free if it is generated by $\A$-free $L^1$ fields.

As in the proof of~\cite[\Lem~3.1]{ArroyoRabasaNobiliViolo26}, an $L^1$-bounded sequence generates $(\delta_0,\lambda,\nu_x^\infty)$
precisely when it converges to zero in measure and satisfies~\eqref{eq:concentration-pair}.
Indeed, test first with $\min\{1,|z|\}$ and with the positively one-homogeneous
extensions of continuous functions on $\sphere$. Conversely, write
$g(z)=g(0)+|z|g^\infty(z/|z|)+r(z)$, with the homogeneous term set to zero at $z=0$.
Strong recession gives $r(z)=o(|z|)$ at infinity. Outside a large ball $|r(z)|\le\varepsilon|z|$,
while inside it $r$ is bounded and continuous with $r(0)=0$. Hence $r(u_n)\to0$ in $L^1$
by the uniform $L^1$ bound and convergence in measure.
The first marginal,
the first moment in $z$ and the total mass in that formula give
\begin{equation}\label{eq:concentration-limits}
 |u_n|\Ld\ws\lambda,\quad u_n\Ld\ws b\lambda,\quad \|u_n\|_{L^1}\to\lambda(\Ob),
 \qquad b(x)\coloneqq\int_{\sphere} z\,d\nu_x^\infty(z).
\end{equation}

\begin{proof}[Proof of the concentration pair corollary (\Cor~\ref{cor:concentration-pairs})]
An $L^1$-small perturbation preserves the generated Young measure~\cite[\Prop~4.1]{ArroyoRabasa20},
so \Thm~\ref{thm:main} gives the first assertion. For the regular assertion, a positive rescaling reduces any nonzero
concentration measure to mass one. By~\eqref{eq:concentration-limits}, normalizing a generator of a mass-one pair
changes it by $o(1)$ in $L^1$. The equivalence now follows from the unit-ball criterion
(\Thm~\ref{cr:thm-characterization} in Appendix~\ref{app:control}).
\end{proof}

\begin{corollary}[Preserving the global equation in Theorem~\ref{thm:main}]\label{lem:modification}
The fields \(v_j\) in \Thm~\ref{thm:main} can be chosen so that \(\A(v_j^0-u_j^0)=0\) in \(\R^d\) for each \(j\).
\end{corollary}

\begin{proof}[Proof of Theorem~\ref{thm:main} and Corollary~\ref{lem:modification}]\phantomsection\label{proof:D}
Since \(u_j\to0\) in measure, choose \(\delta_j\downarrow0\) slowly enough that \(E_j=\{|u_j|>\delta_j\}\) has \(|E_j|\to0\). The discarded field \(r_j=u_j\ind_{\Omega\setminus E_j}\) satisfies \(\normrho{r_j}\le C_\gauge\delta_j|\Omega|\). By \eqref{cr:fixed-G}, there is \(w_j\) with \(\A w_j^0=\A r_j^0\), \(|\NZ{w_j}|<1/j\), and \(\normrho{w_j}\le\normrho{r_j}+1/j\). Put \(v_j=u_j-r_j+w_j\). Then \(\A(v_j^0-u_j^0)=0\) globally, and
\[
 \normrho{v_j-u_j}\le2\normrho{r_j}+j^{-1},\qquad
 |\NZ{v_j}|\le |E_j|+j^{-1}.
\]
By outer regularity the carriers lie in open sets of vanishing volume.
The $L^1$ approximation preserves the generated Young measure.
\end{proof}

\section{Local cutoffs by potentials}\label{cr:sec-control}
To open a hole in an $\A$-free field, we subtract a second $\A$-free field which agrees with it on a ball
and vanishes outside a slightly larger ball. The cost of this operation must be controlled by the
original field on the larger ball. We formulate the estimates used in \S~\ref{cr:sec-regular} and derive them from
local potentials. Throughout this section $\A$ is homogeneous of arbitrary order and satisfies~\eqref{eq:standing}.
For a ball $D$, $\alpha D$ denotes the concentric ball with radius multiplied by $\alpha$.

\begin{definition}[Quantitative local cutoff property]\label{cr:def-cutoff}
The operator $\A$ has property \textup{(L)} if for every
$\theta\in(0,1/4)$ there is $C_\theta<\infty$ such that, whenever $D$ is
a ball and $\mu\in\Meas(D;\X)$ satisfies $\A\mu=0$ in $D$, there is
$q\in\Meas(\R^d;\X)$ with
\begin{equation}\label{cr:L}
 \spt q\Subset D,\qquad \A q=0\text{ in }\R^d,\qquad
 q=\mu\text{ on }(1-\theta)D,\qquad
 |q|(D)\le C_\theta|\mu|(D).
\end{equation}
If $\mu$ has an $L^1$ density, the cutoff can be chosen to have an $L^1$
density as well. Moreover, for every $1<p<\infty$ there is
$C_{\theta,p}<\infty$ such that, if $\mu=u\Ld$ with
$u\in L^p(D;\X)$, the cutoff can be chosen in $L^p(\R^d;\X)$ with
\begin{equation}\label{bir:lp-cutoff}
 \|q\|_{L^p(\R^d)}\le C_{\theta,p}\|u\|_{L^p(D)}.
\end{equation}
\end{definition}

The cutoff criterion (\Thm~\ref{cr:thm-cutoff} in Appendix~\ref{app:control}) says that \textup{(L)} is equivalent
to algebraic controllability. Here we derive~\eqref{cr:L} and~\eqref{bir:lp-cutoff} from a potential representation of smooth $\A$-free fields on balls.
Cutting off a potential of order $m$ requires estimates only through
order $m-1$. The next lemma gives these estimates on smaller balls.

\begin{lemma}[A local measure potential estimate]\label{cr:lem-potential}
Let $\B$ be a homogeneous operator of order $m\ge1$ satisfying
\eqref{cr:symbol-potential}. Suppose that on every ball $D$,
\begin{equation}\label{cr:actual-exactness}
 \B C^\infty(D;\Z)=C^\infty(D;\X)\cap\ker\A.
\end{equation}
For $0<\alpha<1$ and every $\A$-free finite measure $\mu$ on $B_r$, there
is $u\in W^{m-1,1}(B_{\alpha r};\Z)$ with
\begin{equation}\label{cr:potential-bound}
 \B u=\mu\text{ on }B_{\alpha r},\qquad
 \sum_{\ell=0}^{m-1}r^{\ell-m}
       \|D^\ell u\|_{L^1(B_{\alpha r})}
 \le C_\alpha |\mu|(B_r).
\end{equation}
The constant depends only on the operators and the ratio $\alpha$.
For $\mu=f\Ld$, $f\in L^p$, $1<p<\infty$, the same estimate
holds with $L^p$ norms on the left and $C_{\alpha,p}\|f\|_{L^p(B_r)}$
on the right.
\end{lemma}

\begin{proof}

Scale to $r=1$ and extend $\mu$ by zero. With Fourier factors included
in the symbols, let $T_\A,T_\B$ have symbols
$\chi\widehat{\Asymb}^{\dagger},\chi\widehat{\Bsymb}^{\dagger}$,
where $\dagger$ denotes the Moore--Penrose inverse and $\chi$ is
a real, even smooth cutoff vanishing near zero and equal to one at high frequencies.
Constant rank gives smoothness off zero. Set $u_0=T_\B\mu^0$.
For $\ell<m$ the kernel of $D^\ell T_\B$ is integrable, since
its dyadic pieces have $L^1$ norms $O(2^{-j(m-\ell)})$ for $j\ge0$
by scaling. Young's inequality thus gives both estimates for $u_0$.

By~\eqref{cr:symbol-potential} the projections
$\widehat{\Bsymb}\widehat{\Bsymb}^{\dagger}$ and
$\widehat{\Asymb}^{\dagger}\widehat{\Asymb}$ are complementary. Hence
\begin{equation}\label{cr:residual}
 h=\mu-\B u_0
 =\operatorname{Op}(1-\chi)\mu^0+T_\A\A\mu^0\quad\text{in }B_1 .
\end{equation}
This residual is $\A$-free and
$\|h\|_{C^s(K)}\le C_{K,s}|\mu|(B_1)$ for every $K\Subset B_1$ and $s$.
Indeed, the first term is smoothing. In the second, $\A\mu^0$ is
supported on $\partial B_1$. Insert a cutoff equal to one near the
boundary and vanishing near $K$, and transfer the derivatives to
the cutoff and the kernel, which is smooth off the diagonal.

By~\eqref{cr:actual-exactness}, $\B$ maps $C^\infty(B_1;\Z)$ onto the
closed subspace of smooth $\A$-free fields. Applied to the seminorm
$\|\cdot\|_{C^{m-1}(\overline B_\alpha)}$, the open mapping theorem
for Fr\'echet spaces gives, for some $K\Subset B_1$ and $s$,
\[
 \inf_{\B v=h}\|v\|_{C^{m-1}(\overline B_\alpha)}
 \le C_\alpha\|h\|_{C^s(K)} .
\]
Choose $v$ within $|\mu|(B_1)$ of this infimum, taking $v=0$ if
$\mu=0$. Then $u_0+v$ has the required bounds, since
$\|f\|_1\le C_p\|f\|_p$ on $B_1$. Rescaling the potential by $r^m$
gives~\eqref{cr:potential-bound} and its $L^p$ version.

\end{proof}

\begin{corollary}[Cutoffs from local potentials]\label{cr:cor-local}
If a homogeneous operator $\B$ of positive order satisfies~\eqref{cr:symbol-potential}
and~\eqref{cr:actual-exactness}, then $\A$ has property \textup{(L)}.
\end{corollary}
\begin{proof}
Let $D$ have radius $r$. Apply the local potential estimate (\Lem~\ref{cr:lem-potential}) with
$\alpha=1-\theta/2$ to obtain a potential $u$ on $\alpha D$. Choose
$\zeta\in C_c^\infty((1-\theta/2)D)$ with $\zeta=1$ on
$(1-\theta)D$ and $|D^j\zeta|\le C_{j,\theta}r^{-j}$.
The distribution
\[
 q=\B(\zeta u)=\zeta\mu+[\B,\zeta]u
\]
is a finite measure, is globally $\A$-free, and equals $\mu$ on the
inner ball. The commutator uses only derivatives of $u$ of order at most
$m-1$, so \eqref{cr:potential-bound} proves \eqref{cr:L}. If $\mu$ is
in $L^1$, so is $q$. For $\mu=u_1\Ld$ with $u_1\in L^p(D;\X)$,
the $L^p$ version of~\eqref{cr:potential-bound} gives
\[
 \|q\|_p\le\|u_1\|_{L^p(D)}+C_\theta\sum_{\ell=0}^{m-1} r^{\ell-m}
 \|D^\ell u\|_{L^p((1-\theta/2)D)}\le C_{\theta,p}\|u_1\|_{L^p(D)}.
\]
This proves~\eqref{bir:lp-cutoff}. For $\A=0$ one can also take $q=\zeta\mu$ directly.
\end{proof}

\section{From carriers to regular supports}\label{cr:sec-regular}
A carrier of arbitrarily small volume can meet every ball of $\Omega$. We use the cutoff property of
\S~\ref{cr:sec-control} to open finitely many holes while preserving the equation on all of $\R^d$.
For the recovery construction in \S~\ref{ssec:joint-proof} we also need to control where the field changes.

\begin{lemma}[Support regularization]\label{cr:lem-upgrade}
Assume property \textup{(L)}. Let $\Omega\subset\R^d$ be bounded and
open, and let $\mu\in\Meas(\Omega;\X)$ be $\A$-free and carried by a Borel
set $E\subset\Omega$. For every $\varepsilon>0$, there are an $\A$-free measure
$\tilde\mu$ and an open set $\omega\subset\Omega$ such that
\begin{gather}\label{cr:upgrade}
 \|\tilde\mu-\mu\|_{\Meas(\Omega)}<\varepsilon,
 \qquad \spt_\Omega\tilde\mu\subset \omega,
 \qquad |\omega|\le |E|+\varepsilon,\\
 \partial\Omega\subset\partial \omega,
 \qquad\partial \omega\cap\Omega\text{ is a finite disjoint union of spheres}.
 \nonumber
\end{gather}
The correction $\tilde\mu-\mu$ has compact support in $\Omega$, and
\begin{equation}\label{cr:upgrade-load}
 \A(\tilde\mu^0-\mu^0)=0\quad\text{in }\R^d,\qquad |\omega\mathbin\triangle E|<\varepsilon.
\end{equation}
The set $\omega$ is obtained by removing finitely many disjoint closed balls compactly contained in $\Omega$.
If $\Omega$ is a connected Lipschitz domain, so is $\omega$. Absolute continuity with an $L^1$ density is preserved.
If $\mu=u\Ld$ with $u\in L^p(\Omega;\X)$, $1<p<\infty$, we may choose $\tilde\mu=\tilde u\Ld$ so that, in addition,
\begin{equation}\label{cr:upgrade-field}
 \|\tilde u-u\|_{L^p(\Omega)}<\varepsilon,\qquad |\{\tilde u\ne u\}|<\varepsilon.
\end{equation}
\end{lemma}
\begin{proof}

Choose $\theta\in(0,1/4)$ with $[1-(1-2\theta)^d]|\Omega|<\varepsilon/3$,
then a compact $K\subset E$ with $|E\setminus K|<\varepsilon/3$
and $C_\theta|\mu|(\Omega\setminus K)<\varepsilon$. In the $L^p$ case
also require $C_{\theta,p}\|u\|_{L^p(\Omega\setminus K)}<\varepsilon$.
By Vitali's theorem choose finitely many disjoint balls
$D_i\Subset\Omega\setminus K$ leaving volume less than $\varepsilon/3$
uncovered there. Apply \textup{(L)} on each $D_i$ to obtain $q_i$, and set
\[
 \tilde\mu=\mu-\sum_iq_i,\qquad
 \omega=\Omega\setminus\bigcup_i\overline{(1-2\theta)D_i}.
\]
The correction is compactly supported and globally $\A$-free. Disjointness
gives the mass bound by~\eqref{cr:L}, and the $L^p$ bound by summing
the $p$-th powers in~\eqref{bir:lp-cutoff}. Since $\tilde\mu$ vanishes
on $(1-\theta)D_i$, its relative support lies in $\omega$.
The set $\omega\setminus K$ consists of the uncovered part of $\Omega\setminus K$ and the shells around the holes,
up to null sets. Thus $K\subset E\cap\omega$ and
\[
 |\omega\setminus K|\le\varepsilon/3+[1-(1-2\theta)^d]|\Omega|<2\varepsilon/3.
\]
This gives $|\omega\mathbin\triangle E|\le|\omega\setminus K|+|E\setminus K|<\varepsilon$.
For densities, the correction vanishes on $K$ and both fields vanish a.e.\ outside $E\cup\omega$.
Hence, up to a null set,
\[
 \{\tilde u\ne u\}\subset(E\setminus K)\cup(\omega\setminus K),
\]
which proves the second estimate in~\eqref{cr:upgrade-field}. The holes are separated from one another and from
$\partial\Omega$. Their removal preserves Lipschitz regularity and, since $d\ge2$, connectedness, by rerouting paths through thin annuli.
\end{proof}

\begin{corollary}[Regularizing a carrier sequence]\label{cr:cor-upgrade}
Assume property \textup{(L)}. Every bounded $\A$-free sequence
$(u_j) \subset L^1(\Omega;\X)$ carried by a sequence of Borel sets $(E_j)$ with $|E_j|\to0$ admits another $\A$-free sequence $(v_j)$ with
$\|u_j-v_j\|_1\to0$ and sets $\omega_j$ satisfying \eqref{cr:regular} and
$|\omega_j|\to0$. For every subsequence $(j_k)$ and every
generalized Young measure $\bnu$,
\[
 u_{j_k}\toY\bnu \quad\Longleftrightarrow\quad v_{j_k}\toY\bnu .
\]
If this common limit has concentration mass $\lambda(\Ob)=1$, then,
after discarding finitely many terms, the normalized fields
$v_{j_k}/\|v_{j_k}\|_1$ form a normalized regular vanishing sequence in the
sense of \cite[\Def~1.1]{ArroyoRabasaNobiliViolo26} and
generate $\bnu$.
\end{corollary}

\begin{proof}
Apply the support regularization lemma (\Lem~\ref{cr:lem-upgrade}) with errors tending to zero.
The $L^1$ distance tends to zero along every subsequence, so
$L^1$ stability of Young-measure generation gives the equivalence.
Since $|E_j|\to0$, the oscillation measure of any such limit is
$\delta_0$. If $\lambda(\Ob)=1$, \eqref{eq:concentration-limits}
gives $\|v_{j_k}\|_1\to1$. Normalization then changes the fields by
$|1-\|v_{j_k}\|_1|$ in $L^1$ and preserves their supports.
\end{proof}

\begin{corollary}[Vanishing supports under the cutoff property]\label{cr:cor-support}
Assume~\eqref{eq:standing}, \eqref{eq:spanning} and property \textup{(L)}. On a bounded connected Lipschitz domain
every concentrating sequence of $\A$-free fields admits a regular vanishing sequence satisfying~\eqref{eq:regular}.
The carrying domains can be chosen connected, with relative boundaries consisting of finitely many disjoint spheres.
\end{corollary}
\begin{proof}
The global approximation corollary (\Cor~\ref{lem:modification}) first gives approximants carried by sets of
vanishing volume. Apply the support regularization lemma (\Lem~\ref{cr:lem-upgrade}) to these approximants
with errors tending to zero. Both changes tend to zero in $L^1$ and have globally $\A$-free zero extensions,
the second by~\eqref{cr:upgrade-load}. This proves~\eqref{eq:regular}.
\end{proof}

\section{The lower bound}\label{sec:lower}
As the volume of the design tends to zero, the field concentrates. To compute the cost of this
concentration we keep track of the material density as well. The ratio of the two densities gives the
stress on the material. We use this observation to prove the lower bound in
\S~\ref{ssec:joint-lower}.

Throughout this section $\A$ is a first-order operator satisfying~\eqref{eq:standing}. We allow arbitrary measurable
carriers and a fixed load $G$ as in the compactness and lower bound lemma (\Lem~\ref{prop:lower}). The
additional hypotheses for recovery enter in \S~\ref{sec:compliance}.

\subsection{The material density and the perspective}\label{ssec:perspective}
In the notation of \Lem~\ref{prop:lower}, write
\begin{equation}\label{pre:pair}
 m_n=\varepsilon_n^{-1}\ind_{\omega_n},\qquad \mu_n=m_n\Ld,\qquad
 u_n=m_n\sigma_n,\qquad T_n=u_n\Ld.
\end{equation}
We take $u_n=0$ off $\omega_n$. The pair $(u_n,m_n)$ tends to zero in measure since
$|\omega_n|=\varepsilon_n\to0$. On the material $\sigma_n=u_n/m_n$, so the cost per unit volume is $m_nW(u_n/m_n)$.
This leads us to the \emph{perspective} of $W$. For finite convex superlinear $W$ it is given by
\begin{equation}\label{pre:perspective}
 P_W(a,s)=\sup_{z\in\X}\{z\cdot a-sW^*(z)\}=
 \begin{cases}
 sW(a/s),&s>0,\\
 0,&(a,s)=(0,0),\\
 +\infty,&\text{otherwise}.
 \end{cases}
\end{equation}
Here $\varphi^*(z)=\sup_{a\in\X}\{z\cdot a-\varphi(a)\}$ denotes the Fenchel conjugate.
The perspective is convex, lower semicontinuous and positively one-homogeneous in the pair $(a,s)$,
regardless of the homogeneity of $W$. By~\eqref{pre:pair},
\begin{equation}\label{pre:material}
 \int_\Omega W(\sigma_n)\,d\mu_n=\int_{\omega_n}m_n W(u_n/m_n)\,dx
 =\int_\Omega P_W(u_n,m_n)\,dx.
\end{equation}
For a positively one-homogeneous integrand $P$ on $\X\times\R$, whenever the integral is defined, we write
\begin{equation}\label{pre:measure}
 \int_{\Ob}P(T,\mu)\coloneqq\int_{\Ob}P\left(\frac{dT}{d\gamma},\frac{d\mu}{d\gamma}\right)\,d\gamma,
 \qquad\gamma=|T|+\mu.
\end{equation}
By homogeneity the value is unchanged if we use any other finite positive measure dominating
both $T$ and $\mu$. For $P=P_W$ we have
\begin{equation}\label{pre:ac}
 \int_{\Ob}P_W(T,\mu)<\infty\quad\Longrightarrow\quad T\ll\mu.
\end{equation}
Indeed, on a $\mu$-null set we have $\gamma=|T|$ and $d\mu/d\gamma=0$ almost everywhere with respect to $\gamma$.
By~\eqref{pre:perspective}, finiteness forces $dT/d|T|=0$ there. The polar vector has norm one $|T|$-a.e., so the set is
$|T|$-null. Taking $\gamma=\mu$ in~\eqref{pre:measure} then gives $\int_{\Ob}P_W(T,\mu)=\int_{\Ob}W(dT/d\mu)\,d\mu$.

Write $\delta_C$ for the function equal to zero on $C$ and $+\infty$ elsewhere. The mixture formula~\eqref{eq:mixture-general} gives
\begin{equation}\label{gen:effective-density}
\WA=(W+\delta_{\lam})^{**},\qquad
(\WA)^*(z)=\sup_{a\in\lam}\{z\cdot a-W(a)\}.
\end{equation}
Indeed, mixing probability measures gives convexity, and Jensen's
inequality gives $\WA\ge W$ with equality on $\lam$. The mixture
cost is finite on $\Span\lam$ by taking finite combinations of
wave-cone states. It is thus continuous on this closed subspace and infinite outside it, hence lower
semicontinuous on $\X$. Averaging $z\cdot a-W(a)$ over the cone cannot improve on its supremum over
single states. This gives the second identity and then the first by biconjugation, even without~\eqref{eq:spanning}.

\begin{spanremark}[Reduction to the span of the wave cone]
Set $V_\A=\Span\lam$ and let $Q$ be the orthogonal projection onto $V_\A^\perp$.
Under the hypotheses of \Lem~\ref{prop:lower}, the fields $u_n$ in~\eqref{pre:pair}
take values in $V_\A$ a.e. Indeed, the fixed load cancels in the difference,
so $\A(u_n^0-u_m^0)=0$ in $\R^d$. Periodizing this difference on a cube
containing $\Ob$ in its interior gives an $\A$-free periodic field.
By the Fourier argument of \AuthorName{Arroyo-Rabasa}, \AuthorName{De Philippis}
\& \AuthorName{Rindler}~\cite[\S~2.5]{ArroyoRabasaDePhilippisRindler20},
the projection of this field onto $V_\A^\perp$ is constant. The difference vanishes near
the faces of the cube, so $Qu_n=Qu_m$ a.e. Since $u_n\to0$ in measure,
this common projection is zero.
As in the proof of \Cor~\ref{cor:wave-span}, the restriction of $\A$ to $V_\A$
has constant rank and the same wave cone. Hence for the lower bound we may
work in $V_\A$, where the cone spans, even when~\eqref{eq:spanning} fails in $\X$.
\end{spanremark}

\subsection{Concentration under a fixed load}\label{ssec:concentration}
The first ingredient is a statement about volume concentrations. A fixed load can be removed by
subtracting a single filling. This changes the oscillation measure but leaves the concentration
angles unchanged. We will apply the result to the pair in~\eqref{pre:pair}.

\begin{lemma}[Concentrations under a fixed right-hand side]\label{bir:concentration-mass}
Let $\A$ be a homogeneous first-order operator satisfying
\textup{(CR)}, and let $G=\A g_0^0$ in $\R^d$ for some
$g_0\in L^1(\Omega;\X)$. Let $(u_n)$ be a bounded sequence in
$L^1(\Omega;\X)$ with $\A u_n^0=G$ in $\R^d$.
\begin{enumerate}[label=\textup{(\alph*)}]
\item If $(u_n)$ generates a Young measure
$(\nu_x,\lambda,\nu_x^\infty)$, then, for $\lambda$-a.e.\ $x\in\Ob$,
the measure $\nu_x^\infty$ is a superposition of probability measures
on $\sphere$ whose barycenters lie in $\lam$. More precisely,
\[
 \nu_x^\infty=\int_{\WaveLaws}\kappa\,d\pi_x(\kappa),
 \qquad
 \WaveLaws=\Big\{\kappa\in\Prob(\sphere):
 \bar\kappa\coloneqq\int_{\sphere}z\,d\kappa(z)\in\lam\Big\},
\]
for some probability measure $\pi_x$ on $\WaveLaws$.
\item If $u_n\to0$ in measure and $u_n\Ld\toweakstar\tau$ on $\Ob$,
then, for every convex, lower semicontinuous and positively
one-homogeneous $H:\X\to[0,+\infty]$, with envelope
$\overline{H}=(H+\delta_{\lam})^{**}$,
\[
 \liminf_{n\to\infty}\int_\Omega H(u_n)\,dx
 \ge\int_{\Ob}\overline{H}(\tau)
 \coloneqq\int_{\Ob}\overline{H}\Big(\frac{d\tau}{d|\tau|}\Big)\,d|\tau| .
\]
\end{enumerate}
\end{lemma}

\begin{proof}
\emph{Step 1. Subtracting a fixed filling.} Fix an open ball $D\supset\Ob$. The fields
$v_n=u_n^0-g_0^0$ are bounded in $L^1(D;\X)$ and $\A$-free in $D$.
Subtracting $g_0^0$ changes only the oscillation part. Indeed, $(v_n)$ generates $(\tilde\nu_x,\lambda,\nu_x^\infty)$ on $D$, where
$\tilde\nu_x$ is the translate of $\nu_x$ by $-g_0^0(x)$ and
$\nu_x=\delta_0$ outside $\Omega$. This is immediate when $g_0$ is
piecewise constant on a grid with $\lambda$-null faces, and it
follows in general by approximation in $L^1$, since
$|g(u_n-g_0)-g(u_n-g_0')|\le\operatorname{Lip}(g)|g_0-g_0'|$ for Lipschitz
integrands $g$.
For a general admissible $g$, strong recession gives a continuous extension of
$y\mapsto(1-|y|)g(y/(1-|y|))$ to the closed unit ball, with boundary values $g^\infty$.
Approximate this extension uniformly within $\varepsilon$ by a Lipschitz function $h$.
Then $z\mapsto(1+|z|)h(z/(1+|z|))$ is Lipschitz and differs from $g(z)$ by at most
$\varepsilon(1+|z|)$. The uniform $L^1$ bound therefore gives the assertion by letting
$\varepsilon\downarrow0$.
In particular, $(\tilde\nu_x,\lambda,\nu_x^\infty)$
is $\A$-free.

\emph{Step 2. Localizing the concentration angles.} The localization in the proof of
\cite[\Thm~A]{ArroyoRabasaAussedat26} gives
$\nu_{x_0}^\infty\in C_{\A}$ for $\lambda$-a.e.\ $x_0$, where
$C_{\A}$ denotes the class of concentration angles in that paper.
The converse construction in \cite[\Prop~2.17]{ArroyoRabasaAussedat26}
then realizes $(\delta_0,\Ld\restr Q,\nu_{x_0}^\infty)$ on the
unit cube $Q$ as an $\A$-free Young measure.

\emph{Step 3. Superposition on the wave cone.} Fix such an $x_0$. By~\cite[\Thm~1.3]{ArroyoRabasa20}
and a diagonal argument, we may replace the generating measures by $\A$-free $L^1$ fields. Mollifying on a slightly
smaller concentric cube and dilating back to $Q$, with an $L^1$ error less than $1/j$ in the $j$-th field,
gives smooth $\A$-free generators $(w_j)$.
Testing with $g(z)=\min\{1,|z|\}$ gives $\int_Q g(w_j)\,dx\to0$, since the oscillation
measure is $\delta_0$ and $g^\infty=0$. Thus $w_j\to0$ in measure.
By~\eqref{eq:concentration-limits}, $|w_j|\Ld\restr Q\ws\Ld\restr Q$ on $\overline Q$,
so $\|w_j\|_{L^1(Q)}\to1$ and no mass concentrates on $\partial Q$.
Testing with $g(z)=|z|\varphi(z/|z|)$, $\varphi\in C(\sphere)$, gives
$(w_j/|w_j|)_\#(|w_j|\Ld\restr Q)\toweakstar\nu_{x_0}^\infty$ on
$\sphere$. Thus, after normalization in $L^1$, the sequence $(w_j)$
is admissible in \cite[\Def~1.3]{GennaioliRindler26} with limit
measure $\nu_{x_0}^\infty$, and
\cite[\Thm~1.6]{GennaioliRindler26} gives \textup{(a)}.
Here we only need the barycenters $\bar\kappa$ to lie in $\lam$.
This part of the superposition theorem requires no spanning assumption.

\emph{Step 4. The lower bound.} Pass to a subsequence realizing the lower limit and generating
$(\delta_0,\lambda,\nu_x^\infty)$ as in \S~\ref{ssec:GYM}. By~\eqref{eq:concentration-limits}, $\tau=b\lambda$,
where $b(x)$ is the barycenter of $\nu_x^\infty$. On the sphere, $H$ is the increasing limit of nonnegative continuous
functions. Their positively one-homogeneous extensions are admissible integrands. Testing with
these extensions and using monotone convergence gives
\begin{equation}\label{lower:vol}
 \liminf_n\int_\Omega H(u_n)\,dx\ge\int_{\Ob}\la\nu_x^\infty,H\ra\,d\lambda(x).
\end{equation}
By \textup{(a)}, Jensen's inequality for $H$ and for
$\overline{H}$, and the inequality $\overline{H}\le H$ on
$\lam$, we have
\[
 \la\nu_x^\infty,H\ra
 =\int\la\kappa,H\ra\,d\pi_x(\kappa)
 \ge\int H(\bar\kappa)\,d\pi_x(\kappa)
 \ge\int\overline{H}(\bar\kappa)\,d\pi_x(\kappa)
 \ge\overline{H}(b(x))
\]
for $\lambda$-a.e.\ $x$. Integrating and using~\eqref{lower:vol} proves
\textup{(b)}.
\end{proof}

For $H=\cost{\cdot}$, part \textup{(b)} gives $\overline H=\gauge$.
Thus the gauge mass of the limit is bounded by the lower limit of the cost masses of the concentrating fields.

\subsection{The joint and material lower bounds}\label{ssec:joint-lower}
The equation constrains the first component of~\eqref{pre:pair}. On $\X\times\R$ put
\begin{equation}\label{lower:operator}
 \widetilde\A(u,m)=\A u,\qquad \Lambda_{\widetilde\A}=\lam\times\R.
\end{equation}
Indeed, the symbol of $\widetilde\A$ is obtained by adding a zero column to that of $\A$. In particular its rank is unchanged.

\begin{proof}[Proof of the compactness and lower bound lemma (\Lem~\ref{prop:lower})]\phantomsection\label{proof:lower}
We may assume $W\ge0$. Indeed, subtracting $\min W$ shifts both sides of~\eqref{eq:liminf}
by the same constant since the material measures are probabilities. By convexity the quotients
$(W(ta)-W(0))/t$ increase with $t>0$ for each $|a|=1$. They tend to infinity uniformly in $a$ by continuity and
compactness of the sphere. Hence $|a|\le C+W(a)$ on $\X$, and~\eqref{pre:pair} and the energy bound imply
\[
 \sup_n|T_n|(\Ob)=\sup_n\int_\Omega|\sigma_n|\,d\mu_n<\infty.
\]
This proves weak-$*$ precompactness. Fix a subsequence converging to $(\mu,T)$ and pass to a further
subsequence realizing the lower limit of its energies. Testing the global equation against smooth fields gives $\A T^0=G$.

By~\eqref{pre:pair}, the pairs $(u_n,m_n)$ converge to zero in measure and $(u_n,m_n)\Ld\ws(T,\mu)$.
Since $\widetilde\A(u_n,m_n)^0=G=\widetilde\A(u_1,0)^0$, the single $L^1$ field
$(u_1,0)$ supplies the fixed filling. This step requires no regularity of $G$ beyond
the given distributional equations. Applying the concentration lemma
(\Lem~\ref{bir:concentration-mass}\textup{(b)}) with $H=P_W$ and using~\eqref{pre:material} gives
\begin{equation}\label{lower:relaxed}
 \int_{\Ob}\overline{P_W}(T,\mu)\le\liminf_n\int_\Omega W(\sigma_n)\,d\mu_n,
 \qquad \overline{P_W}=(P_W+\delta_{\lam\times\R})^{**}.
\end{equation}
The integral on the left is understood as in~\eqref{pre:measure}.

Define $P_{\WA}$ by the piecewise formula in~\eqref{pre:perspective}, allowing $\WA$ to take the value $+\infty$. We claim that
\begin{equation}\label{lower:identity}
 \overline{P_W}=P_{\WA}.
\end{equation}
A linear form $(a,s)\mapsto z\cdot a+rs$ lies below $P_W$ on $\lam\times\R$ if and only if
$z\cdot b+r\le W(b)$ for all $b\in\lam$. Indeed, for $s>0$ divide by $s$ and put $b=a/s$.
For $s\le0$ there is no further restriction by~\eqref{pre:perspective}. By~\eqref{gen:effective-density} the condition is
precisely $r\le-(\WA)^*(z)$. The biconjugate in~\eqref{lower:relaxed} is the supremum of these linear minorants,
since the function being relaxed is positively one-homogeneous. For $s>0$ this gives
\[
 \overline{P_W}(a,s)=\sup_{z\in\X}\{z\cdot a-s(\WA)^*(z)\}=s\WA(a/s).
\]
For $s=0$ the supremum is $\sup_z z\cdot a$, since $(\WA)^*(z)\le W^*(z)<\infty$ by superlinearity.
For $s<0$ let $r\to-\infty$. This proves~\eqref{lower:identity} even when the wave cone does not span $\X$.

Since $W\le\WA$, we have $P_W\le P_{\WA}$. Thus~\eqref{lower:relaxed}--\eqref{lower:identity} and~\eqref{pre:ac}
imply $T\ll\mu$. Writing $T=\sigma\mu$ and taking $\gamma=\mu$ in~\eqref{pre:measure}, we obtain
\[
 \int_{\Ob}\overline{P_W}(T,\mu)=\int_{\Ob}P_{\WA}(\sigma,1)\,d\mu=\int_{\Ob}\WA(\sigma)\,d\mu.
\]
This proves~\eqref{eq:liminf}.
\end{proof}

For the material problem, minimize the two joint energies~\eqref{eq:joint-energies}
and~\eqref{eq:joint-gamma-intro} over the field measure at fixed $\mu$, subject to the same global load.
\begin{equation}\label{gen:compliances}
 \Compliance_{\eta,\A}(\mu)=\inf_T\Joint_{\eta,\A}(\mu,T),
 \qquad
 \Compliance_{0,\A}(\mu)=\inf_T\Joint_{0,\A}(\mu,T).
\end{equation}
For the version with measurable carriers we replace $\omega\in\OO_\eta$ in~\eqref{eq:joint-energies} by any measurable $E\subset\Omega$ of volume $\eta$, with $\mu_E$ as in~\eqref{eq:indentify}.

\begin{corollary}[Lower bound for the material compliance]
\label{bir:liminf-p}
For every finite convex superlinear density,
$\mu_n\toweakstar\mu$ and $\eta_n\downarrow0$ imply
\[
 \Compliance_{0,\A}(\mu)
 \le\liminf_n\Compliance_{\eta_n,\A}(\mu_n).
\]
The same lower bound holds for measurable carriers.
\end{corollary}

\begin{proof}
Along a subsequence realizing a finite lower limit, take fields within
$1/n$ of the infima. By the compactness and lower bound lemma (\Lem~\ref{prop:lower}), a subsequence
of the field measures converges to $T=\sigma\mu$ with $\A T^0=G$
and $\sigma\in L^1(\mu;\X)$. Now use~\eqref{eq:liminf} and take
the infimum over admissible fields.
\end{proof}

\paragraph{Power costs.} To identify the lower bound in this case, recall that for $1<p<\infty$ the dual exponent is $p'=p/(p-1)$.
Then, given any norm $q$,
\begin{equation}\label{pre:norm-conjugates}
 q^*=\delta_{\{q^\circ\le1\}},\qquad
 \left(\frac1p q^p\right)^*=\frac1{p'}(q^\circ)^{p'}.
\end{equation}
The second identity follows by maximizing
$tq^\circ(z)-t^p/p$ over $t\ge0$.
Under~\eqref{eq:spanning}, for $W(a)=\cost{a}^p/p$,
the same calculation along the rays of $\lam$ gives,
by~\eqref{gen:effective-density} and~\eqref{eq:rhostar},
\[
 (\WA)^*(z)=\frac1{p'}\gaugedual(z)^{p'}.
\]
Hence $\WA=\gauge^p/p$ by~\eqref{pre:norm-conjugates}.

\section{Proof of the upper bound}\label{sec:compliance}
In the filling problem we were free to distribute the material. In \Thm~\ref{thm:general-gamma-intro}
we must recover a prescribed material distribution $\mu$ together with $T=\sigma\mu$.
If a cube is to contain material of mass $m>0$ and carry a field of integral $B$,
the mean stress per unit material must be $B/m$. This is the argument of the mixture
formula~\eqref{eq:mixture-general}.

Smoothing the pair and averaging over cubes may change the load. For a small $\kappa>0$,
we therefore allocate only $(1-\kappa)m$ units of material to the cell construction and
prescribe the field integral $(1-\kappa)B$. Reducing both quantities by the same factor
leaves the mean stress $B/m$ unchanged. We can use the same optimal mixture of stresses
even when $W$ is nonhomogeneous. The choice of $\kappa$ in Step~\ref{rec:step-1.c}
leaves enough material to restore the load at vanishing cost.

We collect the hypotheses for recovery in \S~\ref{ssec:compliance-setting} and regularize
the pair in \S~\ref{ssec:recovery-smoothing}. In \S~\ref{ssec:joint-proof} we use the cell lemma
(\Lem~\ref{lem:recovery-cell}) to construct the field on each cube and assemble the cubes into
a single admissible design. We discuss open carriers in \S~\ref{ssec:open} and return to
elasticity in \S~\ref{ssec:elastic-compliance}.

\subsection{Hypotheses for recovery}\label{ssec:compliance-setting}
For recovery in \Thm~\ref{thm:general-gamma-intro} we assume \eqref{eq:standing} and \eqref{eq:spanning} for the first-order operator $\A$ on a bounded connected Lipschitz domain $\Omega$.
Let $W:\X\to\R$ be convex and superlinear with $W(a)\le C(1+|a|^p)$, $1<p<\infty$. Then $\WA$ is superlinear since $\WA\ge W$, and it satisfies the same upper growth bound with a possibly different constant.
Indeed, choose a basis $b_1,\ldots,b_D$ in $\lam$. For $s=\sum_i t_i b_i$, the equal-weight mixture of $D t_i b_i$ gives the desired estimate.

For recovery we assume that $G$ admits a global $L^p$ filling,
\begin{equation}\label{gen:load-p}
G\in\D'(\R^d;\Y),\qquad
 \A g^0=G\text{ in }\R^d
 \quad\text{for some }g\in L^p(\Omega;\X).
\end{equation}
Then $\spt G\subset\Ob$ and $|\la G,v\ra|\le\|g\|_p\|\A^*v\|_{p'}$ for every test field $v$,
so $G\in W^{-1,p}(\R^d;\Y)$.
The additional assumption $|\spt G|=0$ enters only in Step~\ref{rec:step-3.a}.

In \Thm~\ref{thm:general-gamma-intro}\textup{(ii)}, finite
dimensionality of $\ker\A^*$ is equivalent to complex ellipticity
of $\A^*$~\cite[\Thm~2.6]{BreitDieningGmeineder20}, hence also to
surjectivity of $\Asymb(\zeta)$ for every nonzero complex $\zeta$.
The complex surjectivity criterion (\Prop~\ref{cr:prop-surjectivity}) and the spanning
corollary (\Cor~\ref{cor:control-spanning}) then give controllability,
\eqref{eq:standing} and~\eqref{eq:spanning}.

\begin{remark}[Loads admitting an $L^p$ filling]\label{gen:surface-load}
Under case \textup{(ii)}, $K=\ker\A^*$ on $\Omega$ is the
restriction of a finite-dimensional space of polynomial fields
\cite{Smith70,BreitDieningGmeineder20}.
For a distribution $G$ supported in $\Ob$, condition~\eqref{gen:load-p} is equivalent to
\begin{equation}\label{eq:volume-criterion}
 G\in W^{-1,p}(\R^d;\Y),\qquad
 \la G,z\ra=0\quad\text{for all }z\in K.
\end{equation}
For the symmetric divergence at $p=2$, see~\cite[\Prop~2.5]{BabadjianIurlanoRindler23}
and~\cite[\Prop~2.5]{AndreakisIurlanoRindler26}.
Testing~\eqref{gen:load-p} with $\chi z$, where $z\in K$
and $\chi\in C_c^\infty(\R^d)$ equals one near $\Ob$,
gives $\la G,z\ra=0$.

Conversely, let $E$ be a bounded extension from $W^{1,p'}(\Omega;\Y)$ to
$W^{1,p'}(\R^d;\Y)$. Then $\ell(v)=\la G,Ev\ra$ is independent of the extension.
Indeed, a global Sobolev field vanishing in $\Omega$ has zero exterior trace.
After cutting off at infinity, the zero-trace theorem on the Lipschitz exterior
gives approximation in $W^{1,p'}(\R^d)$ by test fields supported off $\Ob$, which $G$ annihilates.
For $z\in K$ we may use the cutoff extension above, so $\ell(z)=0$ by~\eqref{eq:volume-criterion}.
Korn--Poincar\'e~\cite[\Thms~1.3 and~3.7]{DieningGmeineder25} yields
\[
 |\ell(v)|\le C\|G\|_{W^{-1,p}(\R^d)}
       \inf_{z\in K}\|v-z\|_{W^{1,p'}(\Omega)}
 \le C'\|G\|_{W^{-1,p}(\R^d)}\|\A^*v\|_{L^{p'}(\Omega)}.
\]
By Hahn--Banach the bounded functional $\A^*v\mapsto\ell(v)$ extends to $L^{p'}(\Omega;\X)$.
Its representative $g\in L^p(\Omega;\X)$ satisfies~\eqref{gen:load-p} by testing on restrictions
of ambient test fields. In elasticity $\A^*v=e(v)$, so the duality is on symmetric matrices.
Balance ensures that $\ell$ vanishes on all rigid motions, the kernel of $e$.

For $G\in\Meas(\partial\Omega;\Y)$, condition~\eqref{gen:load-p} is equivalent to
\begin{equation}\label{eq:boundary-trace-criterion}
 G\in W^{-1/p,p}(\partial\Omega;\Y),\qquad
 \la G,\TrOp z\ra=0\quad\text{for all }z\in K.
\end{equation}
Indeed, $\ell$ then vanishes on $C_c^\infty(\Omega;\Y)$, hence on
$W^{1,p'}_0(\Omega;\Y)$. This is the kernel of the bounded surjection
$\TrOp:W^{1,p'}(\Omega;\Y)\to W^{1/p,p'}(\partial\Omega;\Y)$~\cite{Gagliardo57}.
Thus $\ell$ induces a bounded functional on the trace space, identified with $G$ by testing
smooth fields. Conversely, composing the boundary functional with the trace gives the ambient
$W^{-1,p}$ bound. The balance conditions agree since $\ell(z)=\la G,\TrOp z\ra$.
\end{remark}

\begin{proposition}[Local layers in a recovering design]\label{prop:design-layers}
Under the hypotheses of \Thm~\ref{thm:general-gamma-intro}, fix an admissible pair \((\mu,T)\) of finite energy. Its recovery designs may be chosen with measurable sets \(D_\eta\subset\Omega\) such that
\[
 |D_\eta|=o(\eta),\qquad \int_{D_\eta}|\sigma_\eta|^p\,d\mu_{\omega_\eta}\longrightarrow0 .
\]
Outside $D_\eta$, each nonzero material stress in $Q_i$ is a single layer value
from a wave-cone mixture with the prescribed mean $s_i$ of~\eqref{rec:stress}.
The excess of the mixture cost over $\WA(s_i)$ tends to zero uniformly over the cubes.
\end{proposition}

We prove this assertion in Steps~\ref{rec:step-4.c} and~\ref{rec:step-4.d} of \S~\ref{ssec:joint-proof}.
It describes the material stresses $\sigma_\eta$. The constant gauge amplitude in the sharp
filling result (\Prop~\ref{prop:filling-layers}) concerns the fields used to restore the equation.

\subsection{Regularizing the pair while preserving the constraint}\label{ssec:recovery-smoothing}
We isolate the approximation required by the recovery construction.
For $\tau=\sigma\mu$ with finite limiting energy, we seek
$a_j\in C_c^\infty(\Omega)$, $a_j\ge0$,
$g_j\in C_c^\infty(\Omega;\X)$, and
$r_j\in L^p(\Omega;\X)$ such that
\begin{gather}\label{bir:smoothing}
 \int_\Omega a_j\,dx=1,\qquad
 a_j\Ld\toweakstar\mu,\qquad
 g_j\Ld\toweakstar\tau,\\
 \A(g_j+r_j)^0=G,\qquad
 M_j:=\int_\Omega\gauge(r_j)\,dx\longrightarrow0,
 \label{bir:smoothing-load}\\
 \int_\Omega P_{\WA}(g_j,a_j)\,dx\le\int_{\Ob}\WA(\sigma)\,d\mu .
 \label{bir:smoothing-energy}
\end{gather}
We use the perspective $P_{\WA}$ from \eqref{pre:perspective}. In
particular, $g_j=0$ almost everywhere on $\{a_j=0\}$.

\begin{lemma}[Inward averaging on a convex container]\label{gen:convex-smoothing}
Assume (CR) and (SP). If $\Omega$ is bounded, open and convex,
every finite-energy pair with \eqref{gen:load-p} admits
\eqref{bir:smoothing}--\eqref{bir:smoothing-energy}.
Controllability is not used in this approximation.
\end{lemma}

\begin{proof}

Fix $x_0\in\Omega$ and put $S_t(x)=x_0+(1-t)(x-x_0)$, $0<t<1$.
By convexity $S_t(\Ob)\Subset\Omega$. Let
$T_t\gamma=(S_t)_\#\gamma*\zeta_{\varepsilon(t)}$, where
$\zeta_\varepsilon$ is a standard mollifier and
$\varepsilon(t)<\dist(S_t(\Ob),\partial\Omega)$ tends to zero.
The averages have compact support in $\Omega$ and converge weakly-$*$ to the
original measures. Averaging preserves total integrals, hence the mass of $\mu$,
and does not increase the norm mass of $\tau$. Thus $a_t=T_t\mu$ and
$g_t=T_t\tau$ satisfy~\eqref{bir:smoothing}, and Jensen's inequality
for the perspective gives~\eqref{bir:smoothing-energy}.

Dilation and convolution preserve the homogeneous equation
$\A(\tau^0-g^0\Ld)=0$ in $\R^d$. Consequently
\[
 r_t=g-T_t(g^0\Ld)\big|_\Omega
 \quad\text{satisfies}\quad \A(g_t+r_t)^0=G .
\]
Strong continuity on $L^p$ gives $r_t\to0$ in $L^p$ and hence
in gauge mass. Take any sequence $t_j\downarrow0$.
\end{proof}

For a general Lipschitz domain, a single inward dilation need
not exist. Local inward translations introduce a defect in the equation.
Complex ellipticity of the adjoint provides the following
correction principle on the fixed domain.

\begin{lemma}[Small-mass correction on a Lipschitz domain]
\label{bir:small-correction}
Suppose $\A^*$ is complex-elliptic.
For every $h\in\Meas(\Ob;\Y)$ admitting a global $L^p$ filling
and every $\max\{d,p'\}<s<\infty$,
\[
 \F^{\mathrm{glob}}_p(h)\coloneqq
 \inf_{\substack{r\in L^p(\Omega;\X)\\\A r^0=h\text{ in }\R^d}}
 \int_\Omega\gauge(r)\,dx
 \le C_{\Omega,s}\|h\|_{(W^{1,s}(\Omega;\Y))^*}.
\]
In particular, if $h_j\in\Meas(\Ob;\Y)$ converge weakly-$*$ to zero and each
has an $L^p$ filling $g_j$ with $\A g_j^0=h_j$, then there
are fillings $r_j\in L^p(\Omega;\X)$ of $h_j$ such that
$\int_\Omega\gauge(r_j)\,dx\to0$.
\end{lemma}

\begin{proof}
Here $\gauge$ is a norm on $\X$ by the complex surjectivity criterion
(\Prop~\ref{cr:prop-surjectivity}) and the spanning corollary (\Cor~\ref{cor:control-spanning}).
Set $K_p=\{q\in L^p(\Omega;\X):\A q^0=0\}$.
For a filling $g$ of $h$, the admissible set is the closed
affine space $g+K_p$. The functional $J(r)=\int\gauge(r)$ is
convex and continuous on $L^p$, and its conjugate on $L^{p'}$
is the indicator of
$D=\{Z:\gaugedual(Z)\le1\text{ a.e.}\}$.
Fenchel--Rockafellar duality~\cite{Rockafellar66} on the affine space $g+K_p$ therefore gives
\begin{equation}\label{bir:dual-affine}
 \F^{\mathrm{glob}}_p(h)=\sup_{Z\in K_p^\perp}\{\la Z,g\ra-J^*(Z)\}
       =\sup_{Z\in D\cap K_p^\perp}\int_\Omega g\cdot Z\,dx.
\end{equation}
The restrictions of ambient smooth fields are dense in
$W^{1,p'}(\Omega;\Y)$. Consequently $K_p$ annihilates the
range of $\A^*:W^{1,p'}(\Omega;\Y)\to L^{p'}(\Omega;\X)$.
This range is closed by the Korn--Poincar\'e inequality modulo
$K=\ker\A^*$, so the annihilator theorem identifies $K_p^\perp$
with that range. Thus
\begin{equation}\label{bir:dual-correction}
 \F^{\mathrm{glob}}_p(h)=\sup_{\substack{v\in W^{1,p'}(\Omega;\Y)\\
                         \gaugedual(\A^*v)\le1}}
                   \int_\Omega g\cdot\A^*v\,dx.
\end{equation}

Let $v$ be admissible in~\eqref{bir:dual-correction}. By equivalence of norms,
the constraint $\gaugedual(\A^*v)\le1$ implies $\|\A^*v\|_\infty\le C_\gauge$.
Since $\Omega$ is a bounded connected Lipschitz domain, it is a John domain.
Let $\Pi$ be the projection onto the finite-dimensional polynomial space $K$
associated with a fixed central ball of $\Omega$, as in~\cite[\Prop~3.8]{DieningGmeineder25}.
By complex ellipticity of $\A^*$, the Riesz-potential estimate of that proposition gives,
for a.e.\ $x\in\Omega$,
\[
 |(v-\Pi v)(x)|\le C\int_\Omega\frac{|\A^*v(y)|}{|x-y|^{d-1}}\,dy
 \le C\operatorname{diam}(\Omega)\|\A^*v\|_\infty,
\]
where the last inequality follows by integration in polar coordinates about $x$.
Thus both $v-\Pi v$ and $\A^*(v-\Pi v)=\A^*v$ belong to $L^\infty$.
In particular, $v-\Pi v\in W^{\A^*,s}(\Omega;\Y)$ for every $1<s<\infty$.
We apply the Korn inequality~\cite[\Thm~6.10, (6.26)]{DieningGmeineder25}
to $v-\Pi v$ in this graph space, with differential order one, exponent $s$ and weight one.
This gives
$v-\Pi v\in W^{1,s}(\Omega;\Y)$ and
\[
 \|v-\Pi v\|_{W^{1,s}(\Omega)}
 \le C_s\bigl(\|v-\Pi v\|_{L^s(\Omega)}+\|\A^*v\|_{L^s(\Omega)}\bigr)
 \le C_s\|\A^*v\|_\infty\le C_s.
\]

Fix $\max\{d,p'\}<s<\infty$. By extension and smooth approximation
in $W^{1,s}$, we can approximate $v-\Pi v$ by test fields
both uniformly on $\Ob$ and in $W^{1,p'}(\Omega;\Y)$.
Since $\A^*\Pi v=0$, the global equation $\A g^0=h$ gives
\[
 \int_\Omega g\cdot\A^*v\,dx=\int_{\Ob}(v-\Pi v)\cdot dh.
\]
The bound on $v-\Pi v$ and~\eqref{bir:dual-correction} yield the
asserted estimate. By Morrey's theorem the embedding
$W^{1,s}(\Omega;\Y)\hookrightarrow C(\Ob;\Y)$ is compact.
Hence weak-$*$ convergence of $h_j$ to zero as measures implies
$\|h_j\|_{(W^{1,s}(\Omega;\Y))^*}\to0$ and thus $\F^{\mathrm{glob}}_p(h_j)\to0$.
Choose an $L^p$ filling within $1/j$ of each infimum.
\end{proof}

\begin{lemma}[Inward averaging and correction of the constraint]
\label{bir:pair-smoothing}
If $\A^*$ is complex-elliptic, every finite-energy pair satisfying
\eqref{gen:load-p} on a bounded connected Lipschitz domain admits
\eqref{bir:smoothing}--\eqref{bir:smoothing-energy}.
\end{lemma}

\begin{proof}
Choose a finite nonnegative smooth partition of unity
$(\varphi_i)$ near $\Ob$, subordinate to interior sets and
Lipschitz boundary charts. In each boundary chart, translation
by $t b_i$ moves $\Ob\cap\spt\varphi_i$ into $\Omega$ with
a margin $c_i t$; for interior sets use $b_i=0$.
With $S_{i,t}(x)=x+t b_i$ and a sufficiently small fixed $c>0$,
define the smooth density
\[
 T_t\gamma=\sum_i[(S_{i,t})_\#(\varphi_i\gamma)]*\zeta_{ct}.
\]
This operator has a nonnegative kernel $k_t(x,y)$ satisfying
$\int_\Omega k_t(x,y)\,dx=1$ for $y\in\Ob$.
Its output is compactly supported in $\Omega$ and
$T_t\gamma\Ld\toweakstar\gamma$.
Set $a_t=T_t\mu$, $g_t=T_t\tau$. Jensen's inequality for
the perspective gives \eqref{bir:smoothing-energy}. The residual $G-\A g_t^0$ need not be a measure.
Let $g$ be as in~\eqref{gen:load-p} and set
\[
 \tau_{\mathrm{free}}\coloneqq\tau^0-g^0\Ld.
\]
Since $\A\tau_{\mathrm{free}}=0$, the product rule gives
\[
 \nu_i\coloneqq\A(\varphi_i\tau_{\mathrm{free}})
 =\Asymb(\nabla\varphi_i)\tau_{\mathrm{free}}.
\]
In particular, each $\nu_i$ is a finite measure and
$\sum_i\nu_i=0$ by the partition of unity.
Commuting $\A$ with translations and convolution gives
\[
 H_t\coloneqq\A\bigl(T_t(g\Ld)-g_t\bigr)^0
 =-\sum_i\bigl[\big((S_{i,t})_\#\nu_i\big)*\zeta_{ct}\bigr]\Ld .
\]
Consequently $|H_t|(\Ob)\le\sum_i|\nu_i|(\Ob)$, and $H_t\ws0$ on $\Ob$
because each translated and mollified measure converges weakly-$*$ to $\nu_i$.
The field $T_t(g\Ld)-g_t$ is a smooth filling of $H_t$.
Along $t_j\downarrow0$, the small-mass correction lemma
(\Lem~\ref{bir:small-correction}) gives
$\tilde r_j\in L^p(\Omega;\X)$ with
$\A\tilde r_j^0=H_{t_j}$ and
$\int_\Omega\gauge(\tilde r_j)\,dx\to0$.
Set
\[
 r_j=g-T_{t_j}(g\Ld)+\tilde r_j.
\]
Then
\[
 \A(g_{t_j}+r_j)^0
 =G-H_{t_j}+\A\tilde r_j^0=G.
\]
By strong continuity of translations and mollification on each
$\varphi_i g^0$, we have $T_t(g\Ld)\to g$ in $L^p(\Omega;\X)$,
hence in gauge mass. This proves~\eqref{bir:smoothing-load}.
\end{proof}

\subsection{Recovery of the material and the field}\label{ssec:joint-proof}
To prove \Thm~\ref{thm:general-gamma-intro} and the local layer statement (\Prop~\ref{prop:design-layers}), we first construct the cell field $w_\eta$, then correct its load and regularize its support.
We compare the final field directly with $w_\eta$, for which we control $\|\eta w_\eta\|_\infty$.

\emph{Normalization of the cost.}
Choose $\zeta_0\in\partial W(0)$ and put $L(s)=W(0)+\zeta_0\cdot s$.
Every mixture with mean $s\in\X$ integrates $L$ to $L(s)$. Hence subtracting $L$ from $W$
subtracts $L$ from $\WA$ and the functional
\begin{equation}\label{rec:affine}
 (\mu,T)\longmapsto W(0)\mu(\Ob)+\zeta_0\cdot T(\Ob)
\end{equation}
from both joint energies~\eqref{eq:joint-energies} and~\eqref{eq:joint-gamma-intro} on their effective domains.
This functional is weak-$*$ continuous. Until Step~\ref{rec:step-4.d} we work with the normalized costs,
so we may assume that $0=W(0)=\WA(0)$ and $0\le W\le\WA$.

We use the upper $p$-growth assumption to estimate the cost of the corrections.
For $|a|\le R$ and every $b\in\X$,
\begin{equation}\label{gen:density-stability}
 |\WA(a+b)-\WA(a)|\le C_R\bigl(|b|+|b|^p\bigr).
\end{equation}
For $|b|\le1$ this follows from the Lipschitz bound on the ball of radius $R+1$.
For $|b|>1$, the growth estimate in \S~\ref{ssec:compliance-setting} bounds the left-hand side by
$C(1+|a+b|^p+|a|^p)\le C_R|b|^p$.

\begin{proof}\phantomsection\label{proof:F}
Fix a pair $(\mu,T)$ of finite limiting energy. By~\eqref{eq:joint-gamma-intro},
\[
 T=\sigma\mu,\qquad \A T^0=G,\qquad E\coloneqq\int_{\Ob}\WA(\sigma)\,d\mu<\infty.
\]
We first assume $K\coloneqq\|\sigma\|_{L^\infty(\mu)}<\infty$, so that the cell lemma
(\Lem~\ref{lem:recovery-cell}) applies uniformly over the cubes.
Step~\ref{rec:step-4.d} removes this assumption while keeping $T$ fixed.
The constants $C_K$ may vary from line to line and depend only on $K$ and the fixed data.
As in \S~\ref{sec:prelim}, we use $C_\gauge^{-1}|b|\le\gauge(b)\le C_\gauge|b|$.

\proofstep{1}{Construction on the cubes}
Our first task is to match the total material and the field integral on each cube up to a common factor.
The resulting identities will give joint weak-$*$ convergence.

\stephead{1.a}{Regularization of the pair}Take $(a_j,g_j,r_j)$ from the inward averaging lemma for convex domains (\Lem~\ref{gen:convex-smoothing}) in case \textup{(i)}, or the averaging and correction lemma for Lipschitz domains (\Lem~\ref{bir:pair-smoothing}) in case \textup{(ii)}. With $\tau=T$, \eqref{bir:smoothing}--\eqref{bir:smoothing-energy} give joint convergence and $G=\A(g_j+r_j)^0$. Write
\begin{equation}\label{eq:E_j}
 E_j\coloneqq\int_\Omega P_{\WA}(g_j,a_j)\,dx\le E,\qquad
 M_j\coloneqq\int_\Omega\gauge(r_j)\,dx\longrightarrow0.
\end{equation}
Both constructions average $\mu$ and $T=\sigma\mu$ with the same nonnegative kernel $k_j$. Hence
\begin{equation}\label{rec:kernel}
 |g_j(x)|=\left|\int_{\Ob}k_j(x,y)\sigma(y)\,d\mu(y)\right|
 \le K\int_{\Ob}k_j(x,y)\,d\mu(y)=K a_j(x).
\end{equation}
Since~\eqref{eq:E_j} gives only a mass bound for $r_j$, we use $g_j$ alone in the cubes and defer the correction of the load.

\stephead{1.b}{The mean stress on each cube}
Fix $j$. Choose a finite grid of pairwise disjoint open cubes $Q_i\Subset\Omega$ of diameter at most $1/j$,
covering the supports of $a_j$ and $g_j$ up to a null set. Write
\begin{equation}\label{rec:averages}
 m_i=\int_{Q_i}a_j\,dx,\qquad \alpha_i=\frac{m_i}{|Q_i|},\qquad
 b_i=\fint_{Q_i}g_j\,dx,\qquad \tilde g_j=\sum_i b_i\ind_{Q_i}.
\end{equation}
Since $g_j$ is uniformly continuous, we may refine the grid so that
\begin{equation}\label{rec:grid}
 \int_\Omega\gauge(g_j-\tilde g_j)\,dx\le\frac1j.
\end{equation}
By~\eqref{bir:smoothing} and~\eqref{rec:kernel}, $\sum_i m_i=1$ and $|b_i|\le K\alpha_i$.
On each cube with $m_i=0$ both densities vanish almost everywhere. We omit these cubes and put
\begin{equation}\label{rec:stress}
 s_i=\frac{b_i}{\alpha_i},\qquad |s_i|\le K.
\end{equation}
Jensen's inequality for the perspective~\eqref{pre:perspective} gives
\begin{equation}\label{rec:jensen}
 \sum_i m_i\WA(s_i)=\sum_i |Q_i|P_{\WA}(b_i,\alpha_i)
 \le\sum_i\int_{Q_i}P_{\WA}(g_j,a_j)\,dx=E_j.
\end{equation}
We will apply the cell lemma (\Lem~\ref{lem:recovery-cell}) with mean $s_i$ on $Q_i$. We must first allow for the load error.

\stephead{1.c}{The volume reserved for corrections}
By~\eqref{bir:smoothing-load}, the load left after replacing $g_j$ by its cell averages is
$\A(r_j+g_j-\tilde g_j)^0$. By the triangle inequality, \eqref{eq:E_j} and~\eqref{rec:grid},
\begin{equation}\label{rec:kappa}
 \int_\Omega\gauge(r_j+g_j-\tilde g_j)\,dx
 \le M_j+\frac1j\eqqcolon\kappa_j\longrightarrow0.
\end{equation}
Discard finitely many indices so that $0<\kappa_j<1/2$.
We reserve a volume $\kappa_j\eta$ for correcting the load and for passing from a measurable
carrier to a regular support. In each cube we multiply both averages by $1-\kappa_j$, prescribing
\begin{equation}\label{rec:ci}
 c_i\coloneqq(1-\kappa_j)\alpha_i,\qquad c_i s_i=(1-\kappa_j)b_i.
\end{equation}
The ratio is still $s_i$, so the mixture and its cost $\WA(s_i)$ are unchanged. Step~\ref{rec:step-2.a} accounts for the additional load error.

\stephead{1.d}{Realizing the averages at the prescribed cost}
Keep $j$ fixed and suppress it in the notation. In what follows we take $0<\eta<\min\{1,|\Omega|\}$
sufficiently small, depending on $j$, for each estimate to hold. On each $Q_i$ apply the cell lemma
(\Lem~\ref{lem:recovery-cell}) with mean $s_i$ and volume fraction $\theta_i=\eta c_i$.
Denote its field and material region by $u_{\theta_i}$ and $P_{\theta_i}$. The scaling
\begin{equation}\label{rec:rescale}
 w_{\eta,i}=c_i u_{\theta_i},\qquad P_{\eta,i}=P_{\theta_i},\qquad
 |P_{\eta,i}|=\theta_i|Q_i|,\qquad \eta w_{\eta,i}=\theta_i u_{\theta_i}
\end{equation}
gives the field average $c_i s_i$ in~\eqref{rec:ci}. Define
\begin{equation}\label{rec:fields}
 w_\eta=\sum_i w_{\eta,i}^0\big|_\Omega,\qquad P_\eta=\bigcup_i P_{\eta,i},\qquad
 \tilde\mu_\eta=\eta^{-1}\ind_{P_\eta}\Ld.
\end{equation}
Here each field is extended by zero off its cube. By the mean identity~\eqref{gen:cell-load} and~\eqref{rec:rescale},
\begin{equation}\label{bir:cell-average}
 \tilde\mu_\eta(Q_i)=c_i|Q_i|=(1-\kappa_j)m_i,\qquad
 \fint_{Q_i}w_\eta\,dx=c_i s_i=(1-\kappa_j)b_i.
\end{equation}
In particular, since $\sum_i m_i=1$,
\begin{equation}\label{rec:volume}
 |P_\eta|=\sum_i\theta_i|Q_i|=(1-\kappa_j)\eta.
\end{equation}
By~\eqref{rec:rescale} and~\eqref{bir:cell-average},
\[
 \frac1\eta\int_{P_{\eta,i}}\WA(\eta w_\eta)\,dx
 =(1-\kappa_j)m_i\fint_{P_{\eta,i}}\WA(\theta_i u_{\theta_i})\,dx.
\]
By~\eqref{rec:stress} and~\eqref{cell:uniform}, the last average differs from $\WA(s_i)$ by at most $C_K\theta_i$. On this finite grid take $\eta$ so small that $C_K\max_i\theta_i\le1/j$. Since $\WA(0)=0$,
\begin{equation}\label{bir:local-energy}
 \begin{aligned}
 \frac1\eta\int_\Omega\WA(\eta w_\eta)\,dx
 &\stackrel{\eqref{cell:uniform}}\le (1-\kappa_j)\sum_i m_i\bigl(\WA(s_i)+1/j\bigr)\\
 &\stackrel{\eqref{rec:jensen}}\le (1-\kappa_j)(E_j+1/j)
 \stackrel{\eqref{eq:E_j}}\le (1-\kappa_j)(E+1/j).
 \end{aligned}
\end{equation}
The uniform bound in~\eqref{cell:uniform}, the scaling in~\eqref{rec:rescale} and the volume in~\eqref{rec:volume} also give
\begin{equation}\label{rec:bound}
 \|\eta w_\eta\|_\infty\le C_K,\qquad
 \|w_\eta\|_1\le\|\eta w_\eta\|_\infty\frac{|P_\eta|}{\eta}\le C_K.
\end{equation}

\stephead{1.e}{Joint weak-$*$ convergence on the grid}Consider the measure
\[
 \lambda_{\eta,j}\coloneqq(\tilde\mu_\eta,w_\eta\Ld)-(1-\kappa_j)(a_j,g_j)\Ld.
\]
It is carried by $\bigcup_i Q_i$, and~\eqref{rec:averages} and~\eqref{bir:cell-average} give $\lambda_{\eta,j}(Q_i)=0$ for every $i$. Moreover,
\[
 |\lambda_{\eta,j}|(\Ob)\le |P_\eta|/\eta+\|w_\eta\|_1+(1-\kappa_j)(1+K)\le C_K
\]
by~\eqref{rec:kernel}, \eqref{rec:volume} and~\eqref{rec:bound}. Given $\Phi\in C(\Ob;\R\times\X)$ with modulus of continuity $\omega_\Phi$, choose $x_i\in Q_i$. Since $\operatorname{diam} Q_i\le1/j$,
\begin{equation}\label{rec:testing}
 \begin{aligned}
 \left|\int_{\Ob}\Phi\cdot d\lambda_{\eta,j}\right|
 &=\left|\sum_i\int_{Q_i}\bigl(\Phi(x)-\Phi(x_i)\bigr)\cdot d\lambda_{\eta,j}(x)\right|\\
 &\le\omega_\Phi(1/j)\sum_i|\lambda_{\eta,j}|(Q_i)\le C_K\omega_\Phi(1/j).
 \end{aligned}
\end{equation}
The right-hand side tends to zero uniformly in $\eta$. Together with~\eqref{bir:smoothing} and~\eqref{rec:kappa}, \eqref{rec:testing} therefore gives
\begin{equation}\label{rec:grid-conv}
 (\tilde\mu_\eta,w_\eta\Ld)\ws(\mu,T)
\end{equation}
along any diagonal with $j\to\infty$ and $\eta$ sufficiently small at each stage, depending on $j$.

\proofstep{2}{Restoring the constraint}
The boundary condition in the cell lemma (\Lem~\ref{lem:recovery-cell}) prevents extra loads on the cube faces.

\stephead{2.a}{The residual load}
Multiply the first identity in~\eqref{gen:cell-load} by $c_i$ and sum over the cubes.
By~\eqref{rec:ci} and~\eqref{rec:rescale},
\begin{equation}\label{rec:load}
 \A w_\eta^0=\A\left(\sum_i c_i s_i\ind_{Q_i}\right)
 =(1-\kappa_j)\A\tilde g_j^0\qquad\text{in }\R^d.
\end{equation}
On the other hand, $G=\A(g_j+r_j)^0$ by~\eqref{bir:smoothing-load}. Subtracting~\eqref{rec:load} gives
\begin{equation}\label{rec:residual}
 G-\A w_\eta^0=\A h_j^0,\qquad h_j\coloneqq r_j+(g_j-\tilde g_j)+\kappa_j\tilde g_j.
\end{equation}
The three terms come respectively from smoothing, averaging over the cubes and reducing the field by the factor $1-\kappa_j$.
The first two together have gauge mass at most $\kappa_j$ by~\eqref{rec:kappa}.
For the third, Jensen's inequality, \eqref{rec:kernel} and~\eqref{bir:smoothing} give
$\int_\Omega\gauge(\tilde g_j)\,dx\le\int_\Omega\gauge(g_j)\,dx\le C_\gauge K$. Hence
\begin{equation}\label{rec:mass}
 \widehat M_j\coloneqq\int_\Omega\gauge(h_j)\,dx
 \le\kappa_j+\kappa_j\int_\Omega\gauge(\tilde g_j)\,dx\le(1+C_\gauge K)\kappa_j.
\end{equation}

\stephead{2.b}{Filling the missing load}Of the volume $\kappa_j\eta$ left by~\eqref{rec:volume}, we use at most half to fill $\A h_j^0$ and reserve the rest for the regularization of the support. The global filling corollary (\Cor~\ref{cor:intro-global-filling}) applies to the field
$h_j\in L^p(\Omega;\X)$ in~\eqref{rec:residual}, even when $\A h_j^0$ is only a distribution.
We fix $j$ before choosing $\eta$, so no uniform $L^p$ bound on $h_j$ is needed.
Apply the corollary with $\beta=\kappa_j\eta/2$ and $\varepsilon=(\kappa_j/2)^p$. For small $\eta$, \eqref{eq:global} gives a field $z_\eta$ with
\begin{equation}\label{rec:z}
 \A z_\eta^0=\A h_j^0,\qquad |\NZ{z_\eta}|<\beta,\qquad
 \beta^{p-1}\int_\Omega\gauge(z_\eta)^p\,dx\le\widehat M_j^p+(\kappa_j/2)^p.
\end{equation}
Multiplying by $(\eta/\beta)^{p-1}=(2/\kappa_j)^{p-1}$ turns the error into $\kappa_j/2$ and gives
\begin{equation}\label{rec:zp}
 \begin{aligned}
 \eta^{p-1}\int_\Omega\gauge(z_\eta)^p\,dx
 &\le\frac{2^{p-1}\widehat M_j^p}{\kappa_j^{p-1}}+\frac{\kappa_j}{2}\\
 &\stackrel{\eqref{rec:mass}}\le\left(2^{p-1}(1+C_\gauge K)^p+\frac12\right)\kappa_j\le C_K\kappa_j.
 \end{aligned}
\end{equation}
H\"older's inequality on $\NZ{z_\eta}$, followed by~\eqref{rec:z} and~\eqref{rec:zp}, gives
\begin{equation}\label{rec:z1}
 \begin{aligned}
 \|z_\eta\|_1&\le C_\gauge\left(\frac{|\NZ{z_\eta}|}{\eta}\right)^{1-1/p}
 \left(\eta^{p-1}\int_\Omega\gauge(z_\eta)^p\,dx\right)^{1/p}\\
 &\le C_\gauge(\kappa_j/2)^{1-1/p}(C_K\kappa_j)^{1/p}\le C_K\kappa_j.
 \end{aligned}
\end{equation}

\stephead{2.c}{The corrected field and its carrier}Put
\begin{equation}\label{rec:corrected}
 v_\eta=w_\eta+z_\eta,\qquad S_\eta=P_\eta\cup\NZ{z_\eta}.
\end{equation}
By~\eqref{rec:residual} and~\eqref{rec:z}, $\A v_\eta^0=G$. The field $v_\eta$ is carried by $S_\eta$.
Since $P_\eta\subset S_\eta$, \eqref{rec:volume} and~\eqref{rec:z} yield
\begin{equation}\label{rec:budget}
 (1-\kappa_j)\eta=|P_\eta|\le|S_\eta|\le |P_\eta|+|\NZ{z_\eta}|<(1-\kappa_j/2)\eta.
\end{equation}
For open carriers this already suffices (\Rem~\ref{gen:carrier-remark}). In Step~\ref{rec:step-4.b} we prove the energy estimate for $v_\eta$ together with that for the final field. For $v_\eta$ the estimate is
\begin{equation}\label{bir:combined-energy-p}
 \frac1\eta\int_\Omega\WA(\eta v_\eta)\,dx\le(1-\kappa_j)(E+1/j)+C_K\kappa_j.
\end{equation}

\proofstep{3}{Regularization of the support and exact volume}
The carrier $S_\eta$ may be dense in $\Omega$ despite the volume bound~\eqref{rec:budget}.
We modify $v_\eta$ where the load vanishes and then adjust the volume without changing the field again.

\stephead{3.a}{Opening holes away from the load}Controllability (\S~\ref{ssec:compliance-setting}) gives property \textup{(L)} by the cutoff criterion (\Thm~\ref{cr:thm-cutoff}). Since $|\spt G|=0$, the set $U=\Omega\setminus\spt G$ has full measure in $\Omega$ and $\A v_\eta=0$ there in distributions by Step~\ref{rec:step-2.c}.
The support regularization lemma (\Lem~\ref{cr:lem-upgrade}) holds on arbitrary bounded open sets,
so it applies even if $U$ is disconnected. Apply it to $v_\eta|_U$ with carrier
$S_\eta\cap U$ and error
\begin{equation}\label{rec:delta}
 \delta_\eta=\frac{\kappa_j\eta}{8}.
\end{equation}
Adding the zero extension of the correction to $v_\eta$ gives a field $u_\eta$. By~\eqref{cr:upgrade-load} and~\eqref{cr:upgrade-field},
\begin{gather}
 \A u_\eta^0=G\quad\text{in }\R^d,\qquad \|u_\eta-v_\eta\|_p<\delta_\eta,\label{rec:modified}\\
 |\{u_\eta\ne v_\eta\}|<\delta_\eta .\label{rec:changed}
\end{gather}
Remove from $\Omega$ the same finitely many disjoint closed balls that the lemma removes from $U$.
Their complement $\omega'_\eta$ in $\Omega$ is connected and Lipschitz.
Each ball is compactly contained in $U$ and $u_\eta$ vanishes in a neighborhood of it.
Since $|\Omega\setminus U|=0$, the support and volume estimates~\eqref{cr:upgrade}
and~\eqref{cr:upgrade-load} give
\begin{equation}\label{rec:domain}
 \partial\Omega\subset\partial\omega'_\eta,\qquad
 \spt_\Omega u_\eta\subset\omega'_\eta,\qquad
 |\omega'_\eta\mathbin\triangle S_\eta|<\delta_\eta.
\end{equation}

\stephead{3.b}{Attaining the prescribed volume}By~\eqref{rec:budget}, \eqref{rec:delta} and~\eqref{rec:domain},
$|\omega'_\eta|\le |S_\eta|+\delta_\eta<(1-3\kappa_j/8)\eta$.
Shrinking all the removed balls by a common factor increases the volume continuously to $|\Omega|$, giving $\omega_\eta\in\OO_\eta$ containing $\omega'_\eta$ without changing $u_\eta$.
Since $P_\eta\subset S_\eta$, we have $|P_\eta\setminus\omega_\eta|\le|S_\eta\setminus\omega'_\eta|<\delta_\eta$ by~\eqref{rec:domain}. Hence~\eqref{rec:volume} gives
\begin{equation}\label{rec:triangle}
 |\omega_\eta\mathbin\triangle P_\eta|=|\omega_\eta|-|P_\eta|
 +2|P_\eta\setminus\omega_\eta|\le\kappa_j\eta+2\delta_\eta.
\end{equation}

\stephead{3.c}{Comparison with the cell fields}The measures in~\eqref{eq:indentify} and~\eqref{rec:fields} have density $1/\eta$ on their respective sets, so
\begin{equation}\label{rec:mu}
 \|\mu_{\omega_\eta}-\tilde\mu_\eta\|_{\Meas(\Ob)}
 =\frac{|\omega_\eta\mathbin\triangle P_\eta|}{\eta}
 \stackrel{\eqref{rec:triangle}}\le\kappa_j+\frac{2\delta_\eta}{\eta}
 \stackrel{\eqref{rec:delta}}=\frac54\kappa_j.
\end{equation}
By~\eqref{rec:corrected}, $u_\eta-w_\eta=(u_\eta-v_\eta)+z_\eta$.
By H\"older's inequality, $|z_\eta|\le C_\gauge\gauge(z_\eta)$, \eqref{rec:modified} and~\eqref{rec:zp}--\eqref{rec:z1},
\begin{align}
 \|u_\eta-w_\eta\|_1 &\le|\Omega|^{1-1/p}\delta_\eta+C_K\kappa_j,\label{rec:u1}\\
 \eta^{p-1}\|u_\eta-w_\eta\|_p^p
 &\le 2^{p-1}\eta^{p-1}(\delta_\eta^p+\|z_\eta\|_p^p)
 \le C_K(\eta^{p-1}\delta_\eta^p+\kappa_j).\label{rec:up}
\end{align}
Both bounds are $O_K(\kappa_j)$ since $\delta_\eta=\kappa_j\eta/8$ and $\eta\le1$.

\proofstep{4}{Passage to the limit}
We first choose a grid for each $\eta$ with $K$ fixed.
A second diagonal choice in Step~\ref{rec:step-4.d} will allow the stress bound to grow.

\stephead{4.a}{Choice of the diagonal and joint convergence}
For each $j$ choose $\eta_j>0$ so that the estimates of Steps~\ref{rec:step-1}--\ref{rec:step-3}
hold whenever $0<\eta\le\eta_j$ and, in addition,
\begin{equation}\label{rec:slow}
 \max_i\theta_i=\eta\max_i c_i\le 1/j.
\end{equation}
This is possible since the grid is finite for fixed $j$. Take $\eta_j\downarrow0$ strictly
and set $j=j(\eta)$ when $\eta_{j+1}<\eta\le\eta_j$. In particular, $\kappa_j\to0$ by~\eqref{rec:kappa}.

Set $\sigma_\eta=\eta u_\eta$ on $\omega_\eta$. Since $\spt_\Omega u_\eta\subset\omega'_\eta\subset\omega_\eta$
by~\eqref{rec:domain} and Step~\ref{rec:step-3.b}, we have
\[
 \sigma_\eta\mu_{\omega_\eta}=u_\eta\Ld,\qquad
 \A(\sigma_\eta\mu_{\omega_\eta})^0=G
\]
by~\eqref{rec:modified}. The total variation errors in~\eqref{rec:mu} and~\eqref{rec:u1} tend to zero.
Thus the weak-$*$ convergence established in Step~\ref{rec:step-1.e}, namely~\eqref{rec:grid-conv}, gives
\begin{equation}\label{rec:joint}
 (\mu_{\omega_\eta},\sigma_\eta\mu_{\omega_\eta})\ws(\mu,T).
\end{equation}

\stephead{4.b}{The energy bound}For $y_\eta=v_\eta$ or $u_\eta$, apply~\eqref{gen:density-stability} at $\eta w_\eta$, bounded by~\eqref{rec:bound}. This gives
\begin{equation}
 \frac1\eta\int_\Omega\!\big|\WA(\eta y_\eta)-\WA(\eta w_\eta)\big|\,dx
 \le C_K\big(\|y_\eta-w_\eta\|_1+
              \eta^{p-1}\|y_\eta-w_\eta\|_p^p\big)
 \le C_K\kappa_j .\label{rec:energy}
\end{equation}
For $v_\eta$ the last inequality uses only~\eqref{rec:zp} and~\eqref{rec:z1}, since $v_\eta-w_\eta=z_\eta$ and
$|z_\eta|\le C_\gauge\gauge(z_\eta)$. For $u_\eta$ it follows from \eqref{rec:u1} and~\eqref{rec:up}.
Together with~\eqref{bir:local-energy} this proves~\eqref{bir:combined-energy-p} and the same bound for $u_\eta$.
Since $W\le\WA$, $\WA(0)=0$ and $\kappa_j\to0$, we obtain
\begin{equation}
 \limsup_{\eta\downarrow0}\int_\Omega W(\sigma_\eta)\,d\mu_{\omega_\eta}
 \le\limsup_{\eta\downarrow0}\frac1\eta\int_\Omega\WA(\eta u_\eta)\,dx\le E .\label{rec:limsup}
\end{equation}

\stephead{4.c}{Local layers outside the exceptional set}In $Q_i$ let $D_{\eta,i}$ be the collar and overlaps from the cell lemma (\Lem~\ref{lem:recovery-cell}), of volume at most $\theta_i^2|Q_i|$ by~\eqref{cell:single}.
Also exclude the filling and the region where Step~\ref{rec:step-3.a} changes the field. Set
\[
 D_\eta=\bigcup_i D_{\eta,i}\cup\NZ{z_\eta}\cup\{u_\eta\ne v_\eta\}.
\]
By~\eqref{rec:z} and~\eqref{rec:changed}, and since $\sum_i\theta_i|Q_i|=(1-\kappa_j)\eta$ by~\eqref{rec:volume},
\begin{equation}\label{rec:exception}
 \frac{|D_\eta|}{\eta}\le\frac1\eta\sum_i\theta_i^2|Q_i|+\frac{\kappa_j}{2}+\frac{\delta_\eta}{\eta}
 \le(1-\kappa_j)\max_i\theta_i+\frac{5\kappa_j}{8}\longrightarrow0
\end{equation}
by~\eqref{rec:delta}, \eqref{rec:slow} and~\eqref{rec:kappa}. To estimate the stress on this set, write
$\eta u_\eta=\eta w_\eta+\eta(u_\eta-w_\eta)$. By~\eqref{eq:indentify} and~\eqref{rec:bound},
\begin{equation}\label{rec:tail}
 \int_{D_\eta}|\sigma_\eta|^p\,d\mu_{\omega_\eta}
 \le2^{p-1}\left(C_K^p\frac{|D_\eta|}{\eta}+\eta^{p-1}\|u_\eta-w_\eta\|_p^p\right)\longrightarrow0
\end{equation}
by~\eqref{rec:exception} and~\eqref{rec:up}.

Off $D_\eta$ we have $u_\eta=v_\eta=w_\eta$ a.e.
Let $(\lambda_{ik},b_{ik})$ be the optimal mixture for $s_i$ in~\eqref{cell:bounded}. By~\eqref{cell:single} and~\eqref{rec:rescale}, each nonzero stress there is
$b_{ik}/(1-2\theta_i)$ for some $k$. Giving these values weights $(1-2\theta_i)\lambda_{ik}$ and zero the weight $2\theta_i$ preserves the prescribed mean $s_i$ in~\eqref{rec:stress}.
These are the weights of the prescribed mixture. The corrections may change the
actual proportions in $Q_i$. Thus~\eqref{eq:mixture-general} gives the lower bound below. The upper bound follows from the same Lipschitz estimate as in~\eqref{cell:cost}, uniformly by $|b_{ik}|\le C_K$ in~\eqref{cell:bounded}.
\begin{equation}\label{rec:mixture}
 0\le(1-2\theta_i)\sum_k\lambda_{ik}W\left(\frac{b_{ik}}{1-2\theta_i}\right)
 +2\theta_i W(0)-\WA(s_i)\le C_K\theta_i.
\end{equation}
This tends to zero uniformly over the cubes by~\eqref{rec:slow}.

\stephead{4.d}{General stress densities and the original cost}
If $\sigma$ is unbounded, then $m=|T|(\Ob)>0$. To preserve the load we keep $T$ fixed and,
for $0<t<1$, set
\[
 \nu=\frac{|T|}{m},\qquad \mu_t=(1-t)\mu+t\nu,\qquad \sigma_t=\frac{dT}{d\mu_t}.
\]
Since $\mu_t\ge(t/m)|T|$, we have
\begin{equation}\label{rec:mu-t}
 |\sigma_t|\le\frac{m}{t}\quad\mu_t\text{-a.e.},\qquad
 \|\mu_t-\mu\|_{\Meas(\Ob)}=t\|\nu-\mu\|_{\Meas(\Ob)}\le2t.
\end{equation}
Writing $(T,\mu_t)=(1-t)(T,\mu)+t(T,\nu)$ and using the convexity of the perspective
in~\eqref{pre:perspective} with the common dominating measure $\mu+\nu$ in~\eqref{pre:measure},
we obtain
\begin{equation}\label{rec:Et}
 E_t\coloneqq\int_{\Ob}\WA(\sigma_t)\,d\mu_t
 \le(1-t)E+t\int_{\Ob}\WA\left(\frac{dT}{d\nu}\right)d\nu.
\end{equation}
Since $|dT/d\nu|=m$ $\nu$-a.e., the last integral is finite and $\limsup_{t\downarrow0}E_t\le E$.

Choose $t_n\downarrow0$ and a countable dense family of tests in $C(\Ob;\R\times\X)$.
For fixed $n$ the bound $K=m/t_n$ in~\eqref{rec:mu-t} allows us to apply the construction to $(\mu_{t_n},T)$.
By~\eqref{rec:joint} and~\eqref{rec:limsup} we can choose $\varepsilon_n\downarrow0$ strictly so that for $0<\eta\le\varepsilon_n$
the first $n$ testing errors are at most $1/n$ and the energy is at most $E_{t_n}+1/n$.
By~\eqref{rec:exception}--\eqref{rec:mixture} we may also bound $|D_\eta|/\eta$, the integral in~\eqref{rec:tail} and the largest excess cost
among the cubes by $1/n$.

Use the $n$th construction for $\varepsilon_{n+1}<\eta\le\varepsilon_n$.
The energy bound and superlinearity of $W$ give a uniform bound on the total variation of
the field measures. Density of the tests and~\eqref{rec:mu-t} now give~\eqref{rec:joint} for the original pair,
while~\eqref{rec:Et} gives~\eqref{rec:limsup}. The three extra estimates preserve the conclusions of Step~\ref{rec:step-4.c}.

Restoring $L$ adds~\eqref{rec:affine} to both joint energies and leaves the excess in~\eqref{rec:mixture} unchanged, since both
costs change by $L(s_i)$. This proves \Prop~\ref{prop:design-layers} and, with~\eqref{eq:liminf}
of the compactness and lower bound lemma (\Lem~\ref{prop:lower}), \Thm~\ref{thm:general-gamma-intro}.

\stephead{4.e}{Material compliance}
Fix $\mu$ with $\Compliance_{0,\A}(\mu)<\infty$.
In the second infimum in~\eqref{gen:compliances}, write $T=\sigma\mu$.
Superlinearity of $\WA$ makes the densities of a minimizing sequence uniformly integrable,
hence relatively weakly compact in $L^1(\mu;\X)$ by the Dunford--Pettis theorem.
The constraint $\A(\sigma\mu)^0=G$ is weakly closed since testing it against
$\varphi\in C_c^\infty(\R^d;\Y)$ pairs $\sigma$ with the bounded function $\A^*\varphi$.
Convexity and lower semicontinuity of $\WA$ then give a minimizer $T$.

The compliance lower bound (\Cor~\ref{bir:liminf-p}) leaves only the upper bound to prove.
For a joint recovery sequence $(\mu_{\omega_\eta},T_\eta)$ of this minimizer,
$\mu_{\omega_\eta}\ws\mu$ by~\eqref{rec:joint} and~\eqref{gen:compliances} gives
\[
 \limsup_{\eta\downarrow0}\Compliance_{\eta,\A}(\mu_{\omega_\eta})
 \le\limsup_{\eta\downarrow0}\Joint_{\eta,\A}(\mu_{\omega_\eta},T_\eta)
 \le\Joint_{0,\A}(\mu,T)=\Compliance_{0,\A}(\mu).\qedhere
\]
\end{proof}

\subsection{Recovery on open carriers}\label{ssec:open}
The passage from a measurable carrier to a connected Lipschitz design is the only place where
the cutoff property enters the upper bound. We describe what can be obtained without that step.
The sharpness result for connected Lipschitz designs is proved in Appendix~\ref{app:sharp}.

\begin{remark}[Open carriers and general right-hand sides]
\label{gen:carrier-remark}
On bounded convex domains, assume~\eqref{eq:standing} and~\eqref{eq:spanning}
and retain the hypotheses on $W$ from \Thm~\ref{thm:general-gamma-intro}.
For measurable or open carriers of volume $\eta$, the joint limit in that theorem
and the material limit of Step~\ref{rec:step-4.e} hold for any $G=\A g^0$
with $g\in L^p(\Omega;\X)$. The proof of the inward averaging lemma (\Lem~\ref{gen:convex-smoothing})
uses only $\A(T^0-g^0\Ld)=0$ in distributions, so it applies even if $G$ is not a measure.
This averaging and
the global filling corollary (\Cor~\ref{cor:intro-global-filling}) allow us to carry out
Steps~\ref{rec:step-1} and~\ref{rec:step-2}. By~\eqref{rec:budget} and outer regularity we can enclose
$S_\eta$ in an open $U_\eta\subset\Omega$ with $|U_\eta|<\eta$.
Enlarge it to $O_\eta=U_\eta\cup(\Omega\cap\{x_1<s\})$ of volume $\eta$.
Such an $s$ exists by continuity, since hyperplanes are null. As $P_\eta\subset O_\eta$, \eqref{rec:volume} gives
\[
 \|\mu_{O_\eta}-\tilde\mu_\eta\|_{\Meas(\Ob)}
 =\frac{|O_\eta\setminus P_\eta|}{\eta}=\kappa_j.
\]
Take $\sigma_\eta=\eta v_\eta$ on $O_\eta$. Then $\sigma_\eta\mu_{O_\eta}=v_\eta\Ld$.
Along the diagonal of Step~\ref{rec:step-4.a}, \eqref{rec:grid-conv} and $\|v_\eta-w_\eta\|_1=\|z_\eta\|_1\le C_K\kappa_j$
from~\eqref{rec:z1} give joint convergence. The upper bound follows from~\eqref{bir:combined-energy-p} since $\WA(0)=0$.
The approximation by bounded densities and the passage to material compliance in
Steps~\ref{rec:step-4.d} and~\ref{rec:step-4.e} apply unchanged.
For the lower bounds, the compactness and lower bound lemma (\Lem~\ref{prop:lower})
and the compliance lower bound (\Cor~\ref{bir:liminf-p}) already allow measurable carriers.

For connected Lipschitz designs the support obstruction in \Rem~\ref{rem:intro-interior-loads}
applies even to smooth loads on a ball.
\end{remark}

\subsection{Elastic compliance on Lipschitz domains}\label{ssec:elastic-compliance}
For the symmetric divergence, \eqref{gen:load-p} reads
\begin{equation}\label{bir:load-p}
 F\in\D'(\R^d;\R^d),\qquad
 -\Div g^0=F\text{ in }\R^d
 \quad\text{for some }g\in L^p(\Omega;\sym).
\end{equation}

\begin{proof}[Proof of Theorem~\ref{thm:stress-material} and Corollary~\ref{cor:intro-compliance}]\phantomsection\label{proof:A}
The adjoint is the symmetric gradient, whose kernel consists of the rigid motions.
By~\eqref{eq:volume-criterion}, \eqref{bir:load-p} is equivalent to balance and
$F\in W^{-1,p}(\R^d;\R^d)$ with $\spt F\subset\Ob$. Since also
$|\spt F|=0$, \Thm~\ref{thm:general-gamma-intro}\textup{(ii)} applies.
The symbol $\Asymb(n)a=-an$ gives $\lam=\Sing$.
With $j=W^*$,~\eqref{gen:effective-density} gives Bouchitt\'e's formula~\cite[(2.7)]{Bouchitte01},
\begin{equation}\label{bou:effective}
 \bar j(e)=\sup_{a\in\Sing}\{e:a-j^*(a)\},\qquad \Weff=(\bar j)^*.
\end{equation}
Interchanging the variables, we obtain~\eqref{eq:compliance-gamma-intro}
from the material lower bound (\Cor~\ref{bir:liminf-p}) and Step~\ref{rec:step-4.e}.
The pair $(g\Ld,\mu_\Omega)$ has finite limiting energy since
$|\Omega|g\in L^p(\mu_\Omega;\sym)$ and $\Weff$ has upper $p$-growth (\S~\ref{ssec:compliance-setting}).
For any initial volume $\varepsilon\in(0,|\Omega|)$ outside the range of the construction,
take a smaller recovered design and shrink its holes as in Step~\ref{rec:step-3.b}
to attain $\varepsilon$. Keeping the field $u$ fixed and setting $\sigma_\varepsilon=\varepsilon u$
on the enlarged design preserves the load and gives finite energy.

The Korn--Poincar\'e estimate in the small-mass correction lemma (\Lem~\ref{bir:small-correction})
is used only on the fixed domain $\Omega$. In particular, the argument requires no uniform
Korn--Poincar\'e constant for the thin designs $\omega_\eta$.
\end{proof}

\begin{remark}[Logarithmic growth]\label{rem:growth-examples}
The complementary energy $W(a)=(1+|a|)\log(1+|a|)-|a|$ of
the stored energy $j(e)=\exp(|e|)-1-|e|$ is superlinear and satisfies
\eqref{eq:phi-growth} for every $p>1$. Choosing $1<p<d/(d-1)$ in
\Thm~\ref{thm:stress-material} therefore gives the joint limit for every balanced finite measure
$F$ with $\spt F\subset\Ob$ and $|\spt F|=0$, including balanced systems of point
loads (see \Rem~\ref{rem:intro-boundary-loads}).\end{remark}

\begin{example}[Ramberg--Osgood law]\label{ex:ramberg-osgood}
For the Ramberg--Osgood law \cite[(13)]{KneesSandig05},
\[
 W(a)=\tfrac12\la\Hooke^{-1}a,a\ra
          +\tfrac{\alpha}{p}|\dev a|^p,\qquad
 \alpha>0,\quad p>2,
\]
with $\Hooke$ positive definite and $\dev a=a-\tfrac1d(\tr a)I$,
the growth is quadratic along hydrostatic stresses and of order $p$
in pure shear. Thus \Thm~\ref{thm:stress-material} applies to balanced
$L^p$ tractions.
\end{example}

\begin{example}
For $W(a)=\cost a^p/p$ the power calculation in \S~\ref{ssec:joint-lower} gives $\Weff(a)=\gauge(a)^p/p$.
Taking $p=2$ and $\cost a^2=\langle\Hooke^{-1}a,a\rangle$ gives linear elasticity for every constant positive-definite self-adjoint Hooke tensor $\Hooke$.
\end{example}

\Needspace{13\baselineskip}
\noindent\emph{Quadratic compliance.}
For this cost, \eqref{eq:compliance-gamma-intro} agrees with
\AuthorName{Bouchitt\'e}'s unclamped formula~\cite[(2.8)]{Bouchitte01}. Writing $e(v)$
for the symmetric gradient, we have
\[
 \Compliance_0(\mu)=
 \sup_{v\in C_c^\infty(\R^d;\R^d)}
 \left\{\la F,v\ra-\int_{\Ob}\bar j(e(v))\,d\mu\right\}.
\]
Indeed, if the supremum is finite, scaling $v$ gives $|\la F,v\ra|\le C\|e(v)\|_{L^2(\mu)}$
by quadratic growth. On the $L^2(\mu;\sym)$ closure $V$ of these symmetric gradients,
the functional $e(v)\mapsto\la F,v\ra$ thus has a Riesz representative $\sigma_0$.
By equilibrium the admissible square-integrable stresses form $\sigma_0+V^\perp$.
Since $\Weff=(\bar j)^*$ by~\eqref{bou:effective}, Fenchel duality on $V$ and continuity
of the quadratic-growth integral give the identity. If the supremum is infinite,
Fenchel's inequality gives the same conclusion.

\appendix
\section{Algebraic controllability}\label{app:control}
Sections~\ref{cr:sec-control} and~\ref{cr:sec-regular} use a local operation on $\A$-free fields,
the cutoff property \textup{(L)}. We first characterize this property in terms of the symbol.
The obstruction to a cutoff will also prove the converse in the vanishing support theorem
(\Thm~\ref{thm:regular-main}) and the necessity of controllability for the upper bound on convex domains.

\subsection{The cutoff criterion}\label{app:criterion}
In this appendix, $\A$ is homogeneous of arbitrary order and
satisfies (CR), but (SP) is not assumed.
Identify $\X$ with $\R^N$, write
$\R[\xi]=\R[\xi_1,\ldots,\xi_d]$ for the polynomial ring, and let
$M_\A\subset\R[\xi]^N$ be the module generated by the rows of $\Asymb$.
Its saturation is
\begin{equation}\label{cr:saturation}
 M_\A^\sat
 = \left\{\; c\in \R[\xi]^N
 \;\; \middle| \;\;
 \text{there is }p\in \R[\xi]\setminus\{0\}\text{ with }pc\in M_\A
 \;\right\}.
\end{equation}
We call $\A$ \emph{controllable} if $M_\A=M_\A^\sat$, equivalently
if $\R[\xi]^N/M_\A$ is torsion-free. Its equivalence with potential
representation and qualitative cutoffs is classical~\cite{PillaiShankar99}
(see~\cite[\Def~2.3, \Prop~2.3 and \Thm~3.1]{Shankar24}
and~\cite[\Thm~3.3]{HarkonenHirschSturmfels23}).

Following \AuthorName{H\"ark\"onen}, \AuthorName{Nicklasson} \& \AuthorName{Rai\c{t}\u{a}}~\cite{HarkonenNicklassonRaita24},
let $\SatOp$ be the \emph{controllable part} of $\A$. Its rows are
finitely many homogeneous generators of $M_\A^\sat$, possibly of different
orders. Thus $\ker\SatOp\subset\ker\A$, with equality on balls precisely
for controllable $\A$.

\begin{theorem}[Quantitative cutoffs and controllability]\label{cr:thm-cutoff}
Let $\A$ be homogeneous, of arbitrary order, and of real constant rank.
Then $\A$ is controllable if and only if it has property \textup{(L)}.
No spanning-wave-cone assumption is needed for this equivalence.
\end{theorem}

\begin{proof}
If $\A=0$, its row module is saturated and multiplication by a smooth cutoff gives \textup{(L)}.
We may therefore assume $\A\ne0$.
Suppose first that $M_\A=M_\A^\sat$. Choose a homogeneous symbol
potential $\B$ as in \eqref{cr:symbol-potential}. Over the polynomial
ring one has
\begin{equation}\label{cr:poly-exact}
 \ker_{\R[\xi]}\Bsymb^T=M_\A^\sat.
\end{equation}
Indeed, the symbol identity identifies the two spaces over the fraction
field, and intersection with $\R[\xi]^N$ gives saturation.
Saturation now gives exactness of the transposed polynomial sequence
at $\R[\xi]^N$. Applying $\operatorname{Hom}_{\R[\xi]}(-,C^\infty(D))$
preserves exactness since $C^\infty(D)$ is injective on convex
sets~\cite[\S~2]{AitElManssourHarkonenSturmfels23}.
This gives~\eqref{cr:actual-exactness} for the chosen $\B$
by complexification and taking real parts
(see~\cite[\Thm~3.1]{Shankar24} and~\cite[\Thm~3.3]{HarkonenHirschSturmfels23}).
The corollary on cutoffs from local potentials (\Cor~\ref{cr:cor-local}) now gives property \textup{(L)}.

For the converse we record an obstruction used again below. If
$M_\A\ne M_\A^\sat$, choose a homogeneous row
$c\in M_\A^\sat\setminus M_\A$ of degree $l$. There is an
$\X$-valued homogeneous polynomial $u$ of degree $l$ with
\begin{equation}\label{cr:obstruction}
 \A u=0,\qquad c(D)u=1 .
\end{equation}
Indeed, the nondegenerate pairing $(b,u)\mapsto b(D)u(0)$ in degree
$l$ separates $c$ from the degree-$l$ part of $M_\A$. Annihilating
the monomial multiples of the rows of $\Asymb$ gives $\A u=0$,
automatically if $l<k$.

On the other hand, every compactly supported, globally $\A$-free
measure $q$ satisfies $c(D)q=0$. Choose a nonzero polynomial $p$
with $pc\in M_\A$ and use continuity of the Fourier transform in
$p(D)c(D)q=0$. Thus $q$ cannot agree with $u$ on any ball,
contradicting \textup{(L)}.
\end{proof}

\begin{corollary}[Controllability implies spanning]\label{cor:control-spanning}
A homogeneous constant-rank controllable operator
of any order satisfies $\Span\lam=\X$.
\end{corollary}

\begin{proof}
Every constant field $a\in\X$ is $\A$-free. By
the cutoff criterion (\Thm~\ref{cr:thm-cutoff}), it agrees on a ball with a compactly
supported, globally $\A$-free finite measure $q$.
For every real $\xi\ne0$, its Fourier transform satisfies
$\widehat q(\xi)\in(\ker\Asymb(\xi))_\CC
\subset(\Span\lam)_\CC$. Continuity at zero and uniqueness
of Fourier transforms show that $q$ takes values in
$\Span\lam$. Thus $a\in\Span\lam$, and $a$ was arbitrary.
\end{proof}

\subsection{Complex surjectivity and controllability}

\begin{proposition}[Complex surjectivity]\label{cr:prop-surjectivity}
Suppose that the complexified symbol
$\Asymb(\zeta):\X_\CC\to\Y_\CC$ is surjective for every
$\zeta\in\CC^d\setminus\{0\}$. Then $\A$ is controllable.

The hypothesis means that the formal adjoint $\A^*$ is \emph{complex-elliptic}:
its complexified symbol is injective at every nonzero complex
frequency \cite{Smith70,BreitDieningGmeineder20}.
\end{proposition}

\begin{proof}

The complex symbol has full row rank over the fraction field, and
its rank-drop set is contained in $\{0\}$, of codimension at least two.
Thus the complex quotient by the row module is torsion-free by
\cite[\Thm~3.2]{Shankar24}. Taking real parts gives the real assertion.

\end{proof}

\subsection{The obstruction to regular recovery}

The following consequence of the controllable--uncontrollable
decomposition of \AuthorName{H\"ark\"onen}, \AuthorName{Nicklasson}
\& \AuthorName{Rai\c{t}\u{a}}~\cite[\Prop~3.1 and \Thm~1.1]{HarkonenNicklassonRaita24}
also follows directly from the maximal minors.

\begin{corollary}[Analyticity of the saturated defect]\label{cr:cor-defect}
Assume (CR) and $\A\ne0$, and let $\Omega$ be connected. If
$\mu\in\D'(\Omega;\X)$ satisfies $\A\mu=0$, then
$c(D)\mu$ is real analytic on $\Omega$ for every polynomial
row $c\in M_\A^\sat$. In particular, $\SatOp\mu$ is real analytic.
For every $b\perp\Span\lam$, the scalar distribution $b\cdot\mu$ is real analytic as well.
If $\mu$ vanishes on a nonempty open subset of $\Omega$, then
$\SatOp\mu=0$ throughout $\Omega$. Moreover, every distributional
limit of $\A$-free measures with proper relative closed support
in $\Omega$ belongs to $\ker\SatOp$.
\end{corollary}

\begin{proof}
Fix $c\in M_\A^\sat$. By~\eqref{cr:saturation}, there is a nonzero
polynomial $p$ such that $pc\in M_\A$. Let $r$ be the rank of
$\Asymb(\xi)$ for $\xi\ne0$, and choose any $r$-minor $\Delta$ of
$\Asymb$ that is not identically zero. Wherever $p\Delta\ne0$,
the row $c$ is a linear combination of the $r$ rows selected by
$\Delta$. Restricting to the columns of this minor, Cramer's rule
gives the coefficients with common denominator $\Delta$. Thus
$\Delta c=q_\Delta\Asymb$ there for some polynomial row $q_\Delta$.
Both sides are polynomial, so the identity holds everywhere.

Set $P=\sum_\Delta\Delta^2$, summing over all nonzero $r$-minors.
Since $\Delta c\in M_\A$ for each $\Delta$, we have $Pc\in M_\A$.
Consequently, $\A\mu=0$ gives
\[
 P(D)\bigl(c(D)\mu\bigr)=0 \qquad\text{in }\Omega .
\]
The polynomial $P$ is homogeneous, and (CR) ensures that at least
one $r$-minor is nonzero at each $\xi\ne0$. Hence $P(\xi)>0$ away
from the origin. Analytic elliptic regularity for $P(D)$ now gives
the real analyticity of $c(D)\mu$. This applies in particular to
each row of $\SatOp$, since its rows generate $M_\A^\sat$.

To see the assertion for $b\perp\Span\lam$, observe that $b^T$ lies in the row space of
$\Asymb(\xi)$ for every real $\xi\ne0$. Fix a nonzero maximal minor $q$.
On $\{q\ne0\}$, Cramer's rule gives $qb^T=p^T\Asymb$ for some polynomial vector $p$.
The identity holds everywhere by polynomial continuation, so $b^T\in M_\A^\sat$
by~\eqref{cr:saturation}. The first assertion therefore applies to $b\cdot\mu$.

If $\mu$ vanishes on a nonempty open subset, so does $\SatOp\mu$,
and the identity theorem gives $\SatOp\mu=0$ throughout $\Omega$.
Each measure in the last assertion vanishes on the open complement
of its support, so belongs to $\ker\SatOp$. The conclusion follows
by distributional closedness of this kernel.
\end{proof}

\subsection{Regular generators and vanishing supports}

\begin{theorem}[Regular generators and the unit-ball criterion]\label{cr:thm-characterization}
Let $\A$ satisfy (CR) and (SP).
The following assertions are equivalent.
\begin{enumerate}[label=\textup{(\roman*)}]
\item $\A$ is controllable, i.e. $M_{\A}=M_{\A}^\sat$.
\item $\A$ has the quantitative local cutoff property \textup{(L)}.
\item For every bounded open $\Omega$, every pure $\A$-free
Young measure $(\delta_0,\lambda,\nu_x^\infty)$ with
$\lambda(\Ob)=1$ is generated by a normalized regular vanishing sequence
of $\A$-free fields.
\item The assertion in \textup{(iii)} holds on the unit ball.
\end{enumerate}
In \textup{(iii)}, the relative boundaries of the carrying sets can be
chosen to be finite disjoint unions of spheres.
\end{theorem}

\begin{proof}

The cutoff criterion (\Thm~\ref{cr:thm-cutoff}) proves
\textup{(i)}$\Leftrightarrow$\textup{(ii)}.
For \textup{(ii)}$\Rightarrow$\textup{(iii)}, start with the carrier
sequence from \Thm~\ref{thm:main} and apply
the carrier regularization corollary (\Cor~\ref{cr:cor-upgrade}). The resulting $L^1$ perturbation
preserves the generated Young measure and has the required regular
supports. The implication \textup{(iii)}$\Rightarrow$\textup{(iv)}
is immediate. For \textup{(iv)}$\Rightarrow$\textup{(i)}, suppose $\A$ is not
controllable and take $u,c$ from~\eqref{cr:obstruction}. By
the endpoint filling lemma (\Lem~\ref{thm:filling}) on $D=B_1(0)$ there are $w_j\in L^1(D;\X)$
such that
\begin{equation}\label{cr:defect-fillings}
 \A(w_j^0-u^0)=0,\qquad |\NZ{w_j}|\to0,\qquad \sup_j\|w_j\|_1<\infty .
\end{equation}
Here $u^0$ denotes zero extension from $D$. The compactly supported
difference is annihilated by $c(D)$, so $c(D)w_j=1$ in $D$.
Testing this identity shows that, along a subsequence,
$\|w_j\|_1\to m>0$. The normalized fields generate, up to a further
subsequence, a pure concentration $\bnu$ of mass one with
$c(D)\bar\bnu=1/m$. A regular generator would instead give
$\SatOp\bar\bnu=0$ by the analyticity corollary (\Cor~\ref{cr:cor-defect}), a contradiction.
\end{proof}

\begin{proof}[Proof of Theorem~\ref{thm:regular-main}]\phantomsection\label{proof:E}
For the forward implication, the cutoff criterion (\Thm~\ref{cr:thm-cutoff}) and the spanning
corollary (\Cor~\ref{cor:control-spanning}) give \textup{(L)} and~\eqref{eq:spanning}.
The vanishing support corollary (\Cor~\ref{cr:cor-support}) then gives~\eqref{eq:regular} with the stated geometry. Conversely, if $\A$ is not controllable, apply \textup{(ii)} on the
unit ball to $u_n=u/n$ from~\eqref{cr:obstruction}. The global identity
forces $c(D)v_n=1/n$ there, although $v_n$ vanishes on an open ball
for large $n$. This proves necessity without~\eqref{eq:spanning}. Under~\eqref{eq:spanning} even the local assertion implies the unit-ball
criterion in \Thm~\ref{cr:thm-characterization}. Indeed, generators of
a pure concentration tend to zero in measure, and their $L^1$-close
regular approximants generate the same Young measure. For mass one
their norms tend to one by~\eqref{eq:concentration-limits}, so they
can be normalized.
\end{proof}

\begin{remark}Without~\eqref{eq:spanning}, the global identity
$\A(v_n^0-u_n^0)=0$ in $\R^d$ cannot in general be omitted
from~\eqref{eq:regular}. Indeed, for $\A=\nabla$, every
concentrating $\A$-free sequence on a connected domain consists
of constants tending to zero, so $v_n=0$ gives the required
$L^1$ approximation although $\nabla$ is not controllable.
\end{remark}

\subsection{Sharpness for the upper bound}\label{app:sharp}
The open carrier argument of \S~\ref{ssec:open} uses no cutoffs. For connected Lipschitz designs
the polynomial obstruction~\eqref{cr:obstruction} gives a boundary load that rules out recovery
whenever controllability fails.

\begin{corollary}[Sharpness on convex domains]\label{cor:sharp-joint}
Let $\Omega$ be a bounded convex domain and let $\A$ be a first-order operator satisfying \eqref{eq:standing} and \eqref{eq:spanning}. Fix $1<p<\infty$ and a finite convex superlinear cost $W$ with an upper $p$-growth bound.
Then $\A$ is algebraically controllable if and only if, for every load $G$ satisfying~\eqref{gen:load-p} with $|\spt G|=0$, the joint $\Gamma$-limit for designs in $\OO_\eta$ is given by~\eqref{eq:joint-gamma-intro}.
\end{corollary}

\begin{proof}
Sufficiency follows from \Thm~\ref{thm:general-gamma-intro}\textup{(i)}. For necessity take $u,c$ from~\eqref{cr:obstruction} if $\A$ is not controllable.
Set $T=u\,\Ld\restr\Omega$. Since $\A$ is of first order,
\[
 G\coloneqq\A T^0=-\Asymb(\nu_\Omega)u\,\Hd\restr\partial\Omega,
\]
where $\nu_\Omega$ is the outer unit normal. Thus $G$ satisfies~\eqref{gen:load-p} and is supported on $\partial\Omega$. Since $dT/d\mu_\Omega=|\Omega|u$, condition~\eqref{eq:spanning} gives $\Joint_{0,\A}(\mu_\Omega,T)<\infty$. For any other filling $S$ of $G$, the compactly supported difference
$S^0-T^0$ is globally $\A$-free. Thus $c(D)S=c(D)u=1$ in $\Omega$.
This precludes recovery, since $\Omega\setminus\overline\omega$
contains a ball for every $\omega\in\OO_\eta$ with $\eta<|\Omega|$.
\end{proof}

\section{Examples and potentials}\label{cr:sec-examples}

\subsection{Standard operators}\label{cr:ssec-standard-operators}

Table~\ref{tab:standard-operators} compares several first-order
operators satisfying~\eqref{eq:standing} and illustrates their
appearance in different variational models. For classical examples
of constant-rank constraints, we refer to
\AuthorName{Fonseca} \& \AuthorName{M\"uller}~\cite[\S~3]{FonsecaMuller99}
and~\cite[\S~2]{ArroyoRabasa20}.

The first seven examples are controllable. The remaining three
illustrate two distinct situations in which controllability fails,
depending on whether the wave cone spans the field space.
The last two columns distinguish exactness of the
symbols~\eqref{cr:symbol-potential}, available
under~\eqref{eq:standing} by~\cite{Raita19}, from representation
of all smooth solutions on balls~\eqref{cr:actual-exactness}.
The latter is equivalent to controllability as recalled in
Appendix~\ref{app:criterion}
(see also~\cite{PillaiShankar99,Shankar24}).
A dash means that no constant-coefficient differential operator
parametrizes the full smooth kernel.

Here $m\ge1$, $\SymTensor^k=\operatorname{Sym}^k(\R^d)$,
$\SymTensor^2=\sym$ and
$\SymZero=\{a\in\sym:\tr a=0\}$.
We denote the spaces of $q$-covectors and $q$-vectors by
$\bigwedge^q\R^d$ and $\bigwedge_q\R^d$, respectively.

\begin{table}[htbp]
 \centering
 \caption{First-order constraints, their potentials and selected
 applications. Here $1\le q<d$.}
 \label{tab:standard-operators}
 \small
 \setlength{\tabcolsep}{3pt}
 \renewcommand{\arraystretch}{1.18}
 \begin{tabularx}{\linewidth}{@{}ll>{\raggedright\arraybackslash}Xccccc@{}}
  \toprule
  $\A$ & $\X$ & Application or interpretation
  & (CR) & (SP) & Controllable
  & \shortstack{Symbol\\potential}
  & \shortstack{Potential\\on balls} \\
  \midrule
  $\Div$
  & $\Mat{m}{d}$
  & Conductivity and vectorial transport
  & yes & yes & yes
  & $\B_{\mathrm{div}}$ & $\B_{\mathrm{div}}$ \\

  $\Div$
  & $\sym$
  & Elastic equilibrium
  & yes & yes & yes
  & $\B_{\mathrm{st}}$ & $\B_{\mathrm{st}}$ \\

  $\Div$, $d\ge3$
  & $\SymZero$
  & Shear distortions
  & yes & yes & yes
  & $\B_{\mathrm{tf}}$ & $\B_{\mathrm{tf}}$ \\

  $\Curl_1$
  & $\Mat{m}{d}$
  & Crystal plasticity ($m=d=3$)
  & yes & yes & yes
  & $D$ & $D$ \\

  $\Curl_k$, $k\ge2$
  & $\R^m\otimes\SymTensor^k$
  & Higher-gradient elasticity
  & yes & yes & yes
  & $D^k$ & $D^k$ \\

  $\mathrm d_q$
  & $\bigwedge^q\R^d$
  & Homogeneous Maxwell equations
  & yes & yes & yes
  & $\mathrm d_{q-1}$ & $\mathrm d_{q-1}$ \\

  $\partial_q$
  & $\bigwedge_q\R^d$
  & Mass-minimizing currents
  & yes & yes & yes
  & $\partial_{q+1}$ & $\partial_{q+1}$ \\
  \midrule
  $D$
  & $\R^m$
  & Rigid translations ($m=d$)
  & yes & no & no
  & $0$ & --- \\

  $E$
  & $\R^d$
  & Infinitesimal rigid motions
  & yes & no & no
  & $0$ & --- \\

  $\dev\Curl$
  & $\Mat{3}{3}$
  & Deviatoric dislocation density
  & yes & yes & no
  & $D$ & --- \\

  \bottomrule
 \end{tabularx}
\end{table}

\noindent\emph{Row-wise divergence.}
We consider divergence on rectangular, symmetric and trace-free
symmetric matrices. On $\Mat{m}{d}$ its first-order potential is
\[
 (\B_{\mathrm{div}}\Psi)_{\alpha i}
 :=\sum_{j=1}^d\partial_j\Psi_{\alpha ij},
 \qquad
 \Psi_{\alpha ij}=-\Psi_{\alpha ji}.
\]
For a single row, this is the rotated gradient in dimension two
and the usual curl potential in dimension three, under the
standard identifications. On symmetric matrices, the corresponding
second-order stress potential $\B_{\mathrm{st}}$ is recalled in
\Rem~\ref{cr:rem-stress-potential}. On trace-free symmetric
matrices, $\B_{\mathrm{tf}}$ denotes a homogeneous potential
satisfying both~\eqref{cr:symbol-potential}
and~\eqref{cr:actual-exactness}. Its existence follows from
controllability and the potential characterization in
Appendix~\ref{app:criterion}. We establish controllability in
all three cases in \Cor~\ref{cr:cor-stresses} below.

\medskip
\noindent\emph{Curl and higher-order gradients.}
For a field $v$ with values in $\R^m\otimes\SymTensor^k$, define
the tensor curl by
\[
 (\Curl_k v)_{\alpha Iij}
 :=\partial_i v_{\alpha Ij}-\partial_j v_{\alpha Ii},
 \qquad I=(i_1,\ldots,i_{k-1}).
\]
For $k=1$, the index $I$ is absent and we recover the usual
row-wise curl. The wave cone is
\[
 \Lambda_{\Curl_k}
 =\left\{a\otimes\xi^{\otimes k}:
 a\in\R^m,\ \xi\in\R^d\right\},
\]
which spans the field space by polarization
\cite[\S~2]{ArroyoRabasa20}.
Successive applications of the Poincar\'e lemma show that every
smooth $\Curl_k$-free field on a ball is a $k$th gradient.
In particular, $k=2$ gives Hessian fields. Thus a first-order
constraint may have potentials of arbitrarily high order.

\medskip
\noindent\emph{Differential forms and electromagnetism.}
For the exterior derivative $\mathrm d_q$ on $q$-forms,
$1\le q<d$, the preceding exterior derivative
$\mathrm d_{q-1}$ provides a potential on every ball by the
Poincar\'e lemma~\cite{CostabelMcIntosh10}.
The wave cone contains all simple $q$-covectors, giving
\eqref{eq:spanning}.
For instance, in four-dimensional spacetime the homogeneous
Maxwell equations take the form
\[
 \mathrm d_2\mathcal F=0,
 \qquad \mathcal F\in\bigwedge^2\R^4,
\]
where $\mathcal F$ is the electromagnetic field two-form.
The corresponding potential is the electromagnetic
four-potential $\mathcal P$, with $\mathcal F=\mathrm d_1\mathcal P$
locally.

\medskip
\noindent\emph{Currents and geometric fillings.}
The boundary operator $\partial_q$ on $q$-currents is defined by
\[
 \la\partial_q T,\varphi\ra
 =\la T,\mathrm d_{q-1}\varphi\ra.
\]
Under Hodge duality it corresponds, up to sign, to
$\mathrm d_{d-q}$. Thus $\partial_{q+1}$ provides a potential
on balls and the wave cone contains all simple $q$-vectors
(see also~\cite[\S~2(g)]{ArroyoRabasa20}).
In particular, $\partial_1=-\Div$ and, in dimension three,
$\partial_2$ identifies with curl. Applied componentwise to
vector-valued currents, the latter correspondence gives the
geometric interpretation of dislocation lines as boundaries
of slip surfaces.

The connection with mass minimization persists for superlinear
costs. Indeed, take $\A=\partial_q$ and let $\cost{\cdot}$ be
the mass norm on $\bigwedge_q\R^d$. Since its unit ball is the
convex hull of the simple unit $q$-vectors~\cite{Federer69},
we have $\gauge=\cost{\cdot}$. Thus, for
$W(a)=\cost{a}^p/p$, $1<p<\infty$, the power calculation in
\S~\ref{ssec:joint-lower} gives $\WA=W$. For every $q$-current
$T$ of finite mass on $\Ob$, Jensen's inequality gives
\[
 \min_{\substack{\mu\in\Prob(\Ob)\\T\ll\mu}}
 \frac1p\int_{\Ob}
 \cost{\frac{dT}{d\mu}}^p\,d\mu
 =\frac1p\Mbf(T)^p,
\]
with equality attained, for $T\ne0$, by its normalized mass
measure. Consequently, minimizing~\eqref{eq:joint-gamma-intro}
over both variables amounts to finding a real current of least
mass with prescribed boundary.

\medskip
\noindent\emph{The gradient and the symmetric gradient as constraints.}
When $D$ and $Eu=\tfrac12(Du+Du^T)$ are viewed as constraints
on their input fields, their symbols are injective. Their wave
cones are therefore $\{0\}$ and their symbol potentials are
zero, whereas their smooth kernels contain nonzero constants.
Neither operator is controllable.

\medskip
\noindent\emph{The deviatoric curl and spanning without controllability.}
The last example shows that even operators with identical symbol
kernels at every nonzero frequency can have different
controllability properties.

\begin{example}
Let $\A=\dev\Curl$ on $\Mat{3}{3}$, where $\dev$ denotes
the trace-free part and $\Curl$ acts row-wise. Since
$\Div\Curl=0$, the identity $\Curl(\xi)a=tI$ implies
$t\xi=0$. Thus $\A$ and $\Curl$ have the same symbol kernels
at every nonzero complex frequency. In particular, they have
the same wave cone and the same symbol potential $D$.

On a ball $B$, however, $\A u=0$ implies $\Curl u=cI$ with
$c$ constant, again by $\Div\Curl=0$. The field
\[
 u_*(x)=
 \begin{pmatrix}
 0&0&x_2\\
 x_3&0&0\\
 0&x_1&0
 \end{pmatrix}
 \qquad\text{satisfies}\qquad \Curl u_*=I.
\]
Subtracting $cu_*$ and applying the Poincar\'e lemma gives
\[
 \ker\A\cap C^\infty(B;\Mat{3}{3})
 =D C^\infty(B;\R^3)\oplus\R u_*.
\]
This additional one-dimensional space obstructs controllability.
Indeed, every $\A$-free field agreeing with $u_*$ on a smaller
ball has curl $I$ throughout $B$ and cannot vanish on any
nonempty open subset. This rules out \textup{(L)} and hence
controllability by the cutoff criterion
(\Thm~\ref{cr:thm-cutoff}).
\end{example}

\subsection{Symmetric divergence-free stresses in every dimension}

\begin{corollary}[Controllability of row-wise divergence]
\label{cr:cor-stresses}
Row-wise divergence on $\Mat{m}{d}$, $\sym$ and, for $d\ge3$,
$\SymZero$ satisfies \eqref{eq:standing} and \eqref{eq:spanning}
and is controllable. Hence every pure $\A$-free Young measure
in these spaces admits regular vanishing generators, normalized
when the concentration mass is one.
\end{corollary}

\begin{proof}
The formal adjoints are $-D$, $-E$ and $-\dev E$, respectively.
Their kernels consist of constant vector fields, infinitesimal
rigid motions and conformal Killing fields, respectively.
In the indicated dimensions all three kernels are
finite-dimensional, so the adjoints are complex-elliptic
\cite[\Ex~2.2(a)--(c)]{BreitDieningGmeineder20}.
As recalled in \S~\ref{ssec:compliance-setting}, this implies
\eqref{eq:standing}, \eqref{eq:spanning} and controllability.
The assertion on generators follows from
\Thm~\ref{cr:thm-characterization}\textup{(iii)} by rescaling.
\end{proof}

In dimension three, the shear model in
\Tab~\ref{tab:material-field-models} arises in isotropic linear elasticity
in the limit of vanishing bulk modulus~\cite[\S5.1]{NeffJeong09}.

\begin{remark}[A direct potential for elastic stresses]\label{cr:rem-stress-potential}
For the elastic compliance application, one may avoid the abstract
controllability framework by working directly with the second-order
stress potential
\begin{equation}\label{cr:stress-potential}
 (\B_{\mathrm{st}}\Phi)_{ij}
   =\sum_{k,l=1}^d\partial_k\partial_l\Phi_{ikjl},
\end{equation}
where $\Phi$ takes values in the space $\mathcal E_d$ of four-index
tensors satisfying
\begin{equation}\label{cr:stress-symmetries}
 \Phi_{ikjl}=-\Phi_{kijl}=-\Phi_{iklj},\qquad
 \Phi_{ikjl}=\Phi_{jlik}.
\end{equation}
\end{remark}

\Needspace{9\baselineskip}
\subsection{The two-dimensional first-order case}

\begin{corollary}[First-order systems in the plane]\label{cr:cor-2d}
In dimension $d=2$, every first-order homogeneous operator satisfying
(CR) and (SP) is controllable. Hence all the data in
\Thm~\ref{thm:main} admit regular vanishing recovery.
\end{corollary}

\begin{proof}
Discard redundant
equations by replacing $\Y$ with
$\operatorname{im}A_1+\operatorname{im}A_2$. Put
$P_i=A_i^{\mathsf T}$ on this reduced space. Then
$\ker P_1\cap\ker P_2=\{0\}$, while (SP) says that the adjoint
is canceling:
\[
 \bigcap_{\xi\in\R^2\setminus\{0\}}
        \operatorname{im}(\xi_1P_1+\xi_2P_2)
 =\left(\Span\lam\right)^{\perp_{\X}}=\{0\}.
\]

Write $P(\xi)=\xi_1P_1+\xi_2P_2$. If $P(\xi)v=0$ for $\xi\ne0$,
choose $\eta$ independent of $\xi$. Then $P(\eta)v$ belongs to
$\operatorname{im}P(a\xi+b\eta)$ whenever $b\ne0$, and also for
$b=0$, $a\ne0$, by continuity of the images under constant rank.
Cancellation gives $P(\eta)v=0$, hence $v=0$.

In two dimensions, a first-order real elliptic and canceling
operator is complex-elliptic
\cite[\Prop~1.2 and \Lem~3.5]{GmeinederRaita19}.
Consequently the reduced $\A^*$ is complex-elliptic, and
the complex surjectivity criterion (\Prop~\ref{cr:prop-surjectivity}) gives controllability.
The discarded zero equations do not change the row module.
\end{proof}

\Needspace{12\baselineskip}
\phantomsection
\addcontentsline{toc}{section}{Acknowledgements and disclosure of AI use}
\section*{Acknowledgements and disclosure of AI use}

\noindent Funded by the European Union. Views and opinions
expressed are however those of the author only and do not
necessarily reflect those of the European Union or the
European Research Council Executive Agency. Neither the
European Union nor the granting authority can be held
responsible for them.

This work is supported by ERC Starting Grant
\emph{ConFine} (No.~101078057).

\medskip
\phantomsection\label{sec:ai-disclosure}
\noindent\textbf{Use of generative AI.}
My starting point was to use optimal fillings (a reformulation of Beckmann's problem) for symmetric stresses, to preserve the prescribed load
in the recovery construction. In the first draft, I developed this approach and proved the full
elasticity result for $p$-homogeneous costs and the lower bound for general
superlinear costs independently of AI. The formulation of the filling problem in terms of flat $\A$-chains,
and all the results and proofs concerning it, are my own and gather ideas
I developed in previous work with
\AuthorName{Bouchitt\'e}~\cite{ArroyoRabasaBouchitte25}
and with \AuthorName{Nobili} and
\AuthorName{Violo}~\cite{ArroyoRabasaNobiliViolo26}.

In the first draft, I also extended the construction to general $\A$-free fields on carriers
of vanishing volume. The question that I was unable to solve was to characterize all operators $\A$ for which one could pass
from small carriers to small closed supports. AI proved crucial in
identifying algebraic controllability as the sharp condition for this
passage and in proving the equivalence in \Thm~\ref{thm:regular-main}.
An LLM drafted most of Appendix~\ref{app:control}, including the mathematical
arguments, which I thoroughly verified myself. It also gave me substantial input in developing Sections~\ref{cr:sec-control} and~\ref{cr:sec-regular}.

AI suggested introducing the cell problem in \S~\ref{ssec:cell}, which
substantially simplified the proof of the upper bound. My original proof
required a Lipschitz family of almost optimal frames (for $\overline W$) adapted to the polar of the
stress measure. To maintain Lipschitz dependence on $x$, the number of
generators had to grow as the error tolerance decreased. In the present
proof we freeze the mean stress in each cell and correct the resulting
error in the load at vanishing cost. By Carath\'eodory's theorem, the
number of generators per cell is bounded by $\dim\X+1$ regardless of the
prescribed accuracy (see~\eqref{cell:bounded}). In elasticity this bound
is $d(d+1)/2+1$.

AI also helped me with other minor technical arguments such as a) extending the upper bound to nonhomogeneous costs,
b) sharpening the hypotheses on boundary loads, c) relaxing the original $C^1$
boundary assumption to Lipschitz regularity, and d) general bibliographical search (especially concerning diverse models and applications).

I used AI extensively to check proofs, revise the writing and format the document. I drew the initial sketches for all
the figures and used AI to produce the final versions. Tables were also produced by AI. I take full
responsibility for the contents of this paper.

\Needspace{7\baselineskip}
\begingroup\small\raggedright
\phantomsection
\addcontentsline{toc}{section}{References}
\markright{References}

\endgroup

\end{document}